%% file: main.tex
\documentclass[11pt,a4paper]{amsart}

\usepackage[margin=1in]{geometry}
\usepackage{setspace}
\usepackage{amsmath,amssymb,amsthm,mathtools}
\usepackage{bm}
\usepackage{mathrsfs}

\usepackage{url}
\usepackage[colorlinks=true,linkcolor=blue,citecolor=blue,urlcolor=blue]{hyperref}
\usepackage[nobysame,alphabetic,initials,msc-links]{amsrefs}

\DefineSimpleKey{bib}{arxiv}
\newcommand\myurl[1]{\url{#1}}

\DefineSimpleKey{bib}{how}
\renewcommand{\eprint}[1]{#1}
\BibSpec{misc}{%
  +{}{\PrintAuthors}  {author}
  +{,}{ \textit}      {title}
  +{,}{ }             {how}
  +{}{ \parenthesize} {date}
  +{,} { available at \eprint}        {eprint}
  +{,}{ available at \url}{url}
  +{,}{ }             {note}
  +{.}{}              {transition}
}

\usepackage{graphicx}
\usepackage{booktabs}
\usepackage{enumitem}
\usepackage{mathdots}
\usepackage{arydshln}
\usepackage{tikz-cd}
\usepackage[all]{xypic}

\theoremstyle{plain}
\newtheorem{thrm}{Theorem}[section]
\newtheorem{prop}[thrm]{Proposition}
\newtheorem{lemm}[thrm]{Lemma}
\newtheorem{coro}[thrm]{Corollary}

\theoremstyle{definition}
\newtheorem{defn}[thrm]{Definition}

\newtheorem{rema}[thrm]{Remark}

\newcommand{\C}{\mathbb{C}}

\newcommand{\Z}{\mathbb{Z}}
\newcommand{\Q}{\mathbb{Q}}

\newcommand{\eps}{\varepsilon}
\renewcommand{\phi}{\varphi}
\newcommand{\lbd}{\lambda}
\newcommand{\Lbd}{\Lambda}

\newcommand{\bk}{\Bbbk}
\newcommand{\tbk}{\tilde{\Bbbk}}

\newcommand{\frb}{\mathfrak{b}}
\newcommand{\frh}{\mathfrak{h}}
\newcommand{\frl}{\mathfrak{l}}

\newcommand{\frn}{\mathfrak{n}}
\newcommand{\frp}{\mathfrak{p}}

\newcommand{\frN}{\mathfrak{N}}

\newcommand{\I}{I}
\newcommand{\Ib}{I_{\bullet}}
\newcommand{\Ic}{I_{\circ}}
\newcommand{\Ict}{I_{\circ,\tau}}

\newcommand{\J}{J}
\newcommand{\Jb}{J_{\bullet}}
\newcommand{\Jc}{J_{\circ}}
\newcommand{\Jcp}{J_{\circ,\pi}}

\newcommand{\Eb}{E_{\bullet}}
\newcommand{\Fb}{F_{\bullet}}
\newcommand{\Kb}{K_{\bullet}}

\newcommand{\wb}{w_{\bullet}}

\newcommand{\frlb}{\frl_{\bullet}}
\newcommand{\htheta}{\frh^{\theta}}
\newcommand{\lthetab}{\frl_{\bullet}^{\theta}}

\newcommand{\Uq}{\mathrm{U}_q}
\newcommand{\Ui}{\mathrm{U}^{\imath}}
\newcommand{\Uih}{\Ui(\htheta)}
\newcommand{\UiA}{\mathrm{U}^{\imath}_{\cl{A}}}
\newcommand{\Ti}{\mathcal{T}^{\imath}}
\newcommand{\Ei}{E^{\imath}}
\newcommand{\Eii}{E^{\imath\imath}}
\newcommand{\tEi}{\tilde{E}^{\imath}}
\newcommand{\Fi}{F^{\imath}}
\newcommand{\Fii}{F^{\imath\imath}}

\newcommand{\Mi}{M^{\imath}}

\newcommand{\Li}{L^{\imath}}
\newcommand{\Vi}{V^{\imath}}

\newcommand{\Hi}{H^{\imath}}
\newcommand{\Hii}{H^{\imath\imath}}

\newcommand{\lbdi}{\lbd^{\imath}}

\newcommand{\gl}{\mathfrak{gl}}
\newcommand{\GL}{\mathrm{GL}}

\newcommand{\vs}{\varsigma}
\newcommand{\vsPair}{\bm{\varsigma}}
\newcommand{\bvs}{\xi}

\newcommand{\cl}[1]{\mathcal{#1}}

\newcommand{\tp}{{}^{\mathrm{t}}}
\newcommand{\dg}[1]{{#1}^{\dagger}}
\renewcommand{\tilde}[1]{\widetilde{#1}}
\renewcommand{\hat}[1]{\widehat{#1}}
\renewcommand{\bar}[1]{\overline{#1}}

\newcommand{\rep}{\mathrm{Rep}}

\newcommand{\pair}[1]{\left\langle #1 \right\rangle}
\newcommand{\abs}[1]{\lvert #1 \rvert}
\newcommand{\qbinom}[2]{
  \begin{bmatrix} #1 \\ #2
\end{bmatrix}_q}
\newcommand{\bip}[2]{\mathrm{Bip}_{#1}(#2)}
\newcommand{\tensor}{\otimes}
\newcommand{\id}{\mathrm{id}}
\renewcommand{\int}{\mathrm{int}}
\newcommand{\Hom}{\mathrm{Hom}}
\newcommand{\End}{\mathrm{End}}

\title{Representation theory of quantum symmetric pairs of type AIII}
\author{Mao Hoshino}
\address[Mao Hoshino]{RIKEN iTHEMS, 2-1 Hirosawa, Wako, Saitama, 351-0198, JAPAN}
\email{mao.hoshino@riken.jp}

\author{Hideya Watanabe}
\address[Hideya Watanabe]{College of Science, Rikkyo University, 3-34-1 Nishiikebukuro, Toshima-ku, Tokyo, 171-8501, JAPAN}
\email{watanabehideya@gmail.com}
\date{\today}

\begin{document}

\begin{abstract}
We classify simple integrable modules for quantum symmetric pairs of type AIII, including the cases with black nodes. The base field has characteristic zero, and the quantum parameter $q$ is not a root of unity. We determine precisely which values of the coideal parameters yield a semisimple category of finite dimensional integrable modules. In the semisimple case, we show that the branching rules and tensor product multiplicities agree with their classical counterparts and that the category is equivalent, as a module category, to a full subcategory of quantum parabolic category \(\mathcal{O}\). In the course of the proof, we establish quantum Schur duality of type B whenever the corresponding Hecke algebra is semisimple.
\end{abstract}
\maketitle

\input{intro.tex}

\section{Preliminaries} \label{sect:preliminaries}
\subsection{Notation and conventions}
Throughout this paper, let $\bk$ be a field of characteristic $0$, and let
$q\in\bk^{\times}$ be a deformation parameter which is \emph{not} a root of unity.

We use the following $q$-integer notation:
\begin{align*}
  [m]_q:=\frac{q^m-q^{-m}}{q-q^{-1}},
  \qquad
  [m]_q!:=\prod_{r=1}^m [r]_q,
  \qquad
  \qbinom{m}{n}:=\frac{[m]_q!}{[n]_q![m-n]_q!},
\end{align*}
where the $q$-factorial is only defined for nonnegative integers.
We also use the following generalization of $q$-integers:
\begin{align*}
  [x;m]_q = \frac{q^mx - q^{-m}x^{-1}}{q - q^{-1}},\quad
  [x;m]_{q,c} = \frac{q^mx - cq^{-m}x^{-1}}{q - q^{-1}},\quad
  [m]_{q,c} = [1;m]_{q,c}.
\end{align*}

Given elements $x,y$ in an associative $\bk$-algebra and $a\in\bk$, we write
\begin{align*}
  [x,y]_a:= xy- ayx
\end{align*}
for the \emph{$a$-commutator}.
Then the following analogues of the Jacobi identity hold:
\begin{align*}
  [x,[y,z]_a]_b &= [[x,y]_c,z]_{abc^{-1}} + c[y,[x,z]_{bc^{-1}}]_{ac^{-1}},\\
  [[x,y]_a,z]_b &= c[[x,z]_{bc^{-1}}, y]_{ac^{-1}} + [x,[y,z]_c]_{abc^{-1}}.
\end{align*}
We also define a noncommutative polynomial $S_2$ in two variables $x,y$ by
\begin{align*}
  S_2(x,y):=x^2y - [2]_qxyx + yx^2.
\end{align*}
Then we have
\begin{align} \label{eq:expanding qSerre polynomial}
  [y,[x,[y,z]_q]_q] = \frac{1}{[2]_q}[x,S_2(y,z)]_{q^2} - \frac{1}{[2]_q}[S_2(y,x),z]_{q^2} + \frac{1}{[2]_q}[y,[y,[x,z]]]_{q^2}.
\end{align}

For $m,n \in \Z$, we define an interval $[m,n] \subset \Z$ as
\begin{align*}
  [m,n] := \{k \in \Z\mid m \le k \le n\}.
\end{align*}
Note that $[m,n] = \emptyset$ if $m > n$.

Given a sequence $x_m,x_{m + 1},\dots,x_n$ indexed by $I = [m,n]$, we write
\begin{align*}
  x_I^< &= x_mx_{m + 1}\cdots x_n,&\quad
  [x_I]_a^< &= [x_m,[x_{m + 1},\cdots,[x_{n - 1},x_n]_a\cdots]_a]_a,\\
  x_I^> &= x_nx_{n - 1}\cdots x_m,&\quad
  [x_I]_a^> &= [x_n,[x_{n - 1},\cdots,[x_{m + 1},x_m]_a\cdots]_a]_a.
\end{align*}
If $I = \{m\}$, i.e. $m = n$, $[x_I]_a^>$ and $[x_I]_a^<$ are defined as $x_m$.
If $I = \emptyset$, $x_I^>$ and $x_I^<$ are defined as $1$. On the other hand, we do not define $[x_I]_a^>$ and $[x_I]_a^<$ in this case.

\subsection{\texorpdfstring{The quantum group $\Uq(\gl_N)$}{The quantum group Uq(glN)}}
The main objects of the present paper are based on the general linear Lie algebra $\gl_N$ and its quantization. We write $E_{jj'}$ for a matrix whose $(j,j')$-entry is $1$ and whose other entries are $0$. Then
$\{E_{jj'}\}_{1 \le j,j' \le N}$ is a basis of $\gl_N$. The subalgebra of diagonal matrices is denoted by $\frh$, with canonical basis $\{E_{jj}\}_{1 \le j \le N}$.
We also consider the dual $\frh^*$ of $\frh$ with the dual basis $\{\eps_j\}_{1 \le j \le N}$.

The root system of type $\mathrm{A}_{N - 1}$ is realized as
\begin{align*}
  \Phi=\{\varepsilon_j-\varepsilon_{j'}\mid 1\le j\neq j'\le N\},
\end{align*}
with positive roots
\begin{align*}
  \Phi^+=\{\varepsilon_j-\varepsilon_{j'}\mid 1\le j < j'\le N\},
\end{align*}
and simple roots
\begin{align*}
  \alpha_i:=\varepsilon_i-\varepsilon_{i+1}
  \qquad (1\le i\le N-1).
\end{align*}
In the present paper, the set of vertices of the corresponding Dynkin diagram is denoted by $I = [1,N-1]$.
For convenience, we also introduce $J = [1,N]$ which labels the basis of $\frh$.

For $\gl_N$, the integral weight lattice and the root lattice are given by
\begin{align*}
  X^* &:=\bigoplus_{j \in J}\Z\varepsilon_j\cong\Z^N,\\
  Q &:= \bigoplus_{i \in I}\Z\alpha_i = \{\Lbd \in X^* \mid \Lbd_1 + \Lbd_2 + \cdots + \Lbd_N = 0\}.
\end{align*}
We also consider the positive cone of $Q$ and the set of dominant integral weights with respect to $\Phi^+$, which are given by
\begin{align*}
  Q_+&:= \sum_{i \in I} \Z_{\ge 0}\alpha_i,\\
  X^+&:=\{\Lbd \in X^* \mid \Lbd_1\ge \Lbd_2 \ge \cdots\ge\Lbd_N\}.
\end{align*}

Next we consider the quantum analogue of $\gl_N$.
Our conventions for the Hopf algebra structure and the braid group
automorphisms agree with those of Jantzen
\cite{MR1359532}*{Chapters~4 and~8} and Lusztig
\cite{lusztig2010}*{\S\S~3.1 and~37.1}; for $\gl_N$, we adjoin the group-like
elements $D_j^{\pm1}$ corresponding to the basis $\{E_{jj}\}_{1 \le j \le N}$ of $\frh$.

The quantum enveloping algebra $\Uq(\gl_N)$ is the unital $\bk$-algebra generated by
\begin{align*}
  E_i,\, F_i\quad (i \in I),
  \qquad
  D_j^{\pm 1}\quad (j \in J),
\end{align*}
subject to the relations
\begin{align*}
  &D_jD_j^{-1}=D_j^{-1}D_j=1,
  \qquad
  D_j D_{j'}=D_{j'} D_j,
  \\
  &D_jE_iD_j^{-1}=q^{\delta_{j,i}-\delta_{j,i+1}}E_i,
  \qquad
  D_jF_iD_j^{-1}=q^{-\delta_{j,i}+\delta_{j,i+1}}F_i,
  \\
  &S_2(E_i,E_{i \pm 1})= S_2(F_i,F_{i \pm 1}) = 0,\\
  &[E_i,E_{i'}]=[F_i,F_{i'}]=0  \qquad (i' \neq i\pm 1),\\
  &[E_i,F_{i'}]=\delta_{ii'}\frac{K_i-K_i^{-1}}{q-q^{-1}},
\end{align*}
where $K_i:=D_iD_{i+1}^{-1}$ for $1 \le i \le N-1$.

We use the following Hopf algebra structure:
\begin{align*}
  \Delta(E_i)=E_i\otimes 1+K_i\otimes E_i,
  \qquad
  \Delta(F_i)=F_i\otimes K_i^{-1} + 1\otimes F_i,
  \qquad
  \Delta(D_j)=D_j\otimes D_j
\end{align*}
with antipode
\begin{align*}
  S(E_i)=-K_i^{-1}E_i,
  \qquad
  S(F_i)=-F_iK_i,
  \qquad
  S(D_j)=D_j^{-1}.
\end{align*}
Lusztig's braid group action on $\Uq(\gl_N)$ is given by
$\{\cl{T}_i\}_{1 \le i \le N - 1}$. In the notation of
\cite{lusztig2010}*{\S~37.1.3}, our automorphism $\cl{T}_i$ is $T''_{i,1}$.
This is a $\bk$-algebra automorphism of $\Uq(\gl_N)$ characterized by
\begin{align*}
  \cl{T}_i(E_{i'}) &=
  \begin{cases}
    -F_iK_i & (i' = i),\\
    [E_i, E_{i'}]_{q^{-1}} & (i' = i \pm 1), \\
    E_{i'} & (\abs{i' - i} > 1),
  \end{cases}\quad
  \cl{T}_i(F_{i'}) =
  \begin{cases}
    -K_i^{-1}E_i & (i' = i),\\
    [F_{i'}, F_i]_q & (i' = i \pm 1), \\
    F_{i'} & (\abs{i' - i} > 1),
  \end{cases}\\
  \cl{T}_i(D_j) &=
  \begin{cases}
    D_{i + 1} & (j = i),\\
    D_i & (j = i + 1),\\
    D_j & (j \neq i, i + 1).
  \end{cases}
\end{align*}

A \emph{weight module} of $\Uq(\gl_N)$ is a $\Uq(\gl_N)$-module with the following
decomposition:
\begin{align*}
  M &= \bigoplus_{\Lbd \in X^*} M_{\Lbd},
\end{align*}
where $M_{\Lbd} = \{m \in M \mid D_jm = q^{\Lbd_j}m \text{ for }j \in J\}$.

An \emph{integrable} $\Uq(\gl_N)$-module is a weight $\Uq(\gl_N)$-module on which $E_i$ and $F_i$ act locally nilpotently for all $i \in [1,N-1]$.
Such a module is a direct sum of finite dimensional submodules. We write $\rep_q^{\int} (\gl_N)$ for the category of finite dimensional integrable
$\Uq(\gl_N)$-modules. This is a semisimple $\bk$-linear category, whose simple objects
are parametrized by $X^+$ via highest weight theory. We write $V_q(\Lbd)$ for the simple object
corresponding to $\Lbd \in X^+$. This is characterized as a simple $\Uq(\gl_N)$-module which has a highest weight vector of weight $\Lbd$. We also write $V(\Lbd)$ for the corresponding simple $\gl_N$-module.

The \emph{vector representation} of $\Uq(\gl_N)$ is the $N$-dimensional
module $V$ with basis $\{e_j \mid j \in J\}$ and action given by
\begin{align*}
  E_i e_j &= \delta_{j,i+1}e_i,
  &F_i e_j &= \delta_{j,i}e_{i+1},
  &D_{j'} e_j &= q^{\delta_{j,j'}}e_j
\end{align*}
for $i \in I$ and $j,j' \in J$. In particular, $e_1$ is a highest weight vector
of weight $\eps_1$, so that $V \cong V_q(\eps_1)$.

Let $M$ be a finite dimensional $\Uq(\gl_N)$-module. Its
\emph{contragredient representation}, denoted by $M^*$, is the linear dual space
$\Hom_{\bk}(M,\bk)$ equipped with the action
\begin{align*}
  (x\phi)(m):=\phi(S(x)m)
\end{align*}
for $x\in\Uq(\gl_N)$, $\phi\in M^*$, and $m\in M$. With this action, the
evaluation map
\begin{align*}
  \operatorname{ev}\colon M^*\tensor M&\longrightarrow\bk,
  &\phi\tensor m&\longmapsto\phi(m)
\end{align*}
is a $\Uq(\gl_N)$-homomorphism, where $\bk$ denotes the trivial module.
If $M$ is a finite dimensional integrable module, then $M^*$ is also a
finite dimensional integrable module. Indeed, its weight space decomposition
is given by $(M^*)_{-\Lbd}=(M_{\Lbd})^*$ for $\Lbd\in X^*$.

\subsection{Quantum symmetric pairs of type AIII}

We recall the definition of
$\imath$quantum groups of type $\mathrm{AIII}_{r,s}$.
Quantum symmetric pair coideal subalgebras were introduced by Letzter \cite{letzter1999} and
developed in the general Kac--Moody setting by Kolb \cite{kolb2014}.

Our normalization is slightly different from the usual one for three practical reasons. First, the
eigenvalues occurring in the type $\mathrm{AIII}_{1,-1}$ can be expressed over the
base field $\bk$ itself, without passing to a field extension. Second, it allows either or both parameters to vanish.
Finally, it is well adapted to comparisons with the
type~$B$ Hecke algebra with unequal parameters studied by Bonnaf\'e--Iancu
\cite{bonnafe2003}. These features allow us to give a uniform discussion
of the representation theory for all parameters considered in this paper.

\subsubsection{Satake diagram}
Consider the Satake diagram $(\Ib, \tau)$ of type $\mathrm{AIII}_{r,s}$ with $2r + s = N - 1$ and $s \ge -1$. Namely
\begin{align*}
  \Ib :=[r + 1, r + s], \quad
  \Ic :=[1, r]\cup[r + s + 1, 2r + s], \quad
  \Ict := [1,r]
\end{align*}
and $\tau(i) = N - i$. For convenience, we also consider
\begin{align*}
  \Jb := [r + 1, r + s + 1], \quad
  \Jc := [1, r]\cup[r + s + 2, 2r + s + 1], \quad
  \Jcp := [1,r]
\end{align*}
and $\pi(j) = N + 1 - j$.

Then we have an involutive automorphism $\theta$ on $\gl_N$ defined by $\theta(X) = \Omega X\Omega^{-1}$, where
\begin{align*}
  \Omega
  = \sum_{j \in \Jc} E_{j\pi(j)} + \sum_{j \in \Jb} E_{jj}
  =
  \begin{array}{c@{}l}
    \left(
      \begin{array}{ccc:ccc:ccc}
        &  &  &  &  &  &  &  & 1\\
        &  &  &  &  &  &  &\iddots& \\
        &  &  &  &  &  & 1&  &  \\
        \hdashline
        &  &  & 1&  &  &  &  &  \\
        &  &  &  &\ddots&  &  &  & \\
        &  &  &  &  & 1&  &  &  \\
        \hdashline
        &  & 1&  &  &  &  &  &  \\
        &\iddots&  &  &  &  &  &  & \\
        1&  &  &  &  &  &  &  &
      \end{array}
    \right)
    &
    \begin{array}{l}
      \left.
      \begin{array}{c}
        \\ \\ \\
      \end{array}
    \right\}
    r
    \\
    \left.
    \begin{array}{c}
      \\ \\ \\
    \end{array}
  \right\}
  s + 1
  \\
  \left.
  \begin{array}{c}
    \\ \\ \\
  \end{array}
\right\}
r
\end{array}
\end{array}
\end{align*}

Since $\Omega^2=1$, its eigenspaces for the eigenvalues $1$ and $-1$ have
dimensions $r+s+1$ and $r$, respectively. Hence
\begin{align*}
\gl_N^{\theta}\cong \gl_{r+s+1}\times\gl_r.
\end{align*}

For a subspace $V \subset \gl_N$, the $\theta$-fixed part is denoted by $V^{\theta}$.
The subspace $\htheta$ is spanned by $E_{kk} + E_{\pi(k)\pi(k)}$ for $1 \le k \le r$ and $E_{jj}$ for $j \in \Jb$.
Let $\frl_{\bullet}$ be the Levi subalgebra corresponding to $\Ib$, which is spanned by $\frh$ and $E_{jj'}$ for $j,j' \in \Jb$.
Then $\lthetab$ is spanned by $\htheta$ and $E_{jj'}$ with $j,j' \in \Jb$.

For later use, we also introduce some notation for $\gl_{r + s + 1} \times \gl_r$, which is isomorphic to $\gl_N^{\theta}$.
The closed subsystem of $\Phi$ corresponding to this Levi subalgebra is denoted by $\Phi_{r,s}$:
\begin{align*}
\Phi_{r,s} = \{\eps_i - \eps_j\mid i\neq j,\,(i,j) \in [1,r+s+1]^2\cup [r + s + 2, 2r + s + 1]^2\}.
\end{align*}
We consider the following positive system and the associated set of dominant integral weights:
\begin{align*}
\Phi_{r,s}^+ &= \{\eps_i - \eps_j \mid 1 \le i < j \le r + s + 1\}\cup \{-(\eps_i - \eps_j) \mid r + s + 2 \le i < j \le 2r + s + 1\},\\
X_{r,s}^+ &= \{\Lbd \in X^*\mid \Lbd_1 \ge \Lbd_2 \ge \cdots \ge \Lbd_{r + s + 1},\,\Lbd_{r + s + 2} \le \cdots \le \Lbd_{N-1} \le \Lbd_N\}.
\end{align*}
Then we write $V_q^{r,s}(\Lbd)$ for the simple $\Uq(\gl_{r+s+1}\times \gl_r)$-module with highest weight $\Lbd$ with respect to $\Phi_{r,s}^+$. We also write $V^{r,s}(\Lbd)$ for the corresponding simple $\gl_{r + s + 1}\times \gl_r$-module.

\subsubsection{Coideal subalgebras of type $\mathrm{AIII}_{r,s}$ with $s \ge 0$} \label{ssect:iquantum for nonnegative}

First we consider the case $s \ge 0$.
Note that we have $r \neq \tau(r)$ in this case.

For $\vsPair = (\vs_+, \vs_-) \in \bk^2$, the right coideal subalgebra
$\Ui=\Ui_{\vsPair}\subset \Uq(\gl_N)$ is generated by
\begin{align*}
E_i,\ F_i \quad (i \in \Ib),\qquad
D_j^{\pm 1} \quad (j \in \Jb),\qquad
d_k^{\pm 1} := (D_kD_{\pi(k)})^{\pm 1} \quad (k \in \Jcp)
\end{align*}
and
\begin{align*}
B_{k,\vsPair} = B_k :=
\begin{cases}
F_r + \vs_+ \cl{T}_{\wb}(E_{\tau(r)})K_r^{-1} & (k = r),\\
\cl{T}_{\wb}(E_r)K_{\tau(r)}^{-1} - (-q)^{-s-1}\vs_- F_{\tau(r)} & (k = \tau(r)),\\
F_k + E_{\tau(k)}K_k^{-1} & (k \in \Ic\setminus\{r,\tau(r)\}).
\end{cases}
\end{align*}
Here $\wb$ denotes the longest element of the parabolic Weyl subgroup generated by the simple reflections indexed by $\Ib$.

\begin{rema}
(1) We have $\cl{T}_{\wb}(E_{\tau(r)}) = [E_{\bullet\cup \tau(r)}]_{q^{-1}}^<$ and $\cl{T}_{\wb}(E_r) = [E_{\bullet \cup r}]_{q^{-1}}^>$, where $\bullet \cup a$ abbreviates $\Ib \cup \{a\}$.

(2) The definition of $B_{\tau(r)}$ is different from the usual definition. Both $\vs_+$ and $\vs_-$ are allowed to vanish independently. The case $\xi=0$ is treated in Subsubsection~\ref{ssect:xi = 0}.
\end{rema}

To present the defining relations of this algebra, we additionally introduce $k_k := K_kK_{\tau(k)}^{-1}$ for $k \in \Ict$. Note that we have another presentation $k_k = d_kd_{k+1}^{-1}$ for $k < r$ and $k_r = d_rD_{r+1}^{-1}D_{\pi(r+1)}^{-1}$.
Then the following relations hold in $\Ui$, where $i,i' \in \Ib,\, j,j' \in \Jb,\, k,k' \in \Ict,\, l \in \Jcp$:
\begin{align*}
&D_jD_{j'} = D_{j'}D_j,
&&d_kd_{k'} = d_{k'}d_k,\\
&D_jd_{k} = d_{k}D_j,
&&D_jD_j^{-1} = d_kd_k^{-1} = 1,\\
&D_jE_iD_j^{-1}=q^{\delta_{j,i}-\delta_{j,i+1}}E_i,
&&D_jF_iD_j^{-1}=q^{-(\delta_{j,i}-\delta_{j,i+1})}F_i,\\
&D_jB_{\tau(k)}D_j^{-1}=q^{-\delta_{k,r}\delta_{j,\pi(r + 1)}}B_{\tau(k)},
&&D_jB_kD_j^{-1}=q^{\delta_{k,r}\delta_{j,r+1}}B_k,\\
&d_lE_id_l^{-1} = E_i,
&&d_lF_id_l^{-1} = F_i,\\
&d_lB_{\tau(k)}d_l^{-1}=q^{\delta_{l,k} - \delta_{l,k+1}}B_{\tau(k)},
&&d_lB_{k}d_l^{-1}=q^{-\delta_{l,k} + \delta_{l,k+1}}B_k,\\
&[E_i,E_{i'}] = 0 \quad (\abs{i - i'} > 1),
&&[F_i,F_{i'}] = 0 \quad (\abs{i - i'} > 1),\\
&[B_{\tau(k)},B_{\tau(k')}] = 0 \quad (\abs{k - k'} > 1),
&&[B_k,B_{k'}] = 0 \quad (\abs{k - k'} > 1),\\
&S_2(E_i,E_{i'}) = 0 \quad (\abs{i - i'} = 1),
&&S_2(F_i,F_{i'}) = 0 \quad (\abs{i - i'} = 1),\\
&S_2(B_{\tau(k)},B_{\tau(k')}) = 0 \quad (\abs{k - k'} = 1),
&&S_2(B_k,B_{k'}) = 0 \quad (\abs{k - k'} = 1),\\
&[E_i,F_{i'}] = \delta_{ii'}\frac{K_i - K_i^{-1}}{q - q^{-1}},
&&[B_{\tau(k)},B_{k'}] = \delta_{kk'}\frac{k_k - k_k^{-1}}{q - q^{-1}} \quad ((k,k') \neq (r,r)),\\
&[E_i,B_{\tau(k)}] = 0,
&&[F_i,B_{k}] = 0 \quad ((i,k) \neq (r+1,r)),\\
&[E_i,B_{k}] = 0,
&&[F_i,B_{\tau(k)}] = 0 \quad ((i,k) \neq (r+s,r)),\\
&S_2(F_{r+1},B_r) = 0 \quad (s > 0),
&&S_2(F_{r+s},B_{\tau(r)}) = 0 \quad (s > 0),\\
&S_2(B_r,F_{r+1}) = 0 \quad (s > 0),
&&S_2(B_{\tau(r)},F_{r+s}) = 0 \quad (s > 0).
\end{align*}
The relations of $B_r$ and $B_{\tau(r)}$ depend on $s$ and $\xi \in \bk$, where
\begin{align*}
\bvs := \vs_+\vs_-.
\end{align*}
If $s = 0$, we have $\tau(r) = r + 1$ and
\begin{align*}
S_2(B_r, B_{\tau(r)}) &= -[2]_q(qk_r + q^{-3}\bvs k_r^{-1})B_r,\\
S_2(B_{\tau(r)}, B_r) &= -[2]_q(\bvs k_{r}^{-1} + q^{-2}k_{r})B_{\tau(r)}.
\end{align*}
If $s > 0$, we have $\abs{\tau(r) - r} > 1$ and
\begin{align*}
[B_{\tau(r)},B_r]
= q^{-1}[\Eb]_{q^{-1}}^>k_r - (-q)^{-s - 2}\bvs[\Eb]_{q^{-1}}^<k_{r}^{-1}.
\end{align*}

These are the defining relations. See
\cites{letzter1999,letzter2003} and \cites{kolb2014,clercq2021} for the case $\xi \neq 0$,
and see Subsubsection \ref{ssect:xi = 0} for the case $\xi = 0$.

Thus $\Ui$ is characterized as the universal
$\bk$-algebra subject to these relations. In particular,
as a $\bk$-algebra, $\Ui$ depends only on $\bvs$. We therefore sometimes write $\Ui_{\bvs}$ for $\Ui_{\vsPair}$.
Note that we have $k_rB_{\tau(r)} = q^3B_{\tau(r)}k_r$ and $k_rB_r = q^{-3}B_rk_r$ if $s = 0$.

The relative braid group action on $\Ui$ is constructed by Dobson \cite{dobson2019} and,
in general finite type, by Wang--Zhang \cite{wang2023}.
In the present paper we only use the $\bk$-algebra automorphism
$\Ti_k$ on $\Ui$ for $k \in \Ict\setminus\{r\}$, which is characterized as follows:

\begin{align*}
\Ti_k(x) &= x\quad\text{for}\quad x = E_{i}, F_{i}, D_j\quad(i \in \Ib,\,j \in \Jb),\\
\Ti_k(d_j) &=
\begin{cases}
d_{j + 1} & (j = k),\\
d_{j - 1}       & (j = k + 1),\\
d_j       & (\text{otherwise}),
\end{cases}\\
\Ti_k(B_{l}) &=
\begin{cases}
-B_kk_k & (l = \tau(k)),\\
-k_k^{-1}B_{\tau(k)} & (l = k),\\
[B_l,B_k]_q & (l = k \pm 1),\\
[B_{\tau(k)},B_l]_{q^{-1}} & (l = \tau(k)\pm 1),\\
B_l & (\text{otherwise}).
\end{cases}
\end{align*}

It is known that $\Ui$ is invariant under $\cl{T}_i$ for $i \in \Ib$. We record some formulas involving $B_r$ and $B_{\tau(r)}$ when $s > 0$:
\begin{align*}
&&\cl{T}_{r+1}(B_r) &= [B_r,F_{r+1}]_q, & \cl{T}_{i}(B_r) &= B_r \quad (i \in \Ib\setminus\{r+1\}),\\
&&\cl{T}_{\tau(r+1)}(B_{\tau(r)}) &= [B_{\tau(r)},F_{\tau(r + 1)}]_q, & \cl{T}_i(B_{\tau(r)}) &= B_{\tau(r)} \quad (i \in \Ib\setminus\{\tau(r+1)\}).
\end{align*}

\subsubsection{Coideal subalgebras of type $\mathrm{AIII}_{r,s}$ with $s = -1$} \label{ssect:iquantum for -1}

Next we consider coideal subalgebras corresponding to the Satake diagram of type $\mathrm{AIII}_{r,s}$ with $s = -1$.
In this case $\Ib = \Jb = \emptyset$ and $\tau(r) = r$.

We again take two independent parameters $\vsPair = (\vs_+, \vs_-) \in \bk^2$ and set $\xi=\vs_+\vs_-$. The right coideal subalgebra
$\Ui=\Ui_{\vsPair}\subset \Uq(\gl_N)$ is generated by
\begin{align*}
d_k^{\pm 1} &:= (D_kD_{\pi(k)})^{\pm 1} \quad (k \in \Jcp),\\
B_{k,\vsPair} = B_k &:=
\begin{cases}
\displaystyle
-\vs_- F_r - \vs_+ qK_r^{-1}E_r + \frac{1-\xi}{q - q^{-1}}K_r^{-1} & (k = r),\\
F_k + E_{\tau(k)}K_k^{-1} & (k \in \Ic\setminus\{r\}).
\end{cases}
\end{align*}

The subalgebra $\Ui(\htheta) = \Ui(\lthetab)$ is generated by $d_k^{\pm 1}$ with $k \in \Jcp$.

To present the defining relations of this algebra, we additionally introduce $k_k := K_kK_{\tau(k)}^{-1}$ for $k \in \Ict$.
Then the following relations hold in $\Ui$, where $k,k' \in \Ict,\, l \in \Jcp$:
\begin{align*}
&d_kd_{k'} = d_{k'}d_k,
&&D_jD_j^{-1} = d_kd_k^{-1} = 1,\\
&d_lB_{\tau(k)}d_l^{-1}=q^{\delta_{l,k} - \delta_{l,k+1}}B_{\tau(k)}\quad (k \neq r),
&&d_lB_{k}d_l^{-1}=q^{-\delta_{l,k} + \delta_{l,k+1}}B_k\quad (k \neq r),\\
&d_lB_rd_l^{-1} = B_r,
&&\\
&[B_{\tau(k)},B_{\tau(k')}] = 0 \quad (\abs{k - k'} > 1),
&&[B_k,B_{k'}] = 0 \quad (\abs{k - k'} > 1),\\
&S_2(B_{\tau(k)},B_{\tau(k \pm 1)}) = 0 \quad (k \neq r),
&&S_2(B_k,B_{k \pm 1}) = 0 \quad (k \neq r),\\
&S_2(B_{\tau(r)},B_{\tau(r-1)}) = \bvs B_{\tau(r - 1)},
&&S_2(B_r,B_{r-1}) = \bvs B_{r - 1},\\
&[B_{\tau(k)},B_{k'}] = \delta_{kk'}\frac{k_k - k_k^{-1}}{q - q^{-1}} \quad (k,k' \neq r).
\end{align*}
As above, these relations give a universal presentation of $\Ui$ in our
normalization. In particular,
as a $\bk$-algebra, $\Ui$ depends only on $\bvs$. We therefore sometimes write $\Ui_{\bvs}$ for $\Ui_{\vsPair}$.

The relative braid group action on $\Ui$ is constructed by Kolb--Pellegrini \cite{kolb2011}
and Wang--Zhang \cite{wang2023}. In the present paper we only use an automorphism
$\Ti_k$ on $\Ui$ for $k \in \Ict\setminus\{r\}$. Its definition is the same as in the case $s \ge 0$, except when $k = r - 1$:
\begin{align*}
\Ti_{r-1}(d_l) &=
\begin{cases}
d_r & (l = r-1),\\
d_{r - 1}       & (l = r),\\
d_l       & (l \neq r-1,r),
\end{cases}\\
\Ti_{r-1}(B_{l}) &=
\begin{cases}
-B_{r-1}k_{r-1} & (l = \tau(r-1)),\\
-k_{r-1}^{-1}B_{\tau(r-1)} & (l = r-1),\\
[B_{\tau(r-1)},B_{\tau(r-2)}]_{q^{-1}} & (l = \tau(r-2)),\\
[B_{r-2},B_{r-1}]_q & (l = r-2),\\
[B_{\tau(r-1)},[B_r,B_{r-1}]_q]_{q^{-1}} + B_rk_{r-1} & (l = r),\\
B_l & (\text{otherwise}).
\end{cases}
\end{align*}

\subsubsection{Quantum transpose}

The \emph{quantum transpose} is the involutive algebra anti-automorphism of $\Uq(\gl_N)$ given by
\begin{align*}
\tp{E_i} = q^{-1}F_iK_i,\quad
\tp{F_i} = qK_i^{-1}E_i,\quad
\tp{D_i} = D_i.
\end{align*}
Note that $\Ui$ is not invariant under the quantum transpose in general.
For $\vsPair = (\vs_+,\vs_-)$, set
\begin{align*}
\vsPair' := (\vs_-,\vs_+).
\end{align*}

Set $B_i = B_{i,\vsPair}$ and $B'_i = B_{i,\vsPair'}$. Then we have
\begin{align*}
\tp{B_i} &= qk_{i}^{-1}B'_{\tau(i)} \quad (i \in \Ict\setminus\{r\}),\\
\tp{B_{\tau(i)}} &= q^{-1}B'_{i}k_{i} \quad (i \in \Ict\setminus\{r\}),\\
\tp{B_r} &= q^{-1}[F_{r + 1},[F_{r + 2},\cdots, [F_{\tau(r) - 1}, B'_{\tau(r)}]_q\cdots]_q]_qK_{r + 1}K_{r + 2}\cdots K_{\tau(r) - 1}k_r^{-1}\\
&= q^{-1}[[\Fb]_q^<,B'_{\tau(r)}]_q\Kb k_{r}^{-1} \quad (s \ge 0),\\
\tp{B_{\tau(r)}} &= (-q)^{-s - 2}[F_{\tau(r) - 1},[F_{\tau(r) - 2},\cdots, [F_{r + 1}, B'_r]_q\cdots]_q]_q k_rK_{r + 1}\cdots K_{\tau(r) - 2}K_{\tau(r)-1},\\
&= (-q)^{-s - 2}[[\Fb]_q^>,B'_r]_qk_r\Kb \quad (s \ge 0),\\
\tp{B_r} &= B'_r \quad (s = -1),
\end{align*}
where $\bullet$ abbreviates $\Ib$. Here $[[\Fb]_q^<,B'_{\tau(r)}]_q$ and $[[\Fb]_q^>,B'_r]_q$ should be interpreted as $B'_{\tau(r)}$ and $B'_r$ respectively when $s = 0$.
In particular we have $\tp{\Ui_{\vsPair}} = \Ui_{\vsPair'}$.

\subsubsection{$\htheta$-weight modules over $\Ui$}

As in the case of $\Uq$-modules, it is useful to restrict our attention to a specific class of $\Ui$-modules.
In the present paper, we focus on finite dimensional $\Ui$-modules on which certain Cartan elements act semisimply with eigenvalues of specific forms.

Let $\Ui(\htheta)$ be a subalgebra of $\Ui$ generated by $\{D_j^{\pm 1}\}_{j \in \Jb}\cup \{d_k^{\pm 1}\}_{k \in \Jcp}$.
A \emph{$\htheta$-weight} is a character on $\Ui(\htheta)$. We say that a $\htheta$-weight is \emph{integral} when it takes values in $q^{\Z}$ on the generators.

We have another picture of integral $\htheta$-weights, which is analogous to the classical notion of
weight. Let $X_*$ be the $\Z$-span of $\{E_{jj}\}_{j \in J}$ and $X_{\imath}$ be the $\theta$-invariant part of $X_*$.
Then $X_{\imath}$ is freely generated by $\{E_{jj}\}_ {j \in \Jb}\cup \{E_{kk} + E_{\pi(k)\pi(k)}\}_{k \in \Jcp}$:
\begin{align*}
X_{\imath} = \bigoplus_{j \in \Jb} \Z E_{jj} \oplus \bigoplus_{k \in \Jcp} \Z(E_{kk} + E_{\pi(k)\pi(k)}).
\end{align*}
This allows us to identify the group algebra $\bk[X_{\imath}]$ with $\Ui(\htheta)$ via
\begin{align*}
\delta_{E_{jj}} &\longmapsto D_j\quad (j \in \Jb),\\
\delta_{E_{kk} + E_{\pi(k)\pi(k)}} &\longmapsto d_k\quad (k \in \Jcp).
\end{align*}
Hence an integral $\htheta$-weight induces a $q^{\Z}$-valued character on $X_{\imath}$ and vice versa.
Since $q$ is not a root of unity, we can identify an integral $\htheta$-weight with an element of $X^{\imath} := X^*/(1 - \theta^*)X^* \cong (X_{\imath})^{\vee}$ via
\begin{align*}
\begin{array}{ll}
\lbd(D_j) = q^{\pair{\lbd,E_{jj}}} & (j \in \Jb),\\
\lbd(d_k) = q^{\pair{\lbd,E_{kk} + E_{\pi(k)\pi(k)}}}& (k \in \Jcp).
\end{array}
\end{align*}
where $\lbd$ represents both a character on $\Ui(\htheta)$ and the corresponding element of $X^{\imath}$.

For this reason, we write $X^{\imath}$ for the set of integral $\htheta$-weights and use the additive notation as follows:
\begin{align*}
 q^{\pair{\lbd + \lbd',h}} = q^{\pair{\lbd,h}}q^{\pair{\lbd',h}}.
\end{align*}

We also sometimes identify an integral $\htheta$-weight $\lbd$ with an element of $(\bk^{\times})^{\Jb\cup \Jcp}$:
\begin{align*}
\lbd_j &= \lbd(D_j)\quad (j \in \Jb),\\
\lbd_k &= \lbd(d_k)\quad (k \in \Jcp).
\end{align*}

Finally we introduce some specific integral $\htheta$-weights. Consider $\beta_i = \alpha_i|_{X_{\imath}}$ for $i \in I$.
Then we have $\beta_i = -\beta_{\tau(i)}$ when $i \in \I\setminus\Ib$. For this reason, we only consider $\beta_i$ for $i \in (\Ict\cup \Ib) \setminus\{\tau(r)\}$
in this paper. We write $Q^{\imath}$ (resp. $Q^{\imath}_+$) for the subgroup (resp. the submonoid) of $X^{\imath}$ generated by
these $\htheta$-weights.

Now we define $\htheta$-weight modules:
\begin{defn}
Let $M$ be a $\Ui$-module. We say that $m \in M$ is a \emph{$\frh^{\theta}$-weight vector} if there is a $\htheta$-weight $\lbd$ such that $dm = \lbd(d)m$ for $d \in \Uih$. In this case, $\lbd$ is called a $\htheta$-weight of $m$.
The subspace of weight vectors of $\htheta$-weight $\lbd$ is denoted by $M_{\lbd}$. We say that $M$ is a \emph{$\htheta$-weight module}
if $M$ admits a weight space decomposition, i.e. the following holds:
\begin{align*}
M = \bigoplus_{\lbd} M_{\lbd}.
\end{align*}
We say that $M$ is an \emph{integral $\htheta$-weight module} if it is a $\htheta$-weight module and $M_{\lbd} = 0$ unless $\lbd$ is integral.
\end{defn}

By the defining relations, we see that the generators of $\Ui$ map a $\htheta$-weight space to a $\htheta$-weight space:
\begin{align} \label{eq:wt translation}
\begin{aligned}
\begin{array}{rlrl}
D_jM_{\lbd} &\subset M_{\lbd}\quad (j \in \Jb), &d_kM_{\lbd} &\subset M_{\lbd}\quad (k \in \Jcp), \\
E_iM_{\lbd} &\subset M_{\lbd + \beta_i} \quad(i \in \Ib), & F_iM_{\lbd} &\subset M_{\lbd - \beta_i}\quad (i \in \Ib), \\
B_{\tau(l)}M_{\lbd} &\subset M_{\lbd + \beta_l} \quad(l \in \Ict\setminus\{r\}), &B_l M_{\lbd}&\subset M_{\lbd - \beta_l}\quad (l \in \Ict\setminus\{\tau(r)\}),\\
B_{\tau(r)}M_{\lbd} &\subset M_{\lbd + \beta_r + \cdots + \beta_{r + s}}, &B_rM_{\lbd} &\subset M_{\lbd} \quad (\text{if }s = -1).
\end{array}
\end{aligned}
\end{align}

\begin{rema}
In this paper, we investigate integral $\htheta$-weight modules, although most of the discussion can be applied to non-integral $\htheta$-weight modules.
We have several reasons:
\begin{enumerate}
\item Our first motivation is to establish an analogue of some dualities in the $\imath$quantum setting. Then it suffices to consider
integral $\htheta$-weight modules since any integrable $\Uq$-module restricts to an integral $\htheta$-weight module.
\item As we see in Section \ref{sect:rep theory}, we have to consider a nontrivial condition on integral $\htheta$-weights to
obtain results analogous to the classical case. If we only consider integral $\htheta$-weight modules, the condition can be checked by looking at $\bvs$.
This makes the description much simpler.
\item When $\bk$ is algebraically closed and $\xi \neq 0$, the classification of all
finite dimensional simple $\Ui_{\vsPair}$-modules for a fixed $\vsPair$ reduces to that of
simple integrable modules as the parameters vary. See Subsection~\ref{sssect:non-integrable theory}.
\end{enumerate}
\end{rema}

For a $\htheta$-weight $\Ui_{\vsPair}$-module $M$, we can define its restricted dual by using the transpose in the previous subsection.
We consider $M^*$ as a $\Ui_{\vsPair'}$-module by the following action:
\begin{align*}
(x\phi)(m) := \phi(\tp{x}m).
\end{align*}
Then the \emph{restricted dual} $M^{\vee}$ is defined as a submodule of $M^*$ given by
\begin{align*}
M^{\vee} := \bigoplus_{\lbd} (M_{\lbd})^* \subseteq \Hom_{\bk}(M,\bk).
\end{align*}
The relations \eqref{eq:wt translation} imply that
$M^{\vee}$ is actually a $\Ui_{\vsPair'}$-submodule of $M^*$. Moreover,
$(M^{\vee})_{\lbd}=(M_{\lbd})^*$ for every $\htheta$-weight $\lbd$.
Thus $M\longmapsto M^{\vee}$ defines a contravariant functor between the
categories of $\htheta$-weight modules for $\Ui_{\vsPair}$ and $\Ui_{\vsPair'}$.
If $M$ is finite dimensional, then $M^{\vee}= \Hom_{\bk}(M,\bk)$ and the canonical map
$M\longrightarrow M^{\vee\vee}$ is a $\Ui_{\vsPair}$-isomorphism.

Next we introduce the notion of integrable modules. Since we would like to include the case $\xi = 0$ in our discussion, we need to take an approach different from the definition in \cite{watanabe2025}.

For $n \ge 0$, we define a polynomial $P_{n,\xi}(X)$ as follows:
\begin{align*}
P_{n,\xi}(X) = \prod_{k = 0}^n (X - [n - 2k]_{q,\xi}).
\end{align*}

\begin{defn} \label{defn:integrability}
Let $M$ be an integral $\htheta$-weight module of $\Ui$. We say that $M$ is \emph{integrable} if the following conditions hold:
\begin{enumerate}
  \item For $i \in \Ib$, both $E_i$ and $F_i$ act on $M$ locally nilpotently.
  \item For $k \in \Ict\setminus\{\tau(r)\}$, both $B_{\tau(k)}$ and $B_k$ act on $M$ locally nilpotently.
  \item Assume $s = -1$. If $m \in M$ satisfies $d_r m = q^km$, we have $P_{2n + k,\xi}(B_r)m = 0$ for $n \gg 0$.
\end{enumerate}
\end{defn}

Now we give the following characterization of integrability.

\begin{prop} \label{prop:characterization of integrability}
Let $M$ be an integral $\htheta$-weight module. The following are equivalent:
\begin{enumerate}
\item The module $M$ is integrable.
\item There exists a surjective $\Ui$-homomorphism $\tilde{M} \longrightarrow M$ from an integrable $\Uq$-module $\tilde{M}$.
\end{enumerate}
Moreover, the following assertions hold:
\begin{enumerate}[label=(\alph*)]
\item If $\xi \neq 0$, these are equivalent to Watanabe's definition (\cite{watanabe2025}*{Definition~3.3.4}).
\item If $M$ is finite dimensional, these are equivalent to the existence of an embedding of $M$ into a finite dimensional integrable $\Uq$-module.
\end{enumerate}
\end{prop}
\begin{proof}
 The implication (2) $\Longrightarrow$ (1) can be checked by direct computation. For (3) in Definition \ref{defn:integrability},
note that we only need to consider the case $(r,s) = (1,-1)$.

Next we prove (1) $\Longrightarrow$ (2). First we assume $\vs_- \neq 0$. Then condition (1) in Definition \ref{defn:integrability} implies that $M$ is a direct sum of finite dimensional highest weight $\Uq(\frl_{\bullet}^{\theta})$-modules. In particular
$M$ is generated by highest weight vectors with respect to $\Uq(\frlb^{\theta})$.

Let $m$ be such a highest weight vector of weight $\lbd \in X^{\imath}$. We also take $\tilde{\lbd} \in X^*$ which is a lift of $\lbd$
and satisfies $\tilde{\lbd}_k \gg \tilde{\lbd}_{k+1}$ for $k \in \Ic$.

Then, by the same argument as in the proof of \cite{kolb2014}*{Proposition 6.1}, we have $M_q(\tilde{\lbd}) \cong \Ui/J_{\lbd}$, where
\begin{itemize}
 \item $M_q(\tilde{\lbd})$ is a Verma module of $\Uq(\gl_N)$
of highest weight $\tilde{\lbd}$,
 \item $J_{\lbd}$ is a left ideal of $\Ui$ generated by $(E_i)_{i \in \Ib}$, $(D_j - \lbd(D_j))_{j \in \Jb}$ and $(d_k - \lbd(d_k))_{k \in \Jcp}$.
\end{itemize}
This isomorphism also implies that any highest weight $\Uq$-module is generated by the highest weight vector under the action of $\Ui$.

Now we have a nonzero homomorphism $f\colon M_q(\tilde{\lbd})\longrightarrow M$
by the universal property of $\Ui/J_{\lbd}$. To prove the statement,
it suffices to show that this homomorphism factors through the
finite dimensional quotient $L_q(\tilde{\lbd})$ of $M_q(\tilde{\lbd})$.

Let $v_0$ be the highest weight vector of $M_q(\tilde{\lbd})$
and consider $f_i = f(F_i^{\tilde{\lbd}_i - \tilde{\lbd}_{i + 1} + 1}v_0)$ for $i \in I$. If $i$ is in $\Ib$, we see that $f_i = 0$ since $m$ generates the finite dimensional highest weight $\Uq(\frlb^{\theta})$-module of weight $\lbd$. If $i$ is in $\Ic$ and satisfies $i\neq\tau(i)$,
$f_i$ is a scalar multiple of $B_i^{\tilde{\lbd}_i - \tilde{\lbd}_{i + 1} + 1}m$. By taking a sufficiently dominant $\tilde{\lbd}$, we see $f_i = 0$. We can also check $f_i = 0$ when $i = r = \tau(r)$ for sufficiently dominant $\tilde{\lbd}$, by considering the case $(r,s) = (1,-1)$.

Hence $f$ factors through the quotient of $M_q(\tilde{\lbd})$
by the submodule generated by $(F_i^{\tilde{\lbd}_i - \tilde{\lbd}_{i + 1} + 1})_{i \in I}$ under the action of $\Ui$, which is nothing but $L_q(\tilde{\lbd})$ by the discussion above.

If $\vs_+ \neq 0$ and $\vs_-=0$, the quantum transpose interchanges the two parameters and reduces the claim to the preceding case.

The case $\vsPair=(0,0)$ is treated in Subsubsection~\ref{ssect:xi = 0}.

The statement (a) follows from \cite{watanabe2025}*{Theorem~4.2.6 and Corollary~4.2.7}.

The statement (b) follows by using (1) $\Longleftrightarrow$ (2) for $M^{\vee}$ since
$M$ is integrable if and only if $M^{\vee}$ is integrable by definition.
\end{proof}

The following is an immediate corollary of the second condition:

\begin{coro}
The following statements hold:
\begin{enumerate}
 \item A simple integrable $\Ui$-module is finite dimensional.
 \item For an integrable $\Ui$-module $M$ and an integrable $\Uq$-module $N$, the tensor product $M\tensor N$ is an integrable $\Ui$-module.
\end{enumerate}
\end{coro}

Thus, to classify simple integrable $\Ui$-modules, we may restrict attention to
finite dimensional modules. We denote the category of finite dimensional
integrable $\Ui$-modules by $\rep_{q,\vsPair}^{\int}\Ui$.

\subsubsection{The case $\xi = 0$} \label{ssect:xi = 0}

Some of the results on $\imath$quantum groups used above require $\xi \neq 0$.
In this subsection we establish their analogues for $\xi = 0$.

In the following discussion, $\Ui_0$ denotes the universal algebra
defined by the generators and the relations in Subsubsection \ref{ssect:iquantum for nonnegative} and \ref{ssect:iquantum for -1}. Then we have
the homomorphism $i_{\vsPair}\colon \Ui_0\longrightarrow \Ui_{\vsPair}$ when $\vs_+\vs_- = 0$.
A key result in this case is the following.

\begin{prop} \label{lemm:stability of isomorphism class at 0}
Assume that $\vsPair$ is a parameter such that $\xi = \vs_+\vs_- = 0$.
Let $V$ be an integrable $\Uq$-module.
Then the isomorphism class of $i_{\vsPair}^*V$ is independent of $\vsPair$.
\end{prop}

We first study $i_{(0,0)}^*V$. To this end, we identify several elements of
$\Uq(\gl_{r + s + 1}\times \gl_r)$ that belong to $\Ui_{(0,0)}$.

\begin{lemm} \label{lemm:some simple elements at 0}
As a subalgebra of $\Uq(\gl_N)$, $\Ui_{(0,0)}$ contains the following elements:
\begin{gather*}
 c_k = D_k^{-1}D_{\pi(k)}\prod_{j = k + 1}^r (D_j^{-1}D_{\pi(j)})^{2^{j - k - 1}},\\
 c_{l+1}K_l^{-1}E_l,\quad F_lc_{l+1},\quad c_{l+1}K_{\tau(l)}^{-1}E_{\tau(l)},\quad F_{\tau(l)}c_{l+1},\\ F_r\quad (\text{if }s \ge 0),\quad  K_r^{-1}E_r\quad (\text{if }s \ge 0),
\end{gather*}
where $k \in \Jcp$ and $l \in \Jcp\setminus\{r\}$.
\end{lemm}
\begin{proof}
Note that $\Ui_{(0,0)}$ is invariant under the transpose. Assume $s \ge 0$. Since $B_r = F_r$, this implies that $qK_r^{-1}E_r = \tp{B_r} \in \Ui_{(0,0)}$.
Then we have
\begin{align*}
  \Ei_{r,r+1} = E_rK_{\bullet\cup \tau(r)}^{-1},\quad
  [B_r,\Ei_{r,r+1}]_q = \frac{K_r^{-1} - K_r}{q - q^{-1}}K_{\bullet\cup\tau(r)}^{-1},\\
  q[B_r,\tp{B_r}]_{q^{-2}}k_r\Kb^{-1} + [k_r\Kb^{-1};0]_{q,0} = \frac{K_{[r,\tau(r)]}^{-1}}{q - q^{-1}} = \frac{c_r}{q - q^{-1}}.
\end{align*}
If $s = -1$, we have $c_r = (q - q^{-1})B_r \in \Ui_{(0,0)}$ by definition.
Then we see $c_k \in \Ui_{(0,0)}$ by the following recursive formula:
\begin{align*}
 c_l = \frac{1}{q - q^{-1}}[[B_{\tau(l)},c_{l+1}]_{q^{-1}}, [c_{l+1},B_l]_{q^{-1}}]_{q^{2}} + c_{l+1}^2k_l^{-1}.
\end{align*}
We also see that the other elements are contained in $\Ui_{(0,0)}$ by using suitable quantum commutators. For example, we have
\begin{align*}
 F_{l}c_{l+1} = \frac{q[B_{l},c_{l+1}]_{q^{-1}}}{q - q^{-1}}.
\end{align*}
\end{proof}

Now we extend the pullback functor $i_{(0,0)}^*$ to $\rep_q^{\int}(\gl_{r+s+1}\times \gl_r)$.

\begin{lemm} \label{lemm:0 is quantum Levi}
The pullback $i_{(0,0)}^*\colon \rep_q^{\int}(\gl_{r+s+1}\times \gl_r) \longrightarrow \Ui_0\text{-}\mathrm{Mod}$
is fully faithful. Moreover $i_{(0,0)}^*W$ is simple if $W$ is a simple integrable $\Uq(\gl_{r+s+1}\times\gl_r)$-module.
\end{lemm}
\begin{proof}
Let $W$ and $W'$ be integrable $\Uq(\gl_{r+s+1}\times \gl_r)$-modules and let $T$ be a $\Ui_0$-homomorphism from $i_{(0,0)}^*W$
to $i_{(0,0)}^*W'$. Then $T$ intertwines the actions of $c_k^{-1}$ for $k \in \Jcp$. This implies that $T$ intertwines the actions of the subalgebra generated
by $\Ui_{(0,0)}$ and $\{c_k^{-1}\}_{k \in \Jcp}$. This subalgebra contains
\begin{align*}
  K_i^{-1}E_i,\quad F_i,\quad D_j^{\pm 1},\quad (D_kD_{\pi(k)}^{\pm 1})^{\pm 1},
\end{align*}
where $i \in I\setminus\{\tau(r)\},\,j \in \Jb,\,k \in \Jcp$. Since both $W$ and $W'$ are $\Uq(\mathfrak{h})$-weight modules,
this implies that $T$ also intertwines $\Uq(\mathfrak{h})$. Hence $T$ is an intertwiner of $\Uq(\gl_{r+s+1}\times \gl_r)$,
which proves the fullness of $i_{(0,0)}^*$. It is faithful by definition.

The same argument shows that the pullback preserves simplicity.
\end{proof}

\begin{proof}[Proof of Proposition \ref{lemm:stability of isomorphism class at 0}]
It suffices to show $i_{\vsPair}^*V \cong i_{(0,0)}^*V$ for a finite dimensional integrable $\Uq(\gl_N)$-module $V$.
Moreover it suffices to consider the case $\vs_- \neq 0$ since the other case can be reduced to
this case by using the transpose.

Consider $Z = D_{[1,r+s+1]}D_{[r+s+2,N]}^{-1}$. This is a central element of $\Uq(\gl_{r+s+1}\times \gl_r)$.
Thus the eigenspace $V_i = \mathrm{Ker} (Z - q^{i})$ in $V$ is a $\Ui_0$-submodule of $i_{(0,0)}^*V$.
Moreover the sum of $V_i$ for all $i \in \Z$ coincides with $V$.

Now consider the following subspace of $V$:
\begin{align*}
 \cl{F}_i = \bigoplus_{j \le i} V_j.
\end{align*}
Since $i_{\vsPair}(B_{\tau(r)}) = i_{(0,0)}(B_{\tau(r)}) - (-q)^{-s-1}\vs_- F_{\tau(r)}$
and $i_{\vsPair}(x) = i_{(0,0)}(x)$ for the other standard generators, we see that each $\cl{F}_i$
is a submodule of $i_{\vsPair}^*V$. Moreover its quotient
$\cl{F}_i/\cl{F}_{i - 1}$ is isomorphic to $V_i$ as a $\Ui_0$-module. Thus it suffices to show
that the filtration $\cl{F}$ splits. Indeed, choosing complements $W_i$ of $\cl{F}_{i-1}$ in $\cl{F}_i$ as $\Ui_0$-modules would give
\begin{align*}
 i_{\vsPair}^*V
= \bigoplus_{i \in \Z} W_i
\cong \bigoplus_{i \in \Z} \cl{F}_{i}/\cl{F}_{i - 1}
\cong \bigoplus_{i \in \Z} V_i
= i_{(0,0)}^*V.
\end{align*}

To see that $\cl{F}$ splits, we need the following equality:
\begin{align} \label{eq:hom space is classical at 0}
 \dim \Hom_{\Ui_0}(i_{\vsPair}^*V_1,i_{\vsPair}^*V_2) = \dim \Hom_{\Ui_0}(i_{(0,0)}^*V_1,i_{(0,0)}^*V_2),
\end{align}
where $V_1$ and $V_2$ are finite dimensional integrable $\Uq(\gl_N)$-modules. By Frobenius reciprocity, it suffices to treat the case
in which $V_1 = \mathbf{1}$ and $V_2$ is simple.
Then we can use Letzter's result on spherical representations \cite{letzter2000}*{Theorem 4.3}. To be precise,
we consider a base field $\tbk = \bk(x)$ and a parameter $\vsPair_x = (x,\vs_-)$.
By Letzter's result, we have
\begin{align*}
  \dim \Hom_{\Ui_{\vsPair_x}}(\mathbf{1},V_2)
= \dim \Hom_{\Uq(\gl_{r+s+1}\times\gl_r)}(\mathbf{1},V_2)
= \dim \Hom_{\Ui_0}(i_{(0,0)}^*V_1,i_{(0,0)}^*V_2).
\end{align*}
Specializing at $x = 0$ gives the inequality $\mathrm{LHS} \ge \mathrm{RHS}$ in \eqref{eq:hom space is classical at 0}.

On the other hand, by considering the filtration above on $V_2$, we see
\begin{align*}
 \dim \Hom_{\Ui_0}(i_{\vsPair}^*\mathbf{1},i_{\vsPair}^*V_2)
  &\le \sum_{i \in \Z} \dim \Hom_{\Ui_0}(i_{\vsPair}^*\mathbf{1}, \cl{F}_i/\cl{F}_{i - 1})\\
  &\le \sum_{i \in \Z} \dim \Hom_{\Ui_0}(i_{(0,0)}^*\mathbf{1},(V_2)_i)\\
  &= \dim \Hom_{\Ui_0}(i_{(0,0)}^*\mathbf{1},i_{(0,0)}^*V_2).
\end{align*}
This proves the equality.

The filtration $\cl{F}$ of $V$ has the following properties.
\begin{enumerate}
 \item $\cl{F}$ is finite in the sense that $\cl{F}_i = 0$ for $i \ll 0$ and $\cl{F}_i = V$ for $i \gg 0$.
 \item $\Hom_{\Ui_0}(\cl{F}_i/\cl{F}_j,\cl{F}_k/\cl{F}_l) = 0$ when $(j,i]\cap (l,k] = \emptyset$.
 \item $\dim \mathrm{End}_{\Ui_0}(V) = \sum_i \dim \mathrm{End}_{\Ui_0}(\cl{F}_i/\cl{F}_{i - 1})$.
\end{enumerate}
Property (1) follows from the finite dimensionality of $V$, and (2) follows from $\cl{F}_i/\cl{F}_{i -1} \cong V_i$.
Property (3) follows from \eqref{eq:hom space is classical at 0}.

We write $\cl{F}_{\infty}$ for $V$. For $i \le j$, we have
\begin{align*}
 \dim \Hom_{\Ui_0}(\cl{F}_j,\cl{F}_i)/\Hom_{\Ui_0}(\cl{F}_j,\cl{F}_{i - 1}) \le \dim \Hom_{\Ui_0}(\cl{F}_j,\cl{F}_i/\cl{F}_{i - 1}).
\end{align*}
Moreover, property (2) implies
\begin{align*}
 \dim \Hom_{\Ui_0}(\cl{F}_j,\cl{F}_i/\cl{F}_{i - 1}) \le \dim \Hom_{\Ui_0}(\cl{F}_i,\cl{F}_i/\cl{F}_{i - 1})
= \dim \mathrm{End}_{\Ui_0}(\cl{F}_i/\cl{F}_{i - 1}).
\end{align*}
Combining these inequalities and summing over $k \le i$ gives
\begin{align*}
 \dim \Hom_{\Ui_0}(\cl{F}_j,\cl{F}_i) = \sum_{k \le i} \dim \Hom_{\Ui_0}(\cl{F}_j,\cl{F}_k)/\Hom_{\Ui_0}(\cl{F}_j,\cl{F}_{k - 1}) \le \sum_{k \le i} \dim \mathrm{End}_{\Ui_0}(\cl{F}_k/\cl{F}_{k - 1}).
\end{align*}
By property (3), equality holds when $i = j = \infty$.
Hence equality holds in each inequality for $j = \infty$. This implies
\begin{align*}
 \dim \Hom_{\Ui_0}(\cl{F}_{\infty},\cl{F}_i) = \sum_{k \le i} \dim \mathrm{End}_{\Ui_0}(\cl{F}_k/\cl{F}_{k - 1}).
\end{align*}
By property (2), restriction along $\cl{F}_i \subset \cl{F}_j \subset \cl{F}_{\infty}$ induces injections
\begin{align*}
\Hom_{\Ui_0}(\cl{F}_{\infty},\cl{F}_i) \longrightarrow
\Hom_{\Ui_0}(\cl{F}_j,\cl{F}_i) \longrightarrow \mathrm{End}_{\Ui_0}(\cl{F}_i).
\end{align*}
The equality above and the upper bound for $\dim\mathrm{End}_{\Ui_0}(\cl{F}_i)$
show that both maps are isomorphisms.

Hence we can extend $\id_{\cl{F}_i}$ to a homomorphism $\cl{F}_{i+1}\longrightarrow \cl{F}_i$, which is the desired retraction.
\end{proof}

Now we prove various properties of $\Ui_{\vsPair}$ with $\xi = 0$, which are known for the case $\xi \neq 0$.

\begin{prop} \label{prop:fund for xi = 0}
When $\vsPair$ satisfies $\xi = \vs_+\vs_- = 0$, the following statements hold:
\begin{enumerate}
 \item The map $i_{\vsPair}\colon \Ui_0 \longrightarrow \Ui_{\vsPair}$ is an isomorphism.
 \item The equivalence (1) $\Longleftrightarrow$ (2) in Proposition \ref{prop:characterization of integrability}
holds for $\Ui_{\vsPair}$.
 \item We have an equivalence $\rep_q^{\int}(\gl_{r+s+1}\times\gl_r)\cong \rep_{q,\vsPair}^{\int}\Ui$ as $\bk$-linear categories.
In particular, any integrable $\Ui_{\vsPair}$-module is semisimple.
\end{enumerate}
\end{prop}
\begin{proof}
(1) It suffices to show that $i_{\vsPair}$ is injective. If $\vs_- \neq 0$, the usual argument applies (see, for example, \cite{kolb2014}).
For the other case, take $x \in \Ui_0$ satisfying $i_{\vsPair}(x) = 0$. Then Proposition \ref{lemm:stability of isomorphism class at 0}
implies that $i_{(0,1)}(x)= 0$ on any integrable $\Uq(\gl_N)$-module. Since such modules separate
elements of $\Uq(\gl_N)$, we have $i_{(0,1)}(x) = 0$ as an element of $\Uq(\gl_N)$. Since $i_{(0,1)}$ is
injective, we have $x = 0$.

(2) If $\vs_- \neq 0$, the discussion in the proof of Proposition \ref{prop:characterization of integrability} is valid.
Otherwise, note that the integrability of a $\Ui_{\vsPair}$-module depends only on its isomorphism class as a $\Ui_0$-module.
The result now follows from Proposition \ref{lemm:stability of isomorphism class at 0}.

(3) It suffices to consider the case $\vsPair = (0,0)$. The claim then follows from Lemma \ref{lemm:0 is quantum Levi} and (2).
\end{proof}

\input{rep.tex}

\input{main-bbl.tex}

\end{document}

%% file: intro.tex
\section{Introduction}

\subsection{Quantum symmetric pairs}
Let $\mathfrak{g}$ be a complex reductive Lie algebra with an involution
$\theta$, and let $\mathfrak{g}^{\theta}$ denote its fixed-point subalgebra.
A \emph{quantum symmetric pair} quantizes the inclusion
$\mathrm{U}(\mathfrak{g}^{\theta})\subset \mathrm{U}(\mathfrak{g})$ of universal enveloping
algebras. The quantum analogue of $\mathrm{U}(\mathfrak{g}^{\theta})$ is a right
coideal subalgebra $\Ui$ of the Drinfeld--Jimbo quantum group
$\Uq(\mathfrak{g})$. It is also called an \emph{\(\imath\)quantum group}.

Noumi and his collaborators studied early examples of quantum
symmetric pairs in connection with zonal spherical functions on
quantum symmetric spaces \cites{Nou96,NoSu95}. In particular, Noumi,
Dijkhuizen, and Sugitani used the reflection equation to construct a
family of quantum complex Grassmannians and identified the zonal
spherical functions with multivariable Askey--Wilson polynomials
\cite{NDS97}. Letzter gave a general construction of quantum symmetric pairs in finite type
\cites{letzter1999,Let02}. Kolb extended this construction to
involutions of the second kind for symmetrizable Kac--Moody algebras
\cite{kolb2014}.

Subsequent work has addressed both the structure of quantum symmetric
pairs and their applications to representation theory.
Bao and Wang developed the theory of $\imath$canonical bases
\cites{BaWa18,BaWa21}. The second author introduced $\imath$crystals
for certain quasi-split types to describe the behavior of these bases
at $q=\infty$ \cite{Wat24}. Kolb and Pellegrini constructed relative
braid group actions in several finite types and conjectured their
existence in arbitrary finite type \cite{kolb2011}. Dobson proved
the conjecture for types $\mathrm{AIII}$ and $\mathrm{AIV}$
\cite{Dob20}. Wang and Zhang proved it in all finite types using
quasi $K$-matrices \cite{wang2023}.

Bao and Wang used Schur duality for quantum symmetric pairs to give
a new formulation of Kazhdan--Lusztig theory for $\mathfrak{osp}$-modules
in BGG category~$\mathcal O$ \cite{BaWa18_NewAppKaz}.
Ehrig and Stroppel used parabolic category~$\mathcal O$ to categorify
coideal actions in skew Howe duality \cite{EhSt18}.

\subsection{Known results in type AIII}
For $r\geq 1$, $s\geq -1$, and $N=2r+s+1$, we write
$\mathrm{AIII}_{r,s}$ for the type of the symmetric pair
$(\gl_N,\gl_{r+s+1}\oplus\gl_r)$. Its Satake diagram is quasi-split
for $s=-1,0$ and has $s$ black nodes for $s>0$. When $s=-1$,
the diagram involution fixes the central white node $r$.
\begin{center}
\ifcsname Gin@rule@.pdf\endcsname\else
  \DeclareGraphicsRule{.pdf}{eps}{.xbb}{}
\fi
\includegraphics{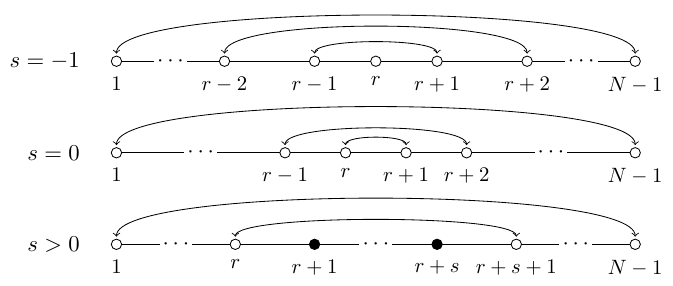}
\end{center}

The representations of these quantum symmetric pairs has been
studied in various settings.
\begin{itemize}
\item In \cite{ObSt05}, Oblomkov and Stokman constructed a family of
  finite dimensional irreducible representations for $s=-1$ over $\C$ with
  $0<q<1$ to realize Macdonald--Koornwinder polynomials as vector-valued
  spherical functions on quantum Grassmannians.
\item In \cite{AKR17}, Aldenhoven, Koelink, and Rom\'an also worked over
  $\C$ with $0<q<1$. They classified the finite dimensional simple
  modules for a right coideal subalgebra of $\Uq(\mathfrak{su}_3)$
  corresponding to $(r,s)=(1,0)$. They proved a multiplicity-free
  branching rule for certain parameters and showed that complete
  reducibility can fail for other parameters.
\item In \cite{watanabe2020}, the second author studied the case $s=0$
  over $\Q(p,q)$ with $p$ and $q$ independent. He proved complete
  reducibility in $\mathcal O^{\jmath}_{\mathrm{int}}$, classified its
  simple objects by highest weights, and constructed their
  $\jmath$-crystal bases.
\item In \cite{Wat21_ClaWeiMod}, the second author classified the
  finite dimensional simple classical weight modules for both
  quasi-split families at specific parameter values and showed that
  they are defined over $\C(q)$.
\item In \cite{stroppel2026}, Stroppel and Liao Wang studied the case
  $(r,s)=(2,-1)$ over $\C(q)$. They determined which of their
  \emph{good} Verma modules admit a finite dimensional simple quotient
  and classified the irreducible polynomial representations.
\item In \cite{LWang26}, Liao Wang used the Letzter map to obtain a weak
  triangular decomposition and a PBW basis over $\C(q)$ for both
  quasi-split families. He realized every finite dimensional irreducible
  weight module as a quotient of a Verma module.
\end{itemize}

Analogues of Schur--Jimbo duality \cite{Jim86} have also been studied
in this setting. Let $V$ be the vector representation of $\Uq(\gl_N)$.
The action on $V^{\otimes n}$ of the Hecke algebra of type~$A$ given by the
$R$-matrix extends to type~$B$ via a $K$-matrix on the first factor.
The reflection equation gives the additional braid relation.
The table lists double centralizer results for compatible parameters $p,\,q$.

\vspace{1mm}
\begin{center}
\begin{tabular}{@{}l@{\qquad}c@{\qquad}l@{}}
\toprule
Reference & Range of $s$ & Hecke parameters \\
\midrule
Bao--Wang \cite{BaWa18_NewAppKaz} & $s=-1,0$ & $p=q$ \\
Bao--Wang--Watanabe \cite{BWW18} & $s=-1,0$ & independent $p,q$ \\
Shen--Wang \cite{ShWa23} & $s\geq -1$ & independent $p,q$ \\
\bottomrule
\end{tabular}
\end{center}
\vspace{1mm}

For $s=0$, the second author identified the multiplicity spaces of the
Specht modules in tensor space \cite{watanabe2020}*{Appendix~A}.
Zhang \cite{Zha26} recovered quasi-split $\imath$Schur duality from
the geometric $\imath$Howe duality of Luo and Xu \cite{LuXu22}.

\subsection{Main results}
The preceding results raise two natural questions when the parameters are allowed to vary.
\begin{enumerate}
\item When is every finite dimensional integrable module completely reducible?
\item How do the parameters affect the classification of simple integrable modules?
\end{enumerate}
We answer both questions for all $r\geq1$ and $s\geq-1$.
Let $\bk$ be a field of characteristic zero and fix $q\in\bk^\times$
which is not a root of unity. We consider the coideal subalgebra
$\Ui_{\vsPair}\subset\Uq(\gl_N)$ with parameters
$\vsPair=(\vs_+,\vs_-)\in\bk^2$ and set $\xi=\vs_+\vs_-$.

We extend the notion of integrability in \cite{watanabe2025} to
include $\xi=0$. In this case the category of finite dimensional
integrable $\Ui_{\vsPair}$-modules is equivalent, as a $\bk$-linear
category, to the corresponding category for the standard quantum
Levi subalgebra $\Uq(\gl_{r+s+1}\times\gl_r)$
(Section~\ref{ssect:xi = 0}). This equivalence is the starting point
for our construction of modules at arbitrary parameters.

For every $\vsPair$, an integral $\htheta$-weight module is integrable
if and only if it is a quotient of the restriction of an integrable
$\Uq(\gl_N)$-module
(Proposition~\ref{prop:characterization of integrability}).
In particular, every simple integrable $\Ui_{\vsPair}$-module is
finite dimensional.

\smallskip
\noindent\textit{Complete reducibility.}
Every finite dimensional integrable $\Ui_{\vsPair}$-module is completely
reducible if and only if $\xi\notin -q^{2\Z}$
(Theorem~\ref{characterization of semisimplicity}).
We call such a parameter \emph{separating}.

\smallskip
\noindent\textit{Highest weights.}
Let $X^+_{r,s}$ denote the set of dominant integral weights for
$\gl_{r+s+1}\times\gl_r$ with respect to the positive roots chosen in
Section~\ref{sect:preliminaries}. Each $\Lbd\in X^+_{r,s}$ determines
a dominant integral weight $[\Lbd]_\xi$ for $\Ui_{\vsPair}$.
A Verma module of integral highest weight has a nonzero finite dimensional
quotient if and only if its highest weight is of this form
(Corollary~\ref{coro:characterization of verma admitting fin dim quotients}).
The distinct weights
$[\Lbd]_\xi$ parametrize the simple integrable modules up to isomorphism
(Corollary~\ref{coro:classification of simple integrable modules}).
The module corresponding to $[\Lbd]_\xi$ is the unique simple quotient
$\Li[\Lbd]$ of the Verma module $\Mi[\Lbd]$. The map
$\Lbd\mapsto[\Lbd]_\xi$ is injective precisely when $\xi$ is separating.

If $\bk$ is algebraically closed and $\xi\neq0$, we also classify
\emph{all} finite dimensional simple $\Ui_{\vsPair}$-modules by dominant
almost integral weights
(Proposition~\ref{prop:classification of finite dimensional simple modules}).

\smallskip
\noindent\textit{Classical modules.}
For each $\Lbd\in X^+_{r,s}$ we construct an integrable
$\Ui_{\vsPair}$-module $\Vi(\Lbd)$, called the \emph{classical module}
associated with $\Lbd$ (Definition~\ref{defn:classical module}).
It is an analogue of the simple $\gl_{r+s+1}\oplus\gl_r$-module
of highest weight $\Lbd$ and has the same dimension.
Its highest weight is $[\Lbd]_\xi$ and its unique simple quotient
is $\Li[\Lbd]$. For separating $\xi$ we have
$\Vi(\Lbd)\cong\Li[\Lbd]$. In general, $\Vi(\Lbd)$ may be reducible
and may depend on the choice of $\Lbd$ above $[\Lbd]_\xi$.

\smallskip
\noindent\textit{Quantum Schur duality of type B.}
In our normalization, the distinguished generator $T_0$ of the
type~$B$ Hecke algebra $\cl H^B_{n,\bk}(\xi)$ satisfies
$(T_0-\xi)(T_0+1)=0$. By Ariki's criterion
\cite{ariki1994a}*{Main Theorem}, this algebra is semisimple if and only
if $\xi\neq -q^{2j}$ for all integers $j$ with $|j|<n$.
Under this condition Theorem~\ref{thrm:schur duality of type B}
gives the decomposition into simple
$(\Ui_{\vsPair},\cl H^B_{n,\bk}(\xi))$-bimodules
\[
  V^{\otimes n}\cong
  \bigoplus_{\Lbd\in\bip{r+s+1,r}{n}}
  \Vi(\Lbd)\otimes S_{\bk}^{\Lbd}.
\]
Here the sum runs over bipartitions of $n$ whose components have at
most $r+s+1$ and $r$ parts, respectively, and $S_{\bk}^{\Lbd}$ is
the corresponding Specht module. In particular, even at
$\xi=-q^{2j}$, this result applies in every degree $1\leq n\leq |j|$.
The Hecke algebra is semisimple in every degree precisely when
$\xi$ is separating.

\smallskip
\begin{samepage}
\noindent\textit{Comparison with the quantum parabolic category~$\cl O$.}
For separating $\xi$, the branching rule and the tensor product
multiplicities agree with those for the classical pair
(Propositions~\ref{prop:interlacing law} and~\ref{prop:littlewood-richardson}).
Motivated by the work of De~Commer, Neshveyev, Tuset, and Yamashita
on quantizations of symmetric spaces \cites{DCNTY19,MR4585468},
we use the first author's classification \cite{hoshino2026} to show
that the category of finite dimensional integrable $\Ui_{\vsPair}$-modules
is equivalent, as a right $\rep_q^{\mathrm{int}}(\gl_N)$-module category,
to an explicit full subcategory of quantum parabolic category~$\cl O$
(Theorem~\ref{thrm:comparison with parabolic category O}).\par
\end{samepage}

\subsection{Strategy of the proofs}
We first establish a weak triangular decomposition of $\Ui_{\vsPair}$
(Theorem~\ref{thrm:weak triangular decomposition}).
Our approach to highest weights does not require a quantum Cartan
subalgebra in the sense of Letzter \cite{Let19}. Inspired by the
second author's work on classical weight modules \cite{Wat21_ClaWeiMod},
we use certain elements $t_1,\ldots,t_r$ together with the toral
generators to define highest weights. The $t_k$ need not commute in $\Ui_{\vsPair}$, but they act as
commuting operators on each maximal $\htheta$-weight space.
The advantage of this choice is that
we can study a Verma module one simple root direction at a time.
On the corresponding subspaces we obtain actions of
$\Uq(\mathfrak{sl}_2)$ or of the coideal algebras of types
$\mathrm{AIII}_{1,0}$ and $\mathrm{AIII}_{2,-1}$. These low-rank
cases give necessary conditions on the highest weight for the Verma
module to admit a nonzero finite dimensional quotient
(Proposition~\ref{prop:necessary condition for general type}).

To prove sufficiency for integral weights, we replace $\vsPair$ by
$x\vsPair$ while keeping $q$ fixed. For each $\Lbd\in X^+_{r,s}$ we
construct a simple module over $\bk(x)$ with a free $\bk[x]$-form.
At $x=0$ this form specializes to the restriction of the simple
quantum Levi module of highest weight $\Lbd$. At $x=1$ it gives
the classical module $\Vi(\Lbd)$, hence the desired finite dimensional
quotient of $\Mi[\Lbd]$. Our parametrization also ensures that the
weights $[\Lbd]_\xi$ take values in $\bk$, so that highest weight
vectors of simple integrable modules can be chosen over $\bk$ itself.

For separating $\xi$, quantum Schur duality implies that every tensor power
of $V$ is semisimple over $\Ui_{\vsPair}$. Twists by powers of the quantum
determinant then give complete reducibility for restrictions of simple
integrable $\Uq(\gl_N)$-modules. The general case follows from
Proposition~\ref{prop:characterization of integrability}. Conversely,
for each $\xi\in -q^{2\Z}$ we show that a nonsplit extension exists.

\subsection*{Use of AI}
We used AI to assist with checking mathematical arguments and computations, proofreading and revising the manuscript, searching for related literature, performing systematic replacements in the source files, and preparing the figures.

\subsection*{Acknowledgments}
The second author was supported by JSPS KAKENHI Grant Number JP24K16903.
This collaboration grew out of an intensive course given by the second author at the Graduate School of Mathematical Sciences, The University of Tokyo, in December 2025.
We thank Noriyuki Abe for organizing the course and the Graduate School for its hospitality.

%% file: rep.tex
\section{Commutation relations}
\label{sect:commutation relations}

The purpose of this section is to establish commutation relations
among distinguished elements of $\Ui$. We use these relations in two
ways. First, we use them to reorder products of generators so that
the upper triangular generators appear on the right. This yields a
\emph{weak triangular decomposition} of $\Ui$. Second, by working modulo
suitable left ideals generated by upper triangular elements, we obtain
simpler relations on the action of the distinguished elements
on highest weight and extremal weight spaces of Verma modules.

\subsection{\texorpdfstring{$\Ui$ over a polynomial ring}{U\textasciicircum i over a polynomial ring}}

Let $\cl{A}$ be the polynomial algebra over $\bk$ in two variables $\vs_+,\vs_-$. We consider a $\bk$-algebra automorphism $\dagger$ of $\cl{A}$ given by
\begin{align*}
  \dg{\vs_+} = \vs_-,\quad
  \dg{\vs_-} = \vs_+.
\end{align*}

We define the \emph{$\cl{A}$-form} $\Ui_{\cl{A}}$ as the universal $\cl{A}$-algebra with the generators and relations
introduced in Section \ref{ssect:iquantum for nonnegative} and Section \ref{ssect:iquantum for -1}. We also consider various subalgebras of $\Ui_{\cl{A}}$, like $\Ui_{\cl{A}}(\frlb^{\theta})$ generated by
$(d_k^{\pm 1})_{k \in \Jcp}\cup (D_j^{\pm 1})_{j \in \Jb}\cup (E_i)_{i \in \Ib}\cup (F_i)_{i \in \Ib}$.

Then we have a $\bk$-algebra anti-automorphism $\dagger$ on $\Ui_{\cl{A}}$, extending the involution on $\cl{A}$, given by
\begin{align*}
  \dg{x} &:= \tp{x}\quad \text{ for } \quad x = D_j,d_k, E_i, F_i,\\
  \dg{B_l} &:= \tp{B_l}\quad (l \in \Ict\setminus\{r\}),\\
  \dg{B_r} &:=q^{-1}[[\Fb]_q^<,B_{\tau(r)}]_q\Kb k_r^{-1} \quad (s \ge 0),\\
  \dg{B_{\tau(r)}} &:= (-q)^{-(s + 2)}[[\Fb]_q^>,B_r]_qk_r\Kb \quad (s \ge 0),\\
  \dg{B_r} &:= B_r \quad (s = -1).
\end{align*}
We say that $x \in \Ui_{\cl{A}}$ is \emph{symmetric} if $\dg{x} = x$. The elements $D_j$ and $d_k$ are symmetric.
Since $\dagger$ is involutive and anti-multiplicative, $x + \dg{x}, \dg{x}x$ and $[x,\dg{x}]_a$ are symmetric for $x \in \UiA$ and $a \in \bk$. 

\subsection{Distinguished elements} \label{ssect:distinguished vectors}
We consider the following elements:
\begin{align*}
 H_r &:=
 \begin{cases}
     [B_r,[[\Fb]_q^<,B_{\tau(r)}]_q]_q & (s \ge 0),\\
     B_r & (s = -1),
 \end{cases}\\
 H_k &:= \Ti_k\Ti_{k + 1} \cdots \Ti_{r - 1}(H_r) \quad (k \in \Ict\setminus\{r\}),\\
 \Ei_{k,j} &:=
 \begin{cases}
     [B_{[\tau(r),\tau(k)]}]_{q^{-1}}^{>} & (k \in \Jcp,\,j = \tau(r),\,s \ge 0),\\
     [F_j,\Ei_{k,j+1}]_q & (k \in \Jcp,\,r + 1 \le j < \tau(r)).
 \end{cases}\\
 \Ei_{k,k+1} &:= B_{\tau(k)} \quad (k \in \Ict\setminus\{r\}),\\
 \tEi_{k,k+1} &:= [\Ei_{k,k+1},H_{k+1}]_{q^{-1}} \quad (k \in \Ict\setminus\{r\}).
\end{align*}
We also consider the following elements:
\begin{align*}
   \Ei_{l,k} &:= [B_{[\tau(k-1),\tau(l)]}]_{q^{-1}}^>\quad (l, k \in \Ict \text{ with }l < k),\\
   \tEi_{l,k} &:= [\Ei_{l,k},H_k]_{q^{-1}}.
\end{align*}

The elements $H_k$ will play the role of Cartan-type generators in the
highest weight theory developed in the next section.
Note that $H_r$ is symmetric as an element of $\UiA$, though $H_k$ need not be symmetric for $k \in \Ict\setminus\{r\}$.

The elements $\Ei_{l,k}$ are upper triangular root vector analogues,
whereas $\tEi_{l,k}$ measure their failure to $q$-commute with $H_k$.
The latter elements are needed because the commutation of $H_k$ with the
upper triangular generators does not close among the $\Ei_{l,k}$ alone.

\subsection{Exact relations}

We now establish the exact relations needed for the straightening procedure.

\begin{lemm} \label{lemm:commutation relations between f and ei}
Assume $s > 0$. For $i \in \Ib, j \in \Jb, k \in \Ict$, the following quantum commutation relations hold:
\begin{align*}
  [F_i,\Ei_{k,j}]_{q^a}
  &=
  \begin{cases}
    0 & (i<j-1\ \text{with }a=0),\\
    \Ei_{k,j-1} & (i=j-1\ \text{with }a=1),\\
    0 & (i=j\ \text{with }a=-1),\\
    0 & (i>j\ \text{with }a=0),
  \end{cases}\\
  [E_i,\Ei_{k,j}]
  &=
  \begin{cases}
    0 & (i < j),\\
    \Ei_{k,j+1}K_i^{-1}, & (i=j),\\
    0 & (i> j).
  \end{cases}
\end{align*}
\end{lemm}

\begin{proof}
The statement follows by direct computation.
For the case $i = j + 1$ in the first formula, note
\begin{align*}
  [y,[x,[y,z]_q]_q] = 0
\end{align*}
when $S_2(y,x) = S_2(y,z) = [x,z] = 0$,
which follows from (\ref{eq:expanding qSerre polynomial}).
\end{proof}

\begin{lemm} \label{lemm:commutation between f and h}
Assume $s > 0$. For $i \in \Ib\setminus\{r + 1\}$ and $k \in \Jcp$, we have
\begin{align*}
  [F_i,H_k] = [E_i,H_k] = 0.
\end{align*}
For $i = r + 1$, we have $[E_{r+1},H_k],\, [F_{r+1},H_k] \in \UiA(\lthetab)$.
\end{lemm}
\begin{proof}
  By direct computation using (\ref{eq:expanding qSerre polynomial}). 
\end{proof}

In this section, we sometimes abbreviate $\Ib$ to $\bullet$
and $\Ib\setminus\{r + 1\}$ to $\bullet\setminus r + 1$. For example,
\begin{align*}
  x_{\bullet}^< &= x_{\Ib}^< = x_{r + 1}x_{r + 2}\cdots x_{\tau(r) - 1}\\
  x_{\bullet\setminus r + 1}^< &= x_{\Ib\setminus \{r + 1\}}^<
  = x_{r + 2}x_{r + 3}\cdots x_{\tau(r) - 1}.
\end{align*}

The commutation relations between $H_k$ and $\Ei_{l,l+1}$
with $1 \le l \le r - 1$
are easy to describe:

\begin{lemm} \label{lemm:commutation relation of ei_l and h_k}
Assume $s \ge 0$.
For $1 \le k \le r$ and $1 \le l \le r - 1$, we have
\begin{align*}
  \Ei_{l,l+1}H_k =
  \begin{cases}
    H_k\Ei_{l,l+1} & k > l + 1,\\
    q^{-1}H_k\Ei_{l,l+1} + \tEi_{l,l+1} & k = l + 1,\\
    qH_k\Ei_{l,l+1} - q^2\tEi_{l,l+1}k_l & k = l,\\
    H_k\Ei_{l,l+1} & k < l.
  \end{cases}
\end{align*}
\end{lemm}
\begin{proof}
Note that we have
\begin{align*}
  H_k = [[B_{[k,r]}]_q^>,\Ei_{k,r+1}]_q.
\end{align*}
Hence the formula for $k > l + 1$ follows directly from the defining relations. For the case of $k < l$,
we can see $[\Ei_{l,l+1},[B_{[k,r]}]_q^>] = 0$ directly from the defining relations and $[\Ei_{l,l+1},\Ei_{k,r+1}] = 0$
by using (\ref{eq:expanding qSerre polynomial}).

The formula for $k = l + 1$ follows by definition of $\tEi_{l,l+1}$.

Now assume $k = l$. In this case we have $[\Ei_{l,l+1},\Ei_{l,r+1}]_q = 0$. Hence we have
\begin{align*}
  [\Ei_{l,l+1},H_l]_q
  &= [[\Ei_{l,l+1},[B_{[l,r]}]_q^>],\Ei_{l,r+1}]_{q^2} \\
  &= -q[[B_{[l+1,r]}]_q^>k_l,\Ei_{l,r+1}]_{q^2}
  = -q^2\tEi_{l,l+1}k_l.
\end{align*}
\end{proof}

Next we consider the commutation relations between $H_k$ and
$\tEi_{l,l+1}$. The following case is most important.

\begin{lemm} \label{lemm:qSerre for h and tei}
Assume $s \ge 0$. For $2 \le k \le r$, we have
\begin{align*}
  [\tEi_{k-1,k},H_k]_{q}
  &=S_2(H_k,\Ei_{k-1,k}) \\
  &=-\frac{1}{[2]_q}
    [[[[B_{[k,r]}]_q^>,H_k]_{q^{-1}},\Ei_{k,r+1}],\Ei_{k-1,k}]_{q^2} \\
  &\qquad +q^{-2}(q^2-q^{-2})H_k\Ei_{k-1,k}k_{[k,r]}\Kb^{-1} \\
  &\qquad\qquad -q^{-2}(q^2-q^{-2})[B_{[k,r]}]_q^>[\Ei_{k,r+1},\Ei_{k-1,k}]_{q^3}k_{[k,r]}\Kb^{-1}.
\end{align*}
\end{lemm}
\begin{proof}
We only consider the case of $s > 0$. The case of $s = 0$ can be proved by a similar argument.

It suffices to consider the case of $k = r$ since we have
\begin{align*}
  &\Ti_{k}\Ti_{k-1}\Ti_{k+1}\Ti_k\cdots\Ti_{r-1}\Ti_{r-2}(H_r) = H_k,\\
  &\Ti_{k}\Ti_{k-1}\Ti_{k+1}\Ti_k\cdots\Ti_{r-1}\Ti_{r-2}(k_r) = k_{[k,r]},\\
  &\Ti_{k}\Ti_{k-1}\Ti_{k+1}\Ti_k\cdots\Ti_{r-1}\Ti_{r-2}(\Ei_{r-1,r}) = \Ei_{k-1,k},\\
  &\Ti_{k}\Ti_{k-1}\Ti_{k+1}\Ti_k\cdots\Ti_{r-1}\Ti_{r-2}(\Ei_{r,r+1}) = \Ei_{k,r+1},\\
  &\Ti_{k}\Ti_{k-1}\Ti_{k+1}\Ti_k\cdots\Ti_{r-1}\Ti_{r-2}(B_r)
  = [B_{[k,r]}]_q^>.  
\end{align*}
Set
\begin{align*}
  x:=B_r,
  \qquad
  y:=\Ei_{r,r+1}=[[\Fb]_q^<,B_{\tau(r)}]_q,
  \qquad
  z:=\Ei_{r-1,r} = B_{\tau(r)+1}.
\end{align*}
Then
\begin{align*}
  H_r=[x,y]_q,
  \qquad
  \tEi_{r-1,r}=-q^{-1}[[x,y]_q,z]_q.
\end{align*}
Using $[x,z] = 0$, we have
\begin{align*}
  [\tEi_{r - 1,r},H_r]_{q}
  &= [[\tEi_{r - 1,r},x]_q,y]_q + q[x,[\tEi_{r-1,r},y]]\\
  &= -q^{-1}[[[[x,y]_q,x]_q,z]_q,y]_q - [x,[[[x,y]_q,z]_q,y]].
\end{align*}
We compute these two terms separately.

For the first, we consider the following expression for $[x,y]_q$:
\begin{align*}
  [x,y]_q &= [B_r,[[\Fb]_q^<,B_{\tau(r)}]_q]_q\\
          &=[[B_r,[\Fb]_q^<]_q,B_{\tau(r)}]_q + q[[\Fb]_q^<,[B_r,B_{\tau(r)}]].
\end{align*}
Since $S_2(B_r,[\Fb]_q^<) = 0$, we have
\begin{align*}
  [[x,y]_q,x]_q = -[[B_r,[\Fb]_q^<]_q,[B_r,B_{\tau(r)}]]_{q^2}
  +q[[[\Fb]_q^<,[B_r,B_{\tau(r)}]],B_r]_q.
\end{align*}
Using the commutation relation between $B_r$ and $B_{\tau(r)}$,
we also have
\begin{align*}
  [[B_r,B_{\tau(r)}],z]_q = q^{-1}(q - q^{-1})z[\Eb]_{q^{-1}}^>k_r. 
\end{align*}
Since $z$ commutes with $B_r$ and $[\Fb]_q^<$,
\begin{align*}
  [[[x,y]_q,x]_q,z]_q
  =q^{-1}&(q - q^{-1})B_{\tau(r) + 1}\\
  &\times \left(-[[B_r,[\Fb]_q^<]_q,[\Eb]_{q^{-1}}^>k_r]_{q^2} + q[[[\Fb]_q^<,[\Eb]_{q^{-1}}^>k_r],B_r]_q \right).
\end{align*}
Now, using
\begin{align*}
  [\Fb]_q^< = \cl{T}_{w_{\bullet\setminus r + 1}}(F_{r + 1}),\quad
  [\Eb]_{q^{-1}}^> = \cl{T}_{w_{\bullet\setminus r + 1}}(E_{r + 1}),\quad
  B_r = \cl{T}_{w_{\bullet\setminus r + 1}}(B_r),
\end{align*}
we have
\begin{align*}
  [[[x,y]_q,x]_q,z]_q
  &= -q^{-1}(q^2 - q^{-2})B_rB_{\tau(r) + 1}k_r\Kb^{-1},\\
  -q^{-1}[[[[x,y]_q,x]_q,z]_q,y]_q &= q^{-2}(q^2 - q^{-2})H_rB_{\tau(r) + 1}k_r\Kb^{-1}\\
  &\quad - q^{-2}(q^2 - q^{-2})B_r[\Ei_{r,r + 1},B_{\tau(r) + 1}]_{q^3}k_r\Kb^{-1}.
\end{align*}

For the second term, use $[x,z] = 0$ to derive
\begin{align*}
  [[[x,y]_q,z]_q,y] = \frac{1}{[2]_q}\left([S_2(y,x),z]_{q^2} - [x,S_2(y,z)]_{q^2}\right).
\end{align*}
Since $y = (\cl{T}_{\bullet}^>)^{-1}(B_{\tau(r)})$
and $z = (\cl{T}_{\bullet}^>)^{-1}(B_{\tau(r) + 1})$, we have
\begin{align*}
  S_2(y,z) = (\cl{T}_{\bullet}^>)^{-1}(S_2(B_{\tau(r)},B_{\tau(r) + 1})) = 0.
\end{align*}
Hence
\begin{align*}
  -[x,[[[x,y]_q,z]_q,y]] &= -\frac{1}{[2]_q}[x,[S_2(y,x),z]_{q^2}]\\
  &=-\frac{1}{[2]_q}[[B_r,[H_r,\Ei_{r,r+1}]_{q^{-1}}],B_{\tau(r)+1}]_{q^2}\\
  &=-\frac{1}{[2]_q}[[[B_r,H_r]_{q^{-1}},\Ei_{r,r+1}],B_{\tau(r)+1}]_{q^2}.
\end{align*}
We obtain the statement by combining these results.
\end{proof}
\begin{lemm} \label{lemm:symmetric element}
Assume $s \ge 0$ and $r \ge 2$. The following element is symmetric:
\begin{align*}
  [B_{r - 1},[[[B_r,H_r]_{q^{-1}},\Ei_{r,r+1}],B_{\tau(r)+1}]_{q^2}]_{q^2}.
\end{align*}
\end{lemm}

\begin{proof}
Using $\Ei_{r,r+1} = q\dg{B_r}k_r\Kb^{-1}$,
we rewrite
\begin{align*}
  [[B_r,H_r]_{q^{-1}},\Ei_{r,r+1}]
  &= [[B_r,H_r]_{q^{-1}},q\dg{B_r}k_r\Kb^{-1}] \\
  &= q[[B_r,H_r]_{q^{-1}},\dg{B_r}]_{q^{-3}}k_r\Kb^{-1} \\
  &= q\dg{[B_r,[H_r,\dg{B_r}]_{q^{-1}}]_{q^{-3}}}k_r\Kb^{-1} \\
  &= \dg{[B_r,[H_r,q\dg{B_r}k_r\Kb^{-1}]_{q^{-1}}]}.
\end{align*}
These expressions show that this element is symmetric. Also note that it commutes with $k_{r-1}$. Hence it suffices to show that
$[B_{r-1},[x ,B_{\tau(r) + 1}]_{q^2}]_{q^2}$ is symmetric
when $x$ is symmetric and commutes with $k_{r - 1}$.

First, using the commutation relation between $B_{r - 1}$
and $B_{\tau(r) + 1}$, we have
\begin{align*}
[x,[B_{r - 1},B_{\tau(r) + 1}]] = 0.
\end{align*}
Hence we have
\begin{align*}
  [B_{r-1},[x,B_{\tau(r)+1}]_{q^2}]_{q^2}
  =[[B_{r-1},x]_{q^2},B_{\tau(r)+1}]_{q^2}.
\end{align*}
Then
\begin{align*}
 \dg{B_{r-1}}=q^{-1}B_{\tau(r)+1}k_{r-1}^{-1},\quad
 \dg{B_{\tau(r) + 1}} = q^{-1}B_{r - 1}k_{r - 1}
\end{align*}
imply the claim, by using $[x, k_{r - 1}] = 0$ again.
\end{proof}

We next compute the commutators among the elements $H_k$.
These elements are not mutually commuting in $\Ui$ in general.

\begin{lemm} \label{lemm:commutation between h for non-negative s}
Assume $s \ge 0$. For $1 \le l < k \le r$, we have
\begin{align*}
  [H_k,H_l]
=& -q^{-1}(q - q^{-1})H_k[B_{[l,k-1]}]_q^>\Ei_{l,k}k_{[k,r]}\Kb^{-1}
  + q^{-1}(q - q^{-1})[B_{[l,k-1]}]_q^>\Ei_{l,k}H_k k_{[k,r]}\Kb^{-1}\\
  & -(q - q^{-1})[H_k,[B_{[l,k-1]}]_q^>]_{q}\tEi_{l,k} + (q - q^{-1})[B_{[l,k-1]}]_q^>[\tEi_{l,k},H_k]_{q}.
\end{align*}
\end{lemm}

\begin{proof}
First we consider the case of $(k,l) = (r,r-1)$.
Since we have
\begin{align*}
  H_{r-1}
  &= [[B_r,B_{r-1}]_q,\Ei_{r-1,r+1}]_q \\
  &= [[B_r,\Ei_{r - 1,r + 1}]_q,B_{r - 1}]_q + [B_r,[B_{r - 1},\Ei_{r - 1,r + 1}]]_{q^2}\\
  &= [\tEi_{r-1,r},B_{r-1}]_q + H_rk_{r-1}^{-1},
\end{align*}
we can expand $[H_r,H_{r-1}]$ as follows:
\begin{align*}
  [H_r,H_{r-1}]
  &= [H_r,[\tEi_{r-1,r},B_{r-1}]_q] \\
  &= q^{-2}[H_r,[B_{r-1},[H_r,B_{\tau(r)+1}]_q]_q] - (q-q^{-1})[H_r,B_{r-1}\tEi_{r-1,r}].
\end{align*}

For the first term, use (\ref{eq:expanding qSerre polynomial})
with $[H_r,[B_{r-1},B_{\tau(r)+1}]] = 0$ to rewrite
\begin{align*}
  [H_r,[B_{r-1},[H_r,B_{\tau(r)+1}]_q]_q]
  &=\frac{1}{[2]_q}[B_{r-1},S_2(H_r,B_{\tau(r)+1})]_{q^2}
   -\frac{1}{[2]_q}[S_2(H_r,B_{r-1}),B_{\tau(r)+1}]_{q^2} \\
  &=\frac{1}{[2]_q}\left([B_{r - 1},S_2(H_r,B_{\tau(r) + 1})]_{q^2} - \dg{[B_{r - 1},S_2(H_r,B_{\tau(r) + 1})]_{q^2}} \right).
\end{align*}
By Lemma \ref{lemm:symmetric element}, this is a linear combination
of anti-symmetric parts of
\begin{align*}
  [B_{r-1},H_rB_{\tau(r)+1}k_r\Kb^{-1}]_{q^2},
  \qquad
  [B_{r-1},B_r[\Ei_{r,r+1},B_{\tau(r)+1}]_{q^3}k_r\Kb^{-1}]_{q^2}.
\end{align*}
We write $x\sim y$ when $x - \dg{x} = y - \dg{y}$. Then
\begin{align*}
  [B_{r-1},H_rB_{\tau(r)+1}k_r\Kb^{-1}]_{q^2}
  &\sim - q^2H_rB_{\tau(r) + 1}k_r\Kb^{-1}B_{r - 1}\\
  &\sim - q^3H_rB_{r - 1}B_{\tau(r) + 1}k_r\Kb^{-1}
\end{align*}
and
\begin{align*}
 [B_{r-1},B_r[\Ei_{r,r+1},B_{\tau(r)+1}]_{q^3}k_r\Kb^{-1}]_{q^2}
 &=[B_{r-1},[B_r\Ei_{r,r+1},B_{\tau(r)+1}]_{q^3}]_{q^3}k_r\Kb^{-1}\\
 &\sim 0.
\end{align*}

For the second term, expand
\begin{align*}
  [H_r,B_{r-1}\tEi_{r-1,r}]
  = [H_r,B_{r-1}]_{q}\tEi_{r-1,r}
   - B_{r-1}[\tEi_{r-1,r},H_r]_{q}.
\end{align*}
Now we see the statement for $(k,l) = (r,r-1)$.
For the general case, use the following relations:
\begin{align*}
\begin{cases}
  \Ti_{k-1}\Ti_{k-2}(H_{k-1}) = H_{k - 2},\\
  \Ti_{k-1}\Ti_{k-2}(H_k) = H_{k - 1},
\end{cases}\quad
\begin{cases}
  \Ti_{l-1}(H_l) = H_{l-1},\\
  \Ti_{l-1}(H_k) = H_k.
\end{cases}
\end{align*}
\end{proof}

Similarly we have the following commutation relations among the $H_k$ in the case of $s = -1$.

\begin{lemm} \label{lemm:commuting relations of h for negative s}
Assume $s = -1$.
For $1 \le l < k \le r$, we have
\begin{align*}
[H_k,H_l] =(q-q^{-1})\xi[B_{[l,k-1]}]^>_q E^\imath_{l,k}-(q-q^{-1})[H_k,[B_{[l,k-1]}]^>_q]_q\tEi_{l,k}.
\end{align*}
\end{lemm}
\begin{proof}
By using (\ref{eq:expanding qSerre polynomial}), we see that $H_r = B_r$ commutes with $[B_{r+1},[B_r,B_{r-1}]_q]_q$.
Hence we obtain the commutation relation of $H_r$ and $H_{r-1}$. 
The general case follows from this case by using the relative braid group action.
\end{proof}

\subsection{Weak triangular decomposition}

We now apply the preceding commutation relations to obtain a
triangular-type factorization.  We call it weak because we prove only
the surjectivity of the multiplication map
and do not claim that it is an isomorphism or that the ordered
monomials form a PBW basis.

Let $\UiA(\frb^-)$ be the $\cl{A}$-subalgebra of $\UiA$
generated by $D_j^{\pm 1}, d_j^{\pm 1}, H_k, F_i, B_k$ and $\UiA(\frn^+)$
be the $\cl{A}$-subalgebra of $\UiA$ generated by $E_i, \Ei_{k,k+1}$ and $\tEi_{k,k+1}$.
The main result of this subsection is the following weak form of the triangular decomposition:

\begin{thrm} \label{thrm:weak triangular decomposition}
$\UiA = \UiA(\frb^-)\UiA(\frn^+)$.
\end{thrm}
\begin{rema}
For the quasi-split cases $s=0$ and $s=-1$, Wang uses the Letzter map
to construct a weak triangular decomposition and a corresponding PBW
basis \cite{LWang26}*{Theorem~4.2}. We have not checked whether
Wang's decomposition agrees with ours.
\end{rema}

We first treat the case $s \ge 0$ and return to $s = -1$ below.

To prove this theorem, we consider the following generating subsets of $\UiA(\frb^-), \UiA(\frn^+)$ and $\UiA$:
  \begin{align*}
    X &= \{F_i\}_{i \in \Ib} \cup \{D_j^{\pm 1}\}_{j \in \Jb} \cup \{B_k\}_{k \in \Ict} \cup \{H_k\}_{k \in \Ict} \cup \{d_k^{\pm 1}\}_{k \in \Jcp},\\
    Y &= \{E_i\}_{i \in \Ib} \cup \{\Ei_{k,k+1}\}_{k \in \Ict} \cup \{\tEi_{l,l+1}\}_{l \in \Ict\setminus\{r\}},\\
    Z &= X \cup Y.
  \end{align*}
Let $X^{\star},\,Y^{\star}$ and $Z^{\star}$ be the sets of finite words in the alphabets $X, \,Y$ and $Z$ respectively.
Note that these finite words naturally define elements of $\UiA$. The empty word corresponds to $1$.

We assign degrees to the words by requiring $\deg(ww') = \deg(w) + \deg(w')$
and
\begin{align*}
  \deg (E_i) &= \deg (F_i) = 0,\quad i \in \Ib,\\
  \deg(D_j^{\pm 1}) &= 0,\quad j \in \Jb,\\
  \deg(d_k^{\pm 1}) &= 0,\quad k \in \Jcp,\\
  \deg(B_k) &= 1,\quad k \in \Ict,\\
  \deg(\Ei_{k,k+1}) &= 1,\quad k \in \Ict,\\
  \deg(\tEi_{l,l+1}) &= 2(r - l) + 1,\quad l \in \Ict\setminus\{r\},\\
  \deg(H_k) &= 2(r - k) + 2,\quad k \in \Ict.
\end{align*}

Now we consider the following filtrations on $\UiA(\frb^-), \UiA(\frn^+)$ and $\UiA$:
\begin{align*}
  \cl{X}_n &= \mathrm{span}_{\cl{A}} \{x \mid x \in X^{\star},\, \deg(x) \le n\} \subset \UiA(\frb^-),\\
  \cl{Y}_n &= \mathrm{span}_{\cl{A}} \{y \mid y \in Y^{\star},\, \deg(y) \le n\} \subset \UiA(\frn^+),\\
  \cl{Z}_n &= \mathrm{span}_{\cl{A}} \{z \mid z \in Z^{\star},\, \deg(z) \le n\} \subset \UiA.
\end{align*}
These filtrations are exhaustive, i.e., we have
\begin{align*}
\sum_n \cl{X}_n = \UiA(\frb^-),\quad \sum_n \cl{Y}_n = \UiA(\frn^+),\quad \sum_n \cl{Z}_n = \UiA.
\end{align*}
Therefore the following proposition implies Theorem \ref{thrm:weak triangular decomposition}.

\begin{prop}
For any $d \ge 0$, we have
\begin{align*}
  \cl{Z}_d = \sum_{n + m \le d} \cl{X}_m\cl{Y}_n.
\end{align*}
\end{prop}
\begin{proof}
We argue by induction on $d$. If $d = 0$, we have $\cl{Z}_0 = \UiA(\lthetab)$. Hence the triangular decomposition of
the usual quantum enveloping algebras implies the statement.

Next we consider the induction step. Assume the statement holds for $0,1,\dots, d-1$. It suffices to show
\begin{align} \label{eq:commutation between x and y}
y_1y_2\cdots y_t x_1 x_2\cdots x_p \in \sum_{n + m \le d} \cl{X}_{m}\cl{Y}_{n}.
\end{align}
when $\deg(y_1y_2\cdots y_t) + \deg(x_1x_2\cdots x_p) = d$.

We use induction on $p$. It suffices to consider the case of $p = 1$ since,
after verifying this case, we see
\begin{align*}
  y_1y_2\cdots y_tx_1x_2\cdots x_p \in \sum_{n + m \le \deg(y_1y_2\cdots y_tx_1)} \cl{X}_m\cl{Y}_nx_2x_3\cdots x_p
\end{align*}
together with the induction hypothesis on $d$. Then we can use the induction hypothesis on $p$ to complete the induction step.

Now we have three cases for $p = 1$: $\deg(x_1) = 0$, $x_1 = H_k$ with $k \in \Jcp$ and $x_1 = B_k$ with $k \in \Ict$.
In most cases, our basic strategy is to show
\begin{align} \label{eq:basic strategy for triangle decomposition}
  [y_t,x_1]_{q^a} \in \sum_{m > 0} \cl{Z}_{\deg(y_tx_1) - m}\cl{Y}_m + \Ui_{\cl{A}}(\htheta).
\end{align}
Then we can use induction on $t$ to prove (\ref{eq:commutation between x and y}) for $p = 1$, together with the induction hypothesis on $d$.
For $x_1 = B_k$, this argument breaks down, and we use the case $x_1 = H_k$ instead.

\subsubsection*{\underline{The case of $\deg(x_1) = 0$}}

We prove (\ref{eq:basic strategy for triangle decomposition}) in this case.
If $x_1 = D_j$ with $j \in \Jb$ or $x_1 = d_k^{\pm1 }$ with $k \in \Jcp$, use the defining relations.
Assume $x_1 = F_i$ with $i \in \Ib$. If $y_t = E_{i'}$ with $i' \in \Ib$,
use the defining relations. If $y_t = \Ei_{k,j}$ with $k \in \Jcp, j \in \Jb$, use Lemma \ref{lemm:commutation relations between f and ei}. If $y_t = \Ei_{k,k+1}$
with $k \in \Jcp$, use the defining relations. If $y_t = \tEi_{l,l+1}$ with $l \in \Jcp\setminus\{r\}$,
use the defining relations and Lemma \ref{lemm:commutation between f and h}, which shows $[F_i,H_{l+1}] \in \cl{Z}_0$.

\subsubsection*{\underline{The case of $x_1 = H_k$}}

We prove (\ref{eq:basic strategy for triangle decomposition}) in this case.
If $y_t = E_i$ with $i \in \Ib$, use Lemma \ref{lemm:commutation between f and h}.
If $y_t = \Ei_{l,l+1}$ with $l \in \Jcp\setminus\{r\}$, use Lemma \ref{lemm:commutation relation of ei_l and h_k}.

To deal with $y_t = \Ei_{r,r+1}$, we consider the quantum commutation relation between $\Ei_{r,\pi(r)-1} = B_{\tau(r)}$ and $H_k$. If $k = r$, we have
\begin{align*}
  &(s > 0)\quad [B_{\tau(r)},H_r]_{q}
  = [B_{\tau(r)},[B_r,\Ei_{r,r+1}]_q]_{q}
  = [[B_{\tau(r)},B_r],\Ei_{r,r+1}]_{q^2}
  \in \cl{Z}_1,\\
  &(s = 0)\quad [B_{\tau(r)},H_r]_{q} = -qS_2(B_{\tau(r)},B_r) = q[2]_q(\xi k_r^{-1} + q^{-2}k_r)B_{\tau(r)} \in \cl{Z}_1.
\end{align*}
If $s = 0$, this is nothing but (\ref{eq:basic strategy for triangle decomposition}). If $s > 0$, 
we see (\ref{eq:basic strategy for triangle decomposition}) using Lemma \ref{lemm:commutation relations between f and ei} and Lemma \ref{lemm:commutation between f and h}.

If $k < r$ and $s > 0$, we have
\begin{align*}
  [B_{\tau(r)},H_k]_{q^{-1}}
  &= [B_{\tau(r)},[[B_{[k,r]}]_q^>,\Ei_{k,r+1}]_q]_{q^{-1}}\\
  &= [[B_{\tau(r)},[B_{[k,r]}]_q^>],\Ei_{k,r+1}] + [[B_{[k,r]}]_q^>,[B_{\tau(r)},\Ei_{k,r+1}]_{q^{-1}}]_q.
\end{align*}
This shows (\ref{eq:basic strategy for triangle decomposition}). If $s = 0$, we have
\begin{align*}
  H_{r-1}
  &= [[B_r,B_{r-1}]_q,[B_{\tau(r - 1)},B_{\tau(r)}]_{q^{-1}}]_q\\
  &= [[B_r,[B_{\tau(r-1)},B_{\tau(r)}]_{q^{-1}}]_q,B_{r-1}]_q + [B_r,[B_{r-1},[B_{\tau(r-1)},B_{\tau(r)}]_{q^{-1}}]]_{q^{2}}\\
  &= -q^{-1}[[B_r,[B_{\tau(r)},B_{\tau(r-1)}]_q]_q,B_{r-1}]_q + H_rk_{r-1}^{-1}.
\end{align*}
Then (\ref{eq:expanding qSerre polynomial}) and the defining relations imply
\begin{align*}
  [B_{\tau(r)},[B_r,[B_{\tau(r)},B_{\tau(r-1)}]_q]_q] = -\frac{1}{[2]_q}[S_2(B_{\tau(r)},B_r),B_{\tau(r-1)}]_{q^2}.
\end{align*}
Then, using the defining relations and the relative braid group action, we see (\ref{eq:basic strategy for triangle decomposition}).

Next we assume $y_t = \tEi_{l,l+1}$ with $l \in \Jcp\setminus\{r\}$. At first we consider the case of $l = k - 1$. Note that we have
\begin{align*}
 (s > 0)\quad [B_r,H_{r}]_{q^{-1}}
  &= [B_r,[[B_r,F_{r+1}]_q,\Ei_{r,r+2}]_q]_{q^{-1}} + q[B_r,[F_{r+1},[B_r,\Ei_{r,r+2}]]]_{q^{-1}}\\
  &= q^{-1}[[B_r,F_{r+1}]_q,[B_r,\Ei_{r,r+2}]]_{q^2} + q[B_r,[F_{r+1},[B_r,\Ei_{r,r+2}]]]_{q^{-1}},\\
 (s = 0)\quad [B_r,H_{r}]_{q^{-1}}
  &= -[2]_q(qk_r + q^{-3}\xi k_r^{-1})B_r.
\end{align*}
Therefore, using $\Ti_l(\UiA(\lthetab)) = \UiA(\lthetab)$ for $1 \le l \le r - 1$, we see
\begin{align*}
  [[B_{[k,r]}]_q^>,H_k]_{q^{-1}} = \Ti_k\Ti_{k + 1}\cdots \Ti_{r - 1}([B_r,H_r]_{q^{-1}}) \in \cl{Z}_{\deg(B_k) + \cdots + \deg(B_r) + \deg(H_k) - 1}.
\end{align*} 
Then Lemma \ref{lemm:qSerre for h and tei} implies (\ref{eq:basic strategy for triangle decomposition}).
In the case of $k = l$, we have
\begin{align*}
  [H_k,\tEi_{k,k+1}]_{q^{-1}} = -q^{-1}[[H_k,H_{k+1}],\Ei_{k,k+1}] -q^{-1} [H_{k+1},[H_k,\Ei_{k,k+1}]_{q^{-1}}]_q.
\end{align*}
Hence Lemma \ref{lemm:commutation relation of ei_l and h_k}, Lemma \ref{lemm:commutation between h for non-negative s} and the discussion for case of $l = k-1$ imply
(\ref{eq:basic strategy for triangle decomposition}). Finally we consider the cases of $k \neq l,l+1$. In this case
Lemma \ref{lemm:commutation relation of ei_l and h_k} implies
\begin{align*}
  [H_k,\tEi_{l,l+1}] = [\Ei_{l,l+1},[H_k,H_{l+1}]]_{q^{-1}}.
\end{align*}
Again Lemma \ref{lemm:commutation between h for non-negative s} shows (\ref{eq:basic strategy for triangle decomposition}).

\subsubsection*{\underline{The case of $x_1 = B_k$}}
We prove (\ref{eq:commutation between x and y}) for $x_1 = B_k$ by induction on $t$.

If $y_t = E_i$ with $i \in \Ib$, use the defining relations to prove (\ref{eq:basic strategy for triangle decomposition}).

If $y_t = \Ei_{l,l+1}$ with $l \in \Jcp$ and $(k,l) \neq (r,r)$, we can use (\ref{eq:basic strategy for triangle decomposition}) which follows from the defining relations.
If $k = l = r$, since $[B_r,\Ei_{r,r+1}]_q = H_r$ in this case, the claim follows from the case $x_1 = H_r$
and the induction hypothesis on $t$.

If $y_t = \tEi_{l,l+1}$ and $k < r$, we have
\begin{align*}
  [B_k,\tEi_{l,l+1}]_{q^a} =
  \begin{cases}
    0 & (k \ge l + 2 \text{ with }a = 0),\\
    0 & (k = l + 1 \text{ with }a = 1),\\
    -q^{-1}H_k + q^{-1}H_{k+1}k_l^{-1} & (k = l \text{ with }a = -1),\\
    0 & (k \le l - 1 \text{ with }a = 0).
  \end{cases}
\end{align*}
Hence we can use the case of $x_1 = H_k$ and the induction hypothesis on $d$.

If $k = r$ and $l = r-1$, use the discussion in the case of $x_1 = H_r,\,y_t = \tEi_{k-1,k}$ to see (\ref{eq:basic strategy for triangle decomposition}).

To deal with the case $k = r$ and $l < r-1$, we compute $[B_r,H_{r-1}]_{q^a}$. In the case $s > 0$, we see that
\begin{align*}
  H_{r-1}
  =& [[[B_r,B_{r-1}]_{q^{-1}},F_{r+1}]_q,\Ei_{r-1,r+2}]_q + (q^{-1} - q)[B_{r-1}[B_r,F_{r+1}]_q,\Ei_{r-1,r+2}]_q\\
   & + q[F_{r+1}, [[B_r,B_{r-1}]_q,E^\imath_{r-1,r+2}]]\\
  =& [[[B_r,B_{r-1}]_{q^{-1}},F_{r+1}]_q,\Ei_{r-1,r+2}]_q + q(q^{-1} - q)[B_{r-1},\Ei_{r-1,r+2}][B_r,F_{r+1}]_q\\
   & + q[F_{r+1},[[B_r,B_{r-1}]_q,E^\imath_{r-1,r+2}]] +(q^{-1} - q)B_{r-1}\tEi_{r-1,r}\\
   & - q(q^{-1}-q)B_{r-1}[F_{r+1},[B_r,\Ei_{r-1,r+2}]].
\end{align*}
Applying the relative braid group action, we obtain
\begin{align*}
  [B_r,H_{l + 1}] \in \cl{Z}_{\deg(B_r) + \deg(H_{l+1})-1} + \cl{A}[B_{[l+1,r]}]_q^>\tEi_{l+1,r}.
\end{align*}
On the other hand, we have
\begin{align*}
  [B_r,\tEi_{l,l+1}] = [\Ei_{l,l+1}, [B_r,H_{l+1}]]_{q^{-1}}.
\end{align*}
This proves (\ref{eq:basic strategy for triangle decomposition}) in this case. If $s = 0$,
we can use the following presentation to apply a similar argument:
\begin{align*}
  H_{r-1} = H_rk_{r-1} - q^{-1}[[[B_r,B_{r+1}]_q,B_{r-1}]_{q^{-1}},B_{r+2}]_q + q^{-1}(q - q^{-1})[B_{r-1}[B_r,B_{r+1}]_q,B_{r+2}]_q.
\end{align*}
\end{proof}

For the case of $s = -1$, we can use the same argument. In this case the generating sets $X,\,Y,\,Z$ are as follows:
  \begin{align*}
    X &= \{B_k\}_{k \in \Ict\setminus\{r\}} \cup \{H_k\}_{k \in \Ict} \cup \{d_k\}_{k \in \Jcp} \cup \{d_k^{-1}\}_{k \in \Jcp},\\
    Y &= \{\Ei_{k,k+1}\}_{k \in \Ict\setminus\{r\}} \cup \{\tEi_{l,l+1}\}_{l \in \Ict\setminus\{r\}},\\
    Z &= X \cup Y.
  \end{align*}
We also record the degree of each element:
\begin{align*}
  \deg(d_k^{\pm 1}) &= 0,\quad k \in \Jcp,\\
  \deg(B_k) &= 1,\quad k \in \Ict\setminus\{r\},\\
  \deg(\Ei_{k,k+1}) &= 1,\quad k \in \Ict\setminus\{r\},\\
  \deg(\tEi_{k,k+1}) &= 2(r - k),\quad k \in \Ict\setminus\{r\},\\
  \deg(H_k) &= 2(r - k) + 1,\quad k \in \Ict.
\end{align*}

\subsection{Relations modulo left ideals generated by upper triangular elements}
The exact relations of the previous subsections contain many terms
which vanish on a highest weight vector.  It is therefore more natural
for the applications to Verma modules to work modulo the left ideals
generated by the relevant upper triangular elements.

We introduce the following left ideals of $\UiA$:
\begin{align*}
  \UiA\frN^+_{[l,r]} &:= \sum_{k \in [l,r-1]}\UiA\Ei_{k,k+1} + \sum_{k \in [l,r-1]}\UiA\tEi_{k,k+1} \quad (l \in \Jcp),\\
  \UiA\frN_{l,\bullet}^+ &:=
  \begin{cases}
  \sum_{k \in [l,r]} \UiA\Ei_{k,r+1} + \sum_{i \in \Ib} \UiA E_i & (s \ge 0),\\
  0 & (s = -1),
  \end{cases}.
\end{align*}
Note that we have $\Ti_l\Ti_{l+1}\cdots \Ti_{r-1}(\UiA\frN_{r,\bullet}^+) \subset \UiA\frN_{l,\bullet}^+$.
Also note that we have
\begin{align*}
  B_{\tau(r)}B_r^n \in \UiA\frN_{r,\bullet}^+ \qquad (n\ge 0,\,s > 0).
\end{align*}
from the defining relations.

\begin{lemm}
Assume $s > 0$.
For $n\ge 0$, we have
\begin{align*}
  [\Eb]_{q^{-1}}^< k_r^{-1}\Fb^> B_r^n
  &\equiv k_r^{-1} K_{\bullet\setminus r+1}[K_{r+1};0]_q B_r^n \mod \UiA\frN_{r,\bullet}^+,\\
  [\Eb]_{q^{-1}}^> k_r\Fb^>B_r^n
  &\equiv (-q)^{-s+1} k_r K_{\bullet\setminus r+1}^{-1}[K_{r+1};0]_q B_r^n \mod \UiA\frN_{r,\bullet}^+,
\end{align*}
where $\bullet\setminus r + 1$ abbreviates $\Ib\setminus\{r + 1\}$.
\end{lemm}
\begin{proof}
Set
\begin{align*}
  X_i^< := [E_{[r+1,i]}]_{q^{-1}}^<,
  \qquad
  X_i^> := [E_{[r+1,i]}]_{q^{-1}}^>.
\end{align*}
Note the following recursive formulas:
\begin{align*}
  X_{i+1}^<=[X_i^<,E_{i+1}]_{q^{-1}},
  \qquad
  X_{i+1}^>=[E_{i+1},X_i^>]_{q^{-1}}.
\end{align*}
Using these relations, we compute
\begin{align*}
  X_{i+1}^<F_{[r,i+1]}^>B_r^n
  &= [X_i^<,E_{i+1}]_{q^{-1}}F_{[r,i+1]}^>B_r^n \\
  &\equiv [X_i^<,[K_{i+1};0]_q]_{q^{-1}}F_{[r,i]}^>B_r^n \\
  &\equiv K_{i+1}X_i^<F_{[r,i]}^>B_r^n \mod \UiA\frN_{r,\bullet}^+,
\end{align*}
and
\begin{align*}
  X_{i+1}^>F_{[r,i+1]}^>B_r^n
  &= [E_{i+1},X_i^>]_{q^{-1}}F_{[r,i+1]}^>B_r^n \\
  &\equiv -q^{-1}K_{i+1}^{-1}X_i^>F_{[r,i]}^>B_r^n \mod \UiA\frN_{r,\bullet}^+.
\end{align*}
Iterating these identities gives the two congruences in the statement for every $n\ge 0$.
\end{proof}

Define
\begin{align*}
  X_n:=B_{\tau(r)}F_\bullet^>B_r^n.
\end{align*}

\begin{lemm}
Assume $s \ge 0$. For $n\ge 1$,  we have
\begin{align*}
  X_{n+1}-[2]_qB_rX_n+B_r^2X_{n-1}
  &\equiv (-q)^{-s-3}\xi [2]_q k_r^{-1}\Kb B_r^n +(-q)^{-s+1}[2]_q k_r\Kb^{-1}B_r^n\\
  &\mod \UiA\frN_{r,\bullet}^+
\end{align*}
\end{lemm}

\begin{proof}
If $s = 0$, the statement follows from the defining relation.

Assume $s > 0$. Using the commutation relation between $B_r$ and $B_{\tau(r)}$ and the $q$-Serre relation between
$B_r$ and $F_{r + 1}$, expand
\begin{align*}
  [B_r,B_{\tau(r)}]\Fb^>B_r^n
  &= B_rX_n-B_{\tau(r)}F_{\bullet\setminus r + 1}^>B_rF_{r + 1}B_r^n\\
  &= B_rX_n-\frac{1}{[2]_q}B_{\tau(r)}F_{\bullet\setminus r + 1}^>(B_r^2F_{r + 1} + F_{r + 1}B_r^2)B_r^{n - 1}.
\end{align*}
We then rewrite the second term to obtain
\begin{align*}
  B_rX_n-\frac{1}{[2]_q}\left(X_{n+1}+B_r^2X_{n-1}\right)
  +\frac{1}{[2]_q}\left(B_r[B_r,B_{\tau(r)}] + [B_r,B_{\tau(r)}]B_r\right)\Fb^>B_r^{n-1}.
\end{align*}
Hence we have
\begin{align*}
  X_{n + 1} - [2]_qB_rX_n + B_r^2X_{n - 1}
  = (B_r[B_r,B_{\tau(r)}] + [B_r,B_{\tau(r)}]B_r)\Fb^>B_r^{n-1} - [2]_q[B_r,B_{\tau(r)}]\Fb^>B_r^n
\end{align*}
Now the claim follows from the previous lemma.
\end{proof}

\begin{lemm} \label{lemm:commutation relations between br and hr}
Assume $s \ge 0$ and $k \in \Jcp$. We have
\begin{align*}
  [[B_{[k,r]}]_q^>,H_k]_{q^{-1}}
  \equiv -[2]_q(qk_{[k,r]}\Kb^{-1} + q^{-3}\xi k_{[k,r]}^{-1}\Kb)[B_{[k,r]}]_q^> \mod \UiA\frN_{k,\bullet}^+.
\end{align*}
\end{lemm}
\begin{proof}
Since $\Ti_k\Ti_{k+1}\cdots \Ti_{r-1}(B_r) = [B_{[k,r]}]_q^>$ and $\Ti_k\Ti_{k+1}\cdots \Ti_{r-1}(H_r) = H_k$,
it suffices to show
\begin{align*}
  [B_r,H_r]_{q^{-1}}
  \equiv -[2]_q(qk_r\Kb^{-1} + q^{-3}\xi k_r^{-1}\Kb) B_r \mod \UiA\frN_{r,\bullet}^+.
\end{align*}

If $s = 0$, the statement follows from the defining relation.
Assume $s > 0$. Recall
\begin{align*}
  H_r=[B_r,[[F_{\bullet}]_q^<,B_{\tau(r)}]_q]_q.
\end{align*}
Using the commutation relation between $B_r$ and $B_{\tau(r)}$, we first rewrite
\begin{align*}
  H_rB_r
  &\equiv -q\,B_rB_{\tau(r)}[F_{\bullet}]_q^<B_r
     +q^2B_{\tau(r)}[F_{\bullet}]_q^<B_r^2
     \mod \UiA\frN_{r,\bullet}^+,\\
  B_rH_r
  &\equiv q^2B_rB_{\tau(r)}[F_{\bullet}]_q^<B_r
  \mod \UiA\frN_{r,\bullet}^+.
\end{align*}
Hence
\begin{align*}
  [B_r,H_r]_{q^{-1}}
  \equiv q[2]_qB_rB_{\tau(r)}[F_{\bullet}]_q^<B_r
   -qB_{\tau(r)}[F_{\bullet}]_q^<B_r^2
   \mod \UiA\frN_{r,\bullet}^+.
\end{align*}
Since $B_{\tau(r)}F_{\sigma(\tau(r) - 1)}\cdots F_{\sigma(r + 1)}B_r^n \in \UiA\frN_{r,\bullet}^+$ for a nontrivial permutation $\sigma$ on $\Ib$, we have
\begin{align*}
  B_{\tau(r)}[\Fb]_q^<B_r^n \equiv (-q)^{(s - 1)}B_{\tau(r)}\Fb^>B_r^n
  \mod \UiA\frN_{r,\bullet}^+.
\end{align*}
Hence, combining with $X_0 \equiv 0 \mod \UiA\frN_{r,\bullet}^+$,
we have
\begin{align*}
  [B_r,H_r]_{q^{-1}} &\equiv (-q)^s(X_2-[2]_qB_rX_1+B_r^2X_0)\\
  &\equiv -q^{-3}\xi [2]_q k_r^{-1}\Kb B_r
  - q[2]_q k_r\Kb^{-1}B_r \mod \UiA\frN_{r,\bullet}^+.
\end{align*}
\end{proof}

The preceding calculation suggests correcting $H_k$ by a Cartan term.
We introduce the following element:
\begin{align*}
  t_r
  &:=
  \begin{cases}
  H_r+ [k_r\Kb^{-1};0]_{q,\xi}& (s \ge 0),\\
  B_r & (s = -1),
  \end{cases}\\
  t_k &:= \Ti_k\Ti_{k+1}\cdots\Ti_{r-1}(t_r)\qquad (k \in \Ict\setminus\{r\}).
\end{align*}

These elements satisfy, modulo the upper triangular
ideal, the same inhomogeneous $q$-Serre relation as the rank-one
generator:

\begin{lemm} \label{lemm:qSerre for t and ei}
Assume $s \ge -1$. For $k \in \Jcp\setminus\{1\}$, we have
\begin{align*}
  S_2\bigl(t_k,\Ei_{k-1,k}\bigr)
  \equiv \xi \Ei_{k-1,k}
  \mod \UiA\frN_{k-1,\bullet}^+.
\end{align*}
\end{lemm}

\begin{proof}
If $s = -1$, the statement follows from the defining relations by
using the relative braid group action.

Next we assume $s \ge 0$. In this case we have
\begin{align*}
  S_2(H_k,\Ei_{k-1,k})
  &\equiv -\frac{1}{[2]_q}
    [[[[B_{[k,r]}]_q^>,H_k]_{q^{-1}},\Ei_{k,r+1}],\Ei_{k-1,k}]_{q^2} \\
  &\qquad +q^{-2}(q^2-q^{-2})H_k\Ei_{k-1,k}k_{[k,r]}\Kb^{-1} \mod \UiA\frN_{k-1,\bullet}^+.
\end{align*}
by Lemma \ref{lemm:qSerre for h and tei}.
For the first term, we have
\begin{align*}
  [[[B_{[k,r]}]_q^>,H_k]_{q^{-1}},\Ei_{k,r+1}]
  &\equiv -\Ei_{k,r+1}[[B_{[k,r]}]_q^>,H_k]_{q^{-1}} \\
  &\equiv -q^{-1}[2]_qH_k(q^{-2}k_{[k,r]}\Kb^{-1} +\xi k_{[k,r]}^{-1}\Kb) \mod \UiA\frN_{k,\bullet}^+.
\end{align*}
Since $\UiA\frN_{k,\bullet}^+\Ei_{k - 1,k} \subset \UiA\frN_{k-1,\bullet}^+$, we have
\begin{align*}
  S_2(H_k,\Ei_{k-1,k})
  &\equiv q^{-1}[H_k(q^{-2}k_{[k,r]}\Kb^{-1} + \xi k_{[k,r]}^{-1}\Kb),\Ei_{k - 1,k}]_{q^2} \\
  &\hspace{15em}+ q^{-1}(q^2 - q^{-2})H_kk_{[k,r]}\Kb^{-1}\Ei_{k-1,k}\\
  &\equiv [H_k,\Ei_{k-1,k}]_{q^{-1}}k_{[k,r]}\Kb^{-1} + \xi[H_k,\Ei_{k-1,k}]_qk_{[k,r]}^{-1}\Kb\\
  &\mod \UiA\frN_{k-1,\bullet}^+.
\end{align*}
On the other hand, for arbitrary $u$ and $v$, we have
\begin{align*}
  &S_2\left(H_k+u k_{[k,r]}\Kb^{-1}+v k_{[k,r]}^{-1}\Kb,\Ei_{k-1,k}\right)\\
  &\qquad = S_2(H_k,\Ei_{k-1,k}) - u(q - q^{-1})[H_k,\Ei_{k - 1,k}]_{q^{-1}}k_{[k,r]}\Kb^{-1}\\
  &\qquad\quad {}+ v(q - q^{-1})[H_k,\Ei_{k - 1,k}]_qk_{[k,r]}^{-1}\Kb\\
  &\qquad\quad {}- uv(q - q^{-1})^2\Ei_{k - 1,k}.
\end{align*}
Now we obtain the statement by setting
\begin{align*}
  u=\frac{1}{q-q^{-1}},
  \qquad
  v=-\frac{\xi}{q-q^{-1}}.
\end{align*}
\end{proof}

\begin{lemm} \label{lemm:symmetricity on chain space}
For $k \in \Jcp$, we have $t_k \equiv \dg{t_k} \mod \UiA\frN_{[k,r]}^+$.
\end{lemm}
\begin{proof}
By downward induction on $k$.
If $k = r$, we have $\dg{t_r} = t_r$ by definition.

Next assume that the statement holds for $k = l + 1$ with $l < r$. Using the defining relations, we have
\begin{align*}
  t_l = [\Ei_{l,l+1},[t_{l+1},B_l]_q]_{q^{-1}} + t_{l+1}k_l.
\end{align*}
Hence, to see the statement for $k = l$, it suffices to show that the first term in the right-hand side is symmetric modulo $\UiA\frN_{[l,r]}^+$.
Since $\dg{B_l} = q^{-1}\Ei_{l,l+1}k_l^{-1}$ and $\dg{\Ei_{l,l+1}} = q^{-1}B_lk_l$, we have
\begin{align*}
  [\Ei_{l,l+1},[t_{l+1},B_l]_q]_{q^{-1}} &\equiv \Ei_{l,l+1}t_{l+1}B_l - q\Ei_{l,l+1}B_lt_{l+1}\\
                                         &\equiv \Ei_{l,l+1}t_{l+1}B_l - q[k_l;0]_{q}t_{l+1} - qB_l\Ei_{l,l+1}t_{l+1}\\
                                         &\equiv \Ei_{l,l+1}t_{l+1}B_l - q[k_l;0]_{q}t_{l+1} \mod \UiA\frN_{[l,r]}^+,\\
  \dg{[\Ei_{l,l+1},[t_{l+1},B_l]_q]_{q^{-1}}} &\equiv \Ei_{l,l+1}\dg{t_{l+1}}B_l - q\dg{t_{l+1}}\Ei_{l,l+1}B_l\\
                                              &\equiv \Ei_{l,l+1}\dg{t_{l+1}}B_l - q\dg{t_{l+1}}[k_l;0]_q\\
                                              &\equiv \Ei_{l,l+1}\dg{t_{l+1}}B_l - q[k_l;0]_q\dg{t_{l+1}} \mod \UiA\frN_{[l,r]}^+.
\end{align*}
The claim follows from $\UiA\frN_{[l+1,r]}^+B_l \subset \UiA\frN_{[l+1,r]}^+$.
\end{proof}

\section{Verma modules and their quotients} \label{sect:rep theory}

In this section, we classify the finite dimensional simple integrable
$\Ui$-modules by their highest weights. We first study Verma modules
in low rank and use these results to obtain necessary conditions for
a Verma module to admit a nonzero finite dimensional quotient.
We then construct the classical modules by specialization from the
function field and show that every dominant integral highest weight
occurs.

\subsection{Verma modules}

We follow the usual highest weight approach by introducing Verma modules and studying
their quotients. First we define weights and weight vectors:

\begin{defn}
A \emph{weight} is a pair $(\lbd,\mu)$ of a $\htheta$-weight $\lbd$ and $\mu \in \bk^{\Jcp}$.
For an element $m$ in a $\Ui$-module $M$, we say that $m$ is a \emph{weight vector} of weight $(\lbd,\mu)$
if it is a $\htheta$-weight vector of $\htheta$-weight $\lbd$ and $t_km = \mu_km$ holds for $k \in \Jcp$.
\end{defn}

Note that a $\Ui$-module need not admit a weight space decomposition in this sense since $\{t_k\}_{k \in \Jcp}$ is not a 
commuting family. But it is still important to focus on highest weight vectors in the following sense:

\begin{defn} \label{defn:hw vector}
  Let $M$ be a $\Ui$-module. We say that $m \in M$ is a \emph{highest weight vector} if it satisfies the following conditions:
  \begin{enumerate}
    \item $m$ is a nonzero weight vector.
    \item $m$ is annihilated by $E_i\,(i \in \Ib),\,\Ei_{k,k+1}\,(k \in \Ict\setminus\{\tau(r)\})$ and $\tEi_{l,l+1}\,(l \in \Ict\setminus\{r\})$.
  \end{enumerate}
\end{defn}

As in ordinary highest weight theory, Verma modules have the following
universal property:
\begin{defn}
For a weight $(\lbd,\mu)$, we define a \emph{Verma module} $\Mi(\lbd,\mu)$ as
\begin{align*}
  \Mi(\lbd,\mu) := \Ui/I(\lbd, \mu),
\end{align*}
where $I(\lbd, \mu)$ is a left ideal of $\Ui$ generated by
\begin{align*}
  &D_j - \lbd_j\quad (j \in \Jb),&& E_i\quad (i \in \Ib),&&\Ei_{r,r+1}\quad (\text{if } s \ge 0),\\
  &d_k - \lbd_k\quad (k \in \Jcp),&& \Ei_{l,l+1} \quad (l \in \Ict\setminus\{r\}),&&\\
  &t_k - \mu_k\quad (k \in \Jcp),&& \tEi_{l,l+1}\quad (l \in \Ict\setminus\{r\}). &&
\end{align*}
We write $m_0 = [1] \in \Mi(\lbd,\mu)$ and call it the \emph{canonical highest weight vector}.
\end{defn}

Since we have not shown any PBW theorem for $\Ui$, the following fundamental property is not straightforward.
\begin{prop} \label{prop:non-vanishing of Verma modules}
 For any weight $(\lbd,\mu)$, the Verma module $\Mi(\lbd,\mu)$ is nonzero.
\end{prop}

We defer the proof to the end of Subsection \ref{ssect:classical modules}.
\begin{lemm} \label{lemm:simple quotient of Verma modules}
The following statements hold for a Verma module $M = M^{\imath}(\lbd,\mu)$:
\begin{enumerate}
  \item The module $M$ is a $\htheta$-weight module.
  \item Every $\htheta$-weight space $M_{\rho}$ is finite dimensional.
  \item $M_{\rho} = 0$ unless $\rho \in \lbd - \sum_{i}\Z_{\ge 0}\beta_{i}$.
  \item $M_{\lbd} = \bk m_0$. If $M$ is nonzero, $m_0$ is a highest weight vector of weight $(\lbd,\mu)$.
  \item If $M \neq 0$, it has a unique simple quotient.
\end{enumerate}   
\end{lemm}
\begin{proof}
We see (1) by the relations (\ref{eq:wt translation}). To see the other statements, note that Theorem \ref{thrm:weak triangular decomposition} shows $\Mi(\lbd,\mu) = \tp{\Ui_{\vsPair'}(\frn^+)}m_0$. Then we see (2), (3) and (4) by the relations (\ref{eq:wt translation}).
Now we also see (5) by the usual argument.
\end{proof}

The following reveals the importance of Verma modules in the representation theory of $\Ui$.

\begin{coro} \label{coro:fin simple must be quotient of Verma}
If $\bk$ is algebraically closed, any finite dimensional simple $\Ui$-module is a quotient of a Verma module. 
\end{coro}
\begin{proof}
It suffices to show that such a module $M$ has a highest weight vector.

It is not difficult to find a $\htheta$-weight vector since $\bk$ is algebraically closed. Simplicity then implies that $M$ is a $\htheta$-weight module. Since $M$ is finite dimensional,
we can find a $\htheta$-weight $\chi$ such that $M_{\chi + \beta_i} = 0$ for all $\beta_i$. Then Lemma \ref{lemm:commutation between h for non-negative s} and Lemma \ref{lemm:commuting relations of h for negative s} imply that $\{t_k\}_k$ is a commuting family
on $M_{\chi}$, and again the assumption implies the existence of a common eigenvector. This is the required highest weight vector.
\end{proof}

The simple quotient of $\Mi(\lbd,\mu)$ is denoted by $\Li(\lbd,\mu)$.
Since each $\htheta$-weight space of $\Li(\lbd,\mu)$ is finite dimensional, we have
a canonical isomorphism $\Li(\lbd,\mu)^{\vee\vee}\cong \Li(\lbd,\mu)$. In particular,
$\Li(\lbd,\mu)^{\vee}$ is also simple. Since it also has a
highest weight vector of highest weight
$(\lbd,\mu)$, we have $\Li_{\vsPair}(\lbd,\mu)^{\vee}\cong \Li_{\vsPair'}(\lbd,\mu)$.

Finally we introduce the integrality of weight in our setting. For $\htheta$-weight $\lbd$ and $\lbdi \in (\bk^{\times})^{\Jcp}$,
we define a weight $[\lbd,\lbdi]_\xi$ by
\begin{align*}
[\lbd,\lbdi]_\xi = (\lbd, ([\lbdi_k;0]_{q,\xi})_{k \in \Jcp}).
\end{align*} 
We omit the subscript when the parameter is clear. We have $[\lbd,\lbdi] = [\lbd', {\lbdi}']$
if and only if $\lbd = {\lbd}'$ and ${\lbdi_k}{}' \in \{\lbdi_k,-\xi/\lbdi_k\}$ for all $k \in \Jcp$.

\begin{defn} \label{defn:integral weight}
Let $(\lbd,\mu)$ be a weight. We say that $(\lbd,\mu)$ is \emph{integral} if $\lbd$ is an integral $\htheta$-weight and 
there exists a family $\lbdi \in (q^{\Z})^{\Jcp}$ satisfying
\begin{enumerate}
  \item $(\lbd,\mu) = [\lbd,\lbdi]$.
  \item $\lbdi_l\lbd_l/\lbdi_{l+1}\lbd_{l+1},\,\lbdi_{l+1}\lbd_l/\lbdi_{l}\lbd_{l+1} \in q^{2\Z}$ for $l \in \Jcp\setminus\{r\}$.
  \item $\lbd_r/\lbdi_r \in q^{2\Z}$.
\end{enumerate}
We say that $(\lbd,\mu)$ is \emph{dominant} if $\lbd_i/\lbd_{i + 1} \in q^{\Z_{\ge 0}}$ for $i \in \Ib$ and we can take $\lbdi$ satisfying the conditions above after replacing $q^{2\Z}$ in (2) with $q^{2\Z_{\ge 0}}$
and also satisfying $\lbd_r/\lbdi_r\lbd_{r+1}^2 \in q^{2\Z_{\ge 0}}$ when $s \ge 0$.
\end{defn}
For $\Lbd \in X^*$, let $[\Lbd]_\xi := [\lbd,\lbdi]_\xi$, where
\begin{align*}
  \lbd(d_k) = q^{\Lbd_k + \Lbd_{\pi(k)}},\quad \lbd(D_j) = q^{\Lbd_j},\quad \lbdi_k = q^{\Lbd_{\pi(k)}-\Lbd_k}.
\end{align*}
We omit the subscript in $[\Lbd]_\xi$ when the parameter is clear, in particular in the module notation $\Mi[\Lbd]$ and $\Li[\Lbd]$.
The set of integral weights is the image of $\Lbd \longmapsto [\Lbd]_\xi$. The dominant integral weights are
characterized as the image of $X_{r,s}^+$ under this map.

Note that $\Lbd \longmapsto [\Lbd]_{\xi}$ is not injective in general.
This fact leads us to the following definition, in which case this map is injective:

\begin{defn} \label{defn:separating parameter}
We say that $\xi \in \bk$ is \emph{separating} if $\xi \notin -q^{2\Z}$.
We also say that $\vsPair \in \bk^2$ is \emph{separating} if $\xi = \vs_+\vs_-$ is separating.
\end{defn}

The representation theory of $\Ui_{\vsPair}$ simplifies considerably when $\vsPair$ is separating. In particular,
one of the main theorems of this paper is the semisimplicity of $\rep_{q,\vsPair}^{\int}\Ui$ for separating $\vsPair$.

In the following lemma, we do not need to assume that $\vsPair$ is separating.

\begin{lemm} \label{lemm:fin quotient is integrable}
For $\Lbd \in X^*$, any finite dimensional quotient of $\Mi[\Lbd]$ is an integrable $\Ui$-module.
\end{lemm}
\begin{proof}
Let $L$ be a finite dimensional quotient of $\Mi[\Lbd]$.
This is an integral $\htheta$-weight module. Hence the statement follows from (\ref{eq:wt translation}) if $s \ge 0$.

Assume $s = -1$. Again the conditions (1) and (2) in Definition \ref{defn:integrability} follow from (\ref{eq:wt translation}).
The condition (3) is trivial for $m = [m_0]$, the canonical highest weight vector. Hence it suffices to show that the condition (3)
for every element of $L$ is preserved under the action of the generators of $\Ui$. By the commutation relations, only the cases of $B_{r-1}$
and $B_{r+1}$ are nontrivial.

Take $m \in L$ such that $P_{n,\xi}(B_r)m = 0$ for some $n \ge 0$. Since $d_rB_{r \pm 1} = q^{\mp 1}B_{r\pm 1}d_r$,
it suffices to show that $P_{n+1,\xi}(B_r)B_{r \pm 1}m = 0$.

First we assume that $\xi$ is separating. Then the polynomial $P_{n,\xi}(X)$ is square-free, which implies that
$m$ is a linear combination of eigenvectors of $B_r$ whose eigenvalues are of the form $[n - 2i]_{q,\xi}$ with $0 \le i \le n$.
By the relation $S_2(B_r,B_{r\pm 1}) = \xi B_{r \pm 1}$, we see that $B_{r \pm 1}m$ is annihilated by $P_{n+1,\xi}(B_r)$.

Next we assume $\xi = -q^{2k}$ for some $k \in \Z$. In this case $P_{n,\xi}(X)$ is not necessarily square-free since $[k + l]_{q,\xi} = [k-l]_{q,\xi}$ for all $l \in \Z$. By considering the decomposition into generalized eigenvector, we may assume that $m$
is a generalized eigenvector. If it is actually an eigenvector, we can use the discussion above. Hence we assume that $m$ is annihilated by $(B_r - [k + l]_{q,\xi})(B_r - [k - l]_{q,\xi}) = (B_r - [k + l]_{q,\xi})^2$ such that $k \pm l$ are of the form $n - 2i$
with $0 \le i \le n$. Set $m' = (B_r - [k + l]_{q,\xi})m$. Then we have
\begin{align*}
  B_r m = m' + [k + l]_{q,\xi}m,\quad B_r m' = [k + l]_{q,\xi}m'.
\end{align*}
Since $m'$ is annihilated by $B_r - [k + l]_{q,\xi}$, we have
\begin{align*}
  (B_r - [k + l + 1]_{q,\xi})(B_r - [k + l - 1]_{q,\xi})B_{r \pm 1}m' = 0.
\end{align*}
On the other hand, we have
\begin{align*}
  (B_r - [k + l + 1]_{q,\xi})(B_r - [k + l - 1]_{q,\xi})B_{r \pm 1}m = ([2]_qB_r - 2[k + l]_{q,\xi})B_{r \pm 1}m'.
\end{align*}
If $l \neq \pm 1$, these equalities show the assertion. Assume $l = \pm 1$. Then we have
\begin{align*}
  [2]_qB_r - 2[k \pm 1]_{q,\xi} = [2]_q(B_r - 2q^k/(q - q^{-1})) = [2]_q(B_r - [k]_{q,\xi}),
\end{align*}
which also shows the assertion.
\end{proof}

\subsection{\texorpdfstring{The case of type $\mathrm{AIII}_{1,-1}$}{The case of type AIII(1,-1)}}
In this subsection, we focus on Verma modules in the type $\mathrm{AIII}_{1,-1}$ case. The algebra $\Ui$ is a commutative $\bk$-algebra
freely generated by $d = d_1,\,d^{-1}$ and $t = t_1$, which is embedded into $\Uq(\gl_2)$ by
\begin{align*}
 d = D_1D_2,\quad
 t = -\vs_- F - q^{-1}\vs_+EK^{-1} + \frac{1 - \xi}{q - q^{-1}}K^{-1}.
\end{align*}
Then, for a weight $(\lbd,\mu)$, the Verma module $\Mi(\lbd,\mu)$
is $1$-dimensional with the following action:
\begin{align*}
 d = \lbd,\quad t = \mu.
\end{align*}

Hence every Verma module is nonzero and has the unique nonzero finite dimensional quotient. It is integrable if and only if $(\lbd,\mu) = [\Lbd]_{\xi}$ for some $\Lbd \in X_{1,-1}^+ = X^*$.

We include the following well-known fact,
which follows from the definition of integrability
and Proposition \ref{prop:characterization of integrability}.

\begin{lemm} \label{lemm:semisimplicity of t}
 Let $V$ be an integrable $\Uq(\gl_2)$-module. If $\vsPair$ is separating, $t$ acts on $V$ semisimply.
\end{lemm}

\subsection{\texorpdfstring{The case of type $\mathrm{AIII}_{1,0}$}{The case of type AIII(1,0)}}
\label{ssect:rep theory for 10}
In this subsection, we focus on Verma modules in the type $\mathrm{AIII}_{1,0}$ case. Although this case was studied in \cite{watanabe2020}, we include a self-contained treatment for convenience.
We also note that
Aldenhoven, Koelink, and Rom\'an studied the corresponding
coideal subalgebra of $U_q(\mathfrak{su}_3)$ and gave explicit formulas
for the action of its generators on finite dimensional simple
modules \cite{AKR17}*{Section~3}.

We use the following notation:
\begin{align*}
  \Ei = B_2,\quad \Fi = B_1,\quad t = t_1,\quad k= d_1D_2^{-2}
\end{align*}
Then we have
\begin{align*}
  [\Fi,\Ei]_q &= t - [k;0]_{q,\xi},\\
  [\Fi, t]_{q^{-1}} & = -q^{-1}\xi\Fi k^{-1},\\
  [t,\Ei]_{q^{-1}} &= -q^{-1}\xi k^{-1}\Ei,
\end{align*}
where $\xi = \vs_+\vs_-$. Using these relations, we obtain the following PBW basis by the Diamond lemma (cf. {\cite{watanabe2020}*{Corollary 2.2.9}}):

\begin{lemm}
The algebra $\Ui$ has a basis $\{(\Fi)^nt^a d_1^b D_2^c (\Ei)^m\}_{n,m,a \in \Z_{\ge 0}, b,c \in \Z}$.
\end{lemm}

As a corollary, we see the following structure theorem on Verma modules in this case.

\begin{prop} \label{prop:str of Verma}
For a weight $(\lbd,\mu)$ and the associated Verma module $M = \Mi(\lbd,\mu)$, the following statements hold:
\begin{enumerate}
  \item $M$ is nonzero and has a basis $\{(\Fi)^nm_0\}_{n \ge 0}$.
  \item For any $n \ge 0$, we have
  \begin{align*}
    t(\Fi)^nm_0 &= (q^n\mu +\xi q^{2n - 2}[n]_q\lbd(k)^{-1})(\Fi)^nm_0.
  \end{align*}
  \item For any $n \ge 0$, $(\Fi)^{n + 1}m_0$ is a highest weight vector if and only if $\mu = [\lbd(k);-2n]_{q,\xi}$.
\end{enumerate}
\end{prop}
\begin{proof}
By direct computation.
\end{proof}

\begin{coro} \label{coro:unique fin dim quotient iff good dominant}
The Verma module associated to an integral weight $[\Lbd]_{\xi}$ admits an $(n + 1)$-dimensional quotient if and only if we can take $\Lbd$ so that $\Lbd_1 - \Lbd_2 = n$.
Moreover, if $\xi$ is separating, this is the unique finite dimensional nonzero quotient.
\end{coro}
\begin{proof}
It remains to prove uniqueness. Assume a Verma module $\Mi(\lbd,\mu)$ admits quotients of dimension $n+1$ and $m+1$.
Then we have $\mu = [\lbd(k);-2n]_{q,\xi} = [\lbd(k);-2m]_{q,\xi}$. Since we have
\begin{align*}
  [\lbd(k);-2n]_{q,\xi} - [\lbd(k);-2m]_{q,\xi} = [m-n]_q(\lbd(k)q^{-m - n} + \xi\lbd(k)^{-1}q^{m + n}),
\end{align*}
this implies that $n = m$ or $\lbd(k)^2 = -\xi q^{2m + 2n}$. If $\xi$ is separating and $\lbd$ is integral, we see that $n = m$, i.e., uniqueness
of finite dimensional nonzero quotient.
\end{proof}
\begin{rema}
From this proof, we see that a Verma module can have two finite dimensional nonzero quotients when $\xi$ is not separating. In particular the category $\rep_{q,\vsPair}^{\int}\Ui$
is not semisimple in this case.
For an explicit example in which the restriction of the
three-dimensional vector representation fails to be completely
reducible, see \cite{AKR17}*{Remark~4.3}.
\end{rema}

For later use, we give the following lemma:

\begin{lemm} \label{lemm:semisimplicity of t (1,0)}
Assume that $\vsPair$ is separating. Let $V$ be a finite dimensional integrable $\Ui_{\vsPair}$-module. Then $t$ acts semisimply on the subspace
$V^+ := \{v \in V\mid \Ei v = 0\}$.
\end{lemm}
\begin{proof}
By part (b) of Proposition \ref{prop:characterization of integrability}, we may assume that $V$ is a finite dimensional integrable $\Uq$-module.

Note that $t$ has the following presentation as an element of $\Ui$:
\begin{align*}
 t = -\vs_-[F_2,F_1]_{q^{-1}} - q^{-1}\vs_+[E_1,E_2]_qK_1^{-1}K_2^{-1} + \frac{1 - \xi}{q - q^{-1}}K_1^{-1}K_2^{-1} - q(q - q^{-1})\vs_+E_2K_1^{-1}B_2.
\end{align*}
The last term vanishes on $V^+$. The triple
$([E_1,E_2]_{q},[F_2,F_1]_{q^{-1}}, K_1K_2)$
makes $V$ an integrable $\Uq(\mathfrak{sl}_2)$-module.
The claim now follows from Lemma \ref{lemm:semisimplicity of t}.
\end{proof}

\subsection{\texorpdfstring{The case of type $\mathrm{AIII}_{2,-1}$}{The case of type AIII(2,-1)}}
\label{ssect:rep theory for 2-1}

In this subsection, we focus on Verma modules in the type $\mathrm{AIII}_{2,-1}$ case, which was studied in \cite{stroppel2026}. The key feature of this case is that its Cartan subalgebra has an explicit presentation and is easy to work with.

For convenience, we consider the following distinguished elements,
which differ slightly from those in Subsection \ref{ssect:distinguished vectors}.
\begin{align*}
  \Ei &= B_3,&\Hi &= t_2 = B_2,&\Fi &= B_1,\\
  \Eii &= [B_3,B_2]_{q^{-1}},&\Hii &= [B_3,[B_2,B_1]_q]_q,&\Fii &= [B_2,B_1]_q,\\
  && k &=k_1.&&
\end{align*}
Note that $[\Hi,\Hii] = 0$ by (\ref{eq:expanding qSerre polynomial}) and the defining relations. Hence the subalgebra
$\Ui(\frh ')$ generated by $\Hi,\Hii,d_1,d_2$ is commutative. 

To describe the representation category $\rep_{q,\vsPair}^{\int} \Ui$, we have to analyze the structure of Verma modules.
The key fact is the following: if $m$ is an eigenvector of $\Hi$ whose eigenvalue
is $[\lbdi_2;0]_{q,\xi}$, the following vectors are eigenvectors whenever nonzero:
\begin{align} \label{eq:new eigenvector +1}
  &\lbdi_2 \Fi m + \Fii m, &&\text{whose eigenvalue is } [\lbdi_2;1]_{q,\xi},\\ \label{eq:new eigenvector -1}
  &-\frac{\xi}{\lbdi_2}\Fi m + \Fii m, &&\text{whose eigenvalue is } [\lbdi_2;-1]_{q,\xi}.
\end{align}

Now we fix a weight $(\lbd,\mu)$ such that $\mu_2 = [\lbdi_2;0]_{q,\xi}$ for some $\lbdi_2 \in \bk^{\times}$. We also fix such a $\lbdi_2$.
Part (1) of the following proposition is due to Stroppel--Wang {\cite{stroppel2026}*{Proposition 4.4}}. Part (2) generalizes {\cite{stroppel2026}*{Theorem 4.21}}, in which the case $(\lbdi_2)^2 \not\in -\xi q^{2\Z}$ is treated.

\begin{prop} \label{prop:str of Verma 2-1}
For the Verma module $M = \Mi(\lbd,\mu)$, the following statements hold:
  \begin{enumerate}
    \item As a $\bk$-vector space, $M$ is nonzero and has a basis $\{(\Fi)^m(\Fii)^n m_0\}_{m,n\ge 0}$.
    \item For any $k \ge 0$, the minimal polynomial of $t_2 = \Hi$ on $M_{\lbd- k\beta_1}$ is
    \begin{align*}
      P_k(X) = \prod_{n = 0}^k (X - [\lbdi_2;k - 2n]_{q,\xi}).
    \end{align*}
  \end{enumerate}
\end{prop}
\begin{proof}
We only show (2). Using the discussion in the proof of Lemma \ref{lemm:fin quotient is integrable}, we see that $P_k(t_2) = 0$
on $M_{\lbd - k\beta_1}$. To see that $P_k$ is minimal, it suffices
to show that $\{t_2^j(\Fi)^km_0\}_{0 \le j \le k}$ is linearly
independent. Actually we see
\begin{align*}
 t_2^j(\Fi)^km_0 = \sum_{l = 0}^j a_{jl}(\Fi)^{k - l}(\Fii)^lm_0
\end{align*}
with $a_{jj} \neq 0$, which follows from
\begin{align*}
 [t_2,\Fi]_q = \Fii,\quad
 [t_2,\Fii]_{q^{-1}} = \xi\Fi,\quad
 [\Fi,\Fii]_q = 0.
\end{align*}
\end{proof}

The following lemma connects the discussion in \cite{stroppel2026} and our setting.

\begin{lemm}
For a nonzero element $m \in \Mi(\lbd,\mu)$, the following are equivalent.
\begin{enumerate}
  \item The element $m$ is a highest weight vector.
  \item The element $m$ is an eigenvector of $\Hi$ and also a $\htheta$-weight vector annihilated by $\Ei$.
\end{enumerate}
\end{lemm}
\begin{proof}
It suffices to show (2) $\Longrightarrow$ (1). First observe that
$\Hii m$ is an eigenvector of $\Hi$ with the same eigenvalue as $m$
and is a $\htheta$-weight vector with the same $\htheta$-weight as $m$,
since $\Hii$ commutes with $d_1,d_2$ and $\Hi$.
Then Proposition \ref{prop:str of Verma 2-1} implies that $\Hii m$
is a scalar multiple of $m$, i.e., $m$ is an eigenvector of $\Hii$.
This implies that $m$ is an eigenvector of $t_1$ since we have
\begin{align*}
  t_1 = \Hii + \Hi k_1 + (q - q^{-1})\Fii\Ei
\end{align*}
and $\Ei m = 0$. We also see that
\begin{align*}
  \Eii m = \Ei\Hi m - q^{-1}\Hi\Ei m = 0
\end{align*}
since $\Hi m$ is a scalar multiple of $m$, which is annihilated by $\Ei$
by assumption. Hence $m$ is a highest weight vector.
\end{proof}

We now illustrate the structure of $\Mi(\lbd,\mu)$.
First consider the following nonzero vector $m_{k,n}$ for $0\le n \le k$, inductively defined by
\begin{align*}
  m_{0,0} &= m_0,\\
  m_{k,n} &= \left(q^{k - 2n - 1}\lbdi_2 \Fi + \Fii\right) m_{k - 1, n} = \left(-\frac{\xi}{q^{k - 2n + 1}\lbdi_2}\Fi + \Fii\right)m_{k-1,n-1}.
\end{align*}
Well-definedness follows from \cite{stroppel2026}*{Lemma 4.12}. Proposition \ref{prop:str of Verma 2-1} implies that
these vectors represent all common eigenspaces of $\Hi$ and $\Ui(\htheta)$. Namely $m_{k,n}$ satisfies
\begin{align*}
  d_1m_{k,n} = q^{-k}\lbd_1 m_{k,n},\quad d_2m_{k,n} = q^k\lbd_2 m_{k,n},\quad \Hi m_{k,n} = [\lbdi_2;k - 2n]_{q,\xi}m_{k,n}.
\end{align*}
Also note that we have $m_{k,n} = m_{k,m}$ if and only if $[\lbdi_2;k - 2n]_{q,\xi} = [\lbdi_2;k - 2m]_{q,\xi}$, which is equivalent
to $\xi = -q^{2(k - n - m)}(\lbdi_2)^2$ if $n \neq m$.
Then the latter condition implies that one of the following holds:
\begin{itemize}
  \item[($+$)] The family $\{[\lbdi_2;n]_{q,\xi}\}_{n \ge 0}$ has pairwise distinct elements.
  \item[($-$)] The family $\{[\lbdi_2;-n]_{q,\xi}\}_{n \ge 0}$ has pairwise distinct elements.
\end{itemize}
Now we assume the condition ($+$). Then there exists a unique $l \in \Z_{\ge 0}\cup \{\infty\}$ such that
$\{m_{k,n}\}_{k - 2n \ge -l}$ is a complete set of representatives for the common eigenspaces of $\Hi$ and $\Ui(\htheta)$.
On the other hand, we have a generalized eigenvector in $\Mi(\lbd,\mu)_{\lbd - k\beta_1}$
with eigenvalue $[\lbdi_2;k - 2n]_{q,\xi} = [\lbdi_2;-k - 2l + 2n]_{q,\xi}$
for $(k+l)/2 < n \le k$, i.e., a nonzero vector which is annihilated by $(\Hi - [\lbdi_2;k - 2n])^2$ but not $(\Hi - [\lbdi_2;k - 2n])$.

We present these vectors in the following diagram.
\begin{center}
\ifcsname Gin@rule@.pdf\endcsname\else
  \DeclareGraphicsRule{.pdf}{eps}{.xbb}{}
\fi
\includegraphics{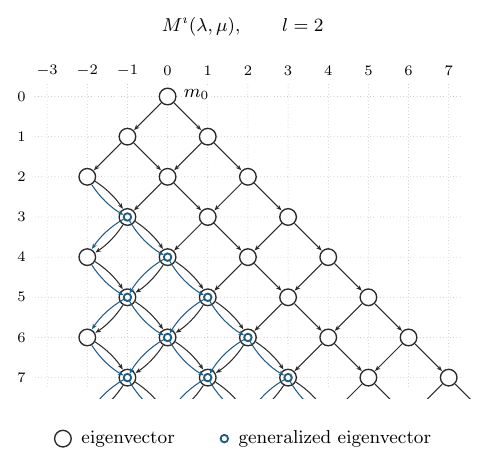}
\end{center}
 The grid point at $(s,k)$ with $s \ge -l$
represents the generalized eigenspace of $\Hi|_{\Mi(\lbd,\mu)_{\lbd - k\beta_1}}$ with eigenvalue $[\lbdi_2;s]_{q,\xi}$.
The outer circle represents an eigenvector and the inner circle a generalized eigenvector.
The arrows record the components of \(F^\imath v\) and \(F^{\imath\imath}v\) in the generalized eigenspaces in the next degree.
An arrow ending at an inner circle indicates that at least one of \(F^\imath v\) and \(F^{\imath\imath}v\) has a component in the corresponding generalized eigenspace whose image modulo the eigenspace is nonzero.
The diagram follows from the argument in the proof of Lemma \ref{lemm:fin quotient is integrable}.

Next we investigate nontrivial highest weight vectors in $\Mi(\lbd,\mu)$.
In the following discussion we use $\{(\Fi)^l(\Fii)^{k - l}m_0\}_{0 \le l \le k}$
as a basis of $\Mi(\lbd,\mu)_{\lbd - k\beta_1}$. Then the coefficients of $m \in \Mi(\lbd,\mu)_{\lbd - k\beta_1}$ with respect to this basis are denoted by $m(l)$.
In other words, we have
\begin{align*}
  m = \sum_{l = 0}^k m(l)(\Fi)^l(\Fii)^{k - l}m_0.
\end{align*}

\begin{lemm} \label{lemm:coefficient of eifii}
For $k \ge 1$, we have $(\Ei(\Fii)^km_0)(0) = [k]_q\mu_1 - q^{-2(k-1)}[k]_q\lbd(k)\mu_2$.
\end{lemm}
 \begin{proof}
  Note the following relations:
  \begin{align*}
    [\Ei,\Fii]_q = \Hii,\quad
    [\Hii,\Fii]_{q^{-1}} = -\xi q^{-1}[2]_q\Fi k + (1 - q^{-2})[2]_q\Fii \Hi k.
  \end{align*}
  Now we write $m \sim m'$ when $m(0) = m'(0)$ for $m,m' \in M_{\lbd -(k - 1)\beta_1}$.
  Since $[\Hi,\Fii]_{q^{-1}} = \xi\Fi$ and $[\Fi,\Fii]_q = 0$, we have
  \begin{align*}
    \Ei(\Fii)^km_0
    &= \sum_{r = 0}^{k - 1}q^r(\Fii)^r\Hii (\Fii)^{k - 1 -r}m_0\\
    &\sim \sum_{r = 0}^{k - 1}q^r\left( q^{-(k - 1- r)}(\Fii)^{k - 1}\Hii\right. \\
&\hspace{10ex}\left.  + (1 - q^{-2})[2]_q\sum_{s = 0}^{k - 2 - r}q^{-s}(\Fii)^{r + s + 1}\Hi k(\Fii)^{k - 2 - r - s}\right)m_0\\
    &\sim [k]_q\eta (\Fii)^{k - 1}m_0 + (1 - q^{-2})[2]_q\sum_{r = 0}^{k - 1}\sum_{s = 0}^{k - 2 - r}q^{4r + 2s - 3k + 6}(\Fii)^{k - 1}\Hi km_0\\
    &\sim ([k]_q\eta + (1 - q^{-2(k-1)})[k]_q\lbd(k)\mu_2)(\Fii)^{k - 1}m_0,
  \end{align*}
where $\eta = \mu_1 - \lbd(k)\mu_2$ is an eigenvalue of $\Hii$ for $m_0$. 
\end{proof}

The following proposition is inspired by \cite{stroppel2026}*{Theorem 4.25}.

\begin{prop} \label{prop:extremal highest weight vectors in Verma modules}
  Assume that $\lbdi_2$ satisfies the condition $\mathrm{(+)}$. For a Verma module $\Mi(\lbd,\mu)$, the following statements hold:
  \begin{enumerate}
    \item For $n \ge 0$, $m_{n+1,0}$ is a highest weight vector if and only if $\mu_1 = [\lbdi_2\lbd(k)^{-1};2n]_{q,\xi}$.
    \item Take $l \ge 0$ as above. If $m_{k,n}$ with $k - 2n \ge -l$ is a highest weight vector, $m_{k - n,0}$ is also a highest weight vector.
  \end{enumerate}
\end{prop}
\begin{proof}
  By the same argument as that before Proposition \ref{prop:str of Verma 2-1}, we see that $\Ei m_{n + 1,0}$ is a scalar multiple of $m_{n,0}$.
  Since $m_{n,0}(0) = 1$, it suffices to determine $\mu_1$ such that $(\Ei m_{n + 1,0})(0) = 0$. Since we have
  \begin{align*}
  [\Ei, (\Fi)^{n + 1}] = [n + 1]_q(\Fi)^{n}\frac{q^{- n}k - q^{n}k^{-1}}{q - q^{-1}},
  \end{align*}
  we can calculate $(\Ei m_{n + 1,0})(0)$ as follows:
  \begin{align*}
    (\Ei m_{n + 1,0})(0) = m_{n + 1,0}(0)(\Ei (\Fii)^{n + 1}m_0)(0) + m_{n + 1,0}(1)\left(\frac{k - k^{-1}}{q - q^{-1}}(\Fii)^{n}m_0\right)(0).
   \end{align*}
  On the other hand, we have
  \begin{align*}
    m_{n+1,0}(0) = 1,\quad
    m_{n+1,0}(1) = [n+1]_q\lbdi_2.
  \end{align*}
   Then Lemma \ref{lemm:coefficient of eifii} implies the statement (1).

   For (2), we can assume $0 < n < k$. Consider $\Fi m_{k-1,n-1}$. By our assumption, this is a linear combination of $m_{k,n-1}$ and $m_{k,n}$. The same assumption also implies that
   $\Ei\Fi m_{k-1,n-1}$ is a linear combination of $m_{k-1,n-2}$ and $m_{k-1,n-1}$. By the commutation relation between $\Ei$ and $\Fi$, so is $\Fi\Ei m_{k-1,n-1}$.
   On the other hand, $\Ei m_{k-1,n-1}$ is a linear combination of $m_{k-2,n-2}$ and $m_{k-2,n-1}$. Since $\Fi m_{k-2,n-1}$ is not a scalar multiple of $m_{k-1,n-1}$,
   we conclude that $\Ei m_{k-1,n-1}$ must be a scalar multiple of $m_{k-2,n-2}$. By iterating this argument, we see that $\Ei m_{k-j,n-j}$
   is a scalar multiple of $m_{k - j - 1, n - j - 1}$ for $0 \le j \le n-1$ and $\Ei m_{k-n,0} = 0$.
\end{proof}

We now give a necessary condition for a Verma module to admit a nonzero finite dimensional quotient.

\begin{prop} \label{prop:fin dim quotient for 2-1}
Assume that $\Mi(\lbd,\mu)$ has a nonzero finite dimensional quotient. Then there exist $n_0,n_1 \ge 0$ and $\eps \in \{1,-1\}$
such that $\lbd_1/\lbd_2 = \eps q^{n_0 + n_1}$ and $\mu_1 = \eps[\lbdi_2;n_0 - n_1]_{q,\xi}$. Moreover, we can take such $n_0,n_1$
so that $\dim \Li(\lbd,\mu) = (n_0 + 1)(n_1 + 1)$.
\end{prop}
\begin{proof}
  Assume that $\lbdi_2$ satisfies the condition $(+)$ and take $l \ge 0$ as above.
  Let $N$ be the maximal proper submodule of $\Mi(\lbd,\mu)$. If the quotient is finite dimensional, there exists
  the smallest $n_0 \in \Z_{\ge 0}$ such that $m_{n_0+1,0} \in N$ and $m_{n_0,0} \not\in N$. This implies that $m_{n_0+1,0}$
  is a highest weight vector. Hence we have $\mu_1 = [\lbdi_2\lbd(k)^{-1};2n_0]_{q,\xi}$.

  Next consider the submodule $N_0$ generated by $m_{n_0+1,0}$ and the quotient $M_1 = \Mi[\lbd,\lbdi]/N_0$. By Proposition \ref{prop:str of Verma 2-1} (1), $N_0$ is isomorphic to a Verma module. Hence we obtain the following diagram on eigenvectors and generalized eigenvectors in $M_1$:
\begin{center}
\ifcsname Gin@rule@.pdf\endcsname\else
  \DeclareGraphicsRule{.pdf}{eps}{.xbb}{}
\fi
\includegraphics{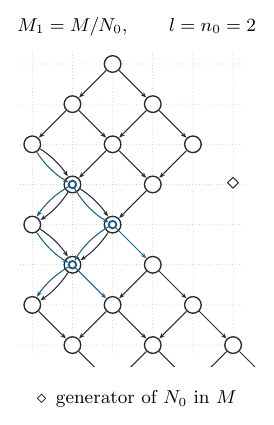}
\end{center}
  More precisely, for $(k,n)$ with $n \ge k - n_0$, we have a common eigenvector $m'_{k,n} \in M_1$ of $\Hi$ and $\Ui(\htheta)$ with $d_1m'_{k,n} = q^{-k}\lbd_1 m'_{k,n},\,d_2m'_{k,n} = q^k\lbd_2 m'_{k,n}$ and $\Hi m'_{k,n} = [\lbdi_2;k-2n]_{q,\xi}m'_{k,n}$
when either of the following holds:
\begin{enumerate}
  \item $k - 2n \ge -l$.
  \item $l + n_0 < n \le k$.
\end{enumerate}
  Note that each eigenvector is unique up to scalar multiplication. Also note that these exhaust all common eigenspaces.
Since $M_1$ admits a nonzero finite dimensional quotient, there exists a highest weight vector $m'_{k,n}$ with $k \neq 0$.
  If $(k,n)$ satisfies the condition (1), $k = n \le l$ by the minimality of $n_0$. If $(k,n)$ satisfies the condition (2), a discussion similar to Proposition \ref{prop:extremal highest weight vectors in Verma modules} (2) implies that $m'_{n,n}$ is also a highest weight vector.

  Let $n_1$ be the smallest number such that $m'_{n_1 + 1,n_1 + 1}$ is a highest weight vector and $N_1$ be the submodule of $M_1$ generated by $m'_{n_1 + 1,n_1 + 1}$. If $n_1 +1\le l$ holds,
  Proposition \ref{prop:str of Verma 2-1} (2) implies $\dim M_1/N_1 = (n_0 + 1)(n_1 + 1) < \infty$. Moreover this is simple by the minimality of $n_1$ and the same argument as in the previous paragraph. If $n_1 + 1 > l$ holds,
  the condition (2) must be satisfied. Hence we have $n_1 \ge l + n_0$. Then the discussion in Lemma \ref{lemm:fin quotient is integrable} implies that $N_1$
  is spanned by all of $m'_{k,n}$ with $n_1 + 1 \le n \le k$. Hence we have $\dim M_1/N_1 = (n_0 + 1)(n_1 + 1) < \infty$ even in this case. Again this is simple.
\begin{center}
\ifcsname Gin@rule@.pdf\endcsname\else
  \DeclareGraphicsRule{.pdf}{eps}{.xbb}{}
\fi
\includegraphics{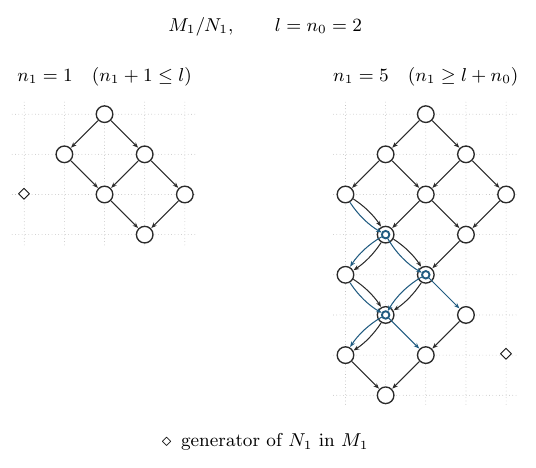}
\end{center}
  Now consider a quantum $\mathfrak{sl}_2$-triple $(\Ei,\Fi,k)$. Then the $\htheta$-weight decomposition of $M_1/N_1$ implies that $\lbd(k) = \eps q^{n_0 + n_1}$ with $\eps = \pm 1$.
  Hence we have $\mu_1 = \eps[\lbdi_2;n_0 - n_1]_{q,\xi}$.

  The case $(-)$ is proven in the same way.
\end{proof}
\begin{rema} \label{rema:characterization of simple quotient 2-1}
  We can characterize $(n_0,n_1)$ satisfying $\dim \Li(\lbd,\mu) = (n_0 + 1)(n_1 + 1)$ as follows:
  \begin{enumerate}
    \item If $(\lbdi_2)^2 \not\in -\xi q^{2\Z}$, there exists a unique $(n_0,n_1)$ such that $\lbd_1/\lbd_2 = \eps q^{n_0 + n_1}$ and $\mu_1 = \eps[\lbdi_2;n_0 - n_1]_{q,\xi}$.
    Hence $\dim \Li(\lbd,\mu) = (n_0 + 1)(n_1 + 1)$ is automatically satisfied.
    \item If $(\lbdi_2)^2 = -\xi q^{2l}$ with $l > 0$, $\lbdi_2$ satisfies the condition $(+)$ with $l$. Hence we can take $(n_0,n_1)$ as in the proof,
    which satisfies $n_1 \in [0,l-1] \cup [l + n_0, \infty)$. Since any pair satisfying the constraints on $\lbd_1/\lbd_2$ and $\mu_1$ is either $(n_0,n_1)$ or $(n_1 - l,n_0 + l)$,
    we can see $\dim \Li(\lbd,\mu) = (n_0 + 1)(n_1 + 1)$ if and only if $n_1 \in [0,l-1]\cup [l + n_0,\infty)$.
    \item If $(\lbdi_2)^2 = -\xi q^{2l}$ with $l = 0$, any choice of $(n_0,n_1)$ gives the dimension of $\Li(\lbd,\mu)$ since the other choice is $(n_1,n_0)$.
    \item If $(\lbdi_2)^2 = -\xi q^{2l}$ with $l < 0$, $\lbdi_2$ satisfies the condition $(-)$. Then the same discussion shows that $\dim \Li(\lbd,\mu) = (n_0 + 1)(n_1 + 1)$
    if and only if $n_0 \in [0,-l-1]\cup [-l + n_1,\infty)$.
  \end{enumerate}
\end{rema}

The discussion above does not provide a sufficient condition for $\dim \Li(\lbd,\mu) < \infty$.
It is proven later that the dominance is sufficient in general (Subsection \ref{ssect:classical modules}).
But, for later use, we need the following special case, which is proven by Stroppel and Wang when $\xi \neq 0$.

\begin{lemm}[{\cite{stroppel2026}*{Theorems~4.22 and~4.25}} when $\xi \neq 0$] \label{lemm:sufficient condition at separating 2-1}
Assume that $(\lbdi_2)^2 \not\in -\xi q^{2\Z}$ holds and that there exist $n_0,n_1 \ge 0$ and $\eps \in \{1,-1\}$ such that
$\lbd_1/\lbd_2 = \eps q^{n_0 + n_1}$ and $\mu_1 = \eps[\lbdi_2;n_0 - n_1]_{q,\xi}$. Then $m_{n_0 + 1,0}$ and $m_{n_1+1,n_1 + 1}$ are highest weight vectors.
Moreover we have $\dim \Li(\lbd,\mu) = (n_0 + 1)(n_1 + 1) < \infty$.
\end{lemm}
\begin{proof}
We only discuss the case $\xi = 0$. In this case, $m_{n_0 + 1,0}$
is a highest weight vector by Proposition \ref{prop:extremal highest weight vectors in Verma modules} (1).
We also see that $m_{n_1 + 1, n_1 + 1}$ is a highest weight vector by Lemma \ref{lemm:coefficient of eifii}
since $m_{k, k} = (\Fii)^km_0$
when $\xi = 0$ by (\ref{eq:new eigenvector -1}).
These facts prove the statement.
\end{proof}

The following lemma is analogous to Lemma \ref{lemm:semisimplicity of t (1,0)}.

\begin{lemm} \label{lemm:semisimplicity of t (2,-1)}
Assume that $\vsPair$ is separating. Let $V$ be a finite dimensional integrable $\Ui_{\vsPair}$-module. Then $t_1$ and $t_2$ act semisimply on the subspace
 $V^+ := \{v \in V\mid [B_3,B_2]_q v = B_3 v = 0\}$.
\end{lemm}
\begin{proof}
Note that integrability ensures semisimplicity of $t_2$ since $\xi$
is separating.

By Proposition \ref{prop:characterization of integrability}(b), we may regard $V$ as a $\Ui$-submodule of a finite dimensional integrable $\Uq$-module.
By Theorem \ref{thrm:weak triangular decomposition}, $t_1 V^+ \subset V^+$. For $v \in V^+$, expanding $t_1$ and using $B_3 v = [B_3,B_2]_q v = 0$ gives
\begin{align*}
 t_1 v = {}&-\vs_-[F_3,[F_2,F_1]_{q^{-1}}]_{q^{-1}}v
 - q^{-1}\vs_+[[E_1,E_2]_q,E_3]_q K_1^{-1}K_2^{-1}K_3^{-1}v\\
 &+ \frac{1-\xi}{q-q^{-1}}K_1^{-1}K_2^{-1}K_3^{-1}v.
\end{align*}
Then the statement follows from Lemma \ref{lemm:semisimplicity of t}.
\end{proof}

\subsection{Highest weight vectors in Verma modules}
\label{ssect:hw vectors in Verma modules}

Now we apply the results on Verma modules for type $\mathrm{AIII}_{1,0}$ and type $\mathrm{AIII}_{2,-1}$ to find highest weight vectors in general Verma modules.

Take a weight $(\lbd,\mu)$ and consider a Verma module $M = \Mi(\lbd,\mu)$. We assume $M \neq 0$, as will be proved in Subsection \ref{ssect:classical modules}.
For a fixed $\beta_i$, we define $M_i^-$ as follows:
\begin{align*}
  M_i^- = \bigoplus_{n \ge 0} M_{\lbd - n\beta_i}.
\end{align*}
The aim of this section is to find highest weight vectors in this subspace. We have three cases: $i \in \Ib,\,i = r$ for $s \ge 0$ and $i = l \in \Ict\setminus\{r\}$.

\subsubsection{The case of $i \in \Ib$}

In this case, by using $\Ui_{\vsPair} = \tp{\Ui_{\vsPair'}(\frn^+)}\tp{\Ui_{\vsPair'}(\frb^-)}$ (Theorem \ref{thrm:weak triangular decomposition}), we see $M_{\lbd - n\beta_i} = \bk F_i^n m_0$ for $n \ge 0$.
Hence each element of $M_{\lbd - n\beta_i}$ is a $\htheta$-weight vector and a common eigenvector of $\{t_k\}_k$.
Also we see that $E_{i'}\,(i' \in \Ib\setminus\{i\}),\,\Ei_{k,k+1}\,(k \in \Ict\setminus\{\tau(r)\})$ and $\tEi_{l,l+1}\,(l \in \Ict\setminus\{r\})$ act by zero on $M_i^-$ by looking at $\htheta$-weights. Hence $m \in M_{\lbd - n\beta_i}\setminus\{0\}$
is a highest weight vector if and only if it is annihilated by $E_i$. Now the usual argument can be used to determine the weight for which
$F_i^{n + 1}m_0$ is a highest weight vector under the condition $F_i^{n+1}m_0 \neq 0$.
Since the discussion so far does not guarantee this condition, we therefore use the following criterion:

\begin{lemm} \label{lemm:hw vector for black nodes}
For $n \ge 0$, the following are equivalent:
\begin{enumerate}
  \item We have $F_i^nm_0 \neq 0$ and $E_i F_i^{n + 1}m_0 = 0$.
  \item We have $\lbd(K_i) = \pm q^n$.
\end{enumerate}
\end{lemm}

\subsubsection{The case of $i = r$ for $s \ge 0$}

In this case we have $M_{\lbd - n\beta_r} = \bk B_r^nm_0$ for $n \ge 0$ by $\Ui_{\vsPair} = \tp{\Ui_{\vsPair'}(\frn^+)}\tp{\Ui_{\vsPair'}(\frb^-)}$ again.
By the argument used in the previous subsection, if $B_r^{n + 1}m_0$ is nonzero, $B_r^{n + 1}m_0$ is a highest weight vector if and only if it is annihilated by $\Ei_{r,r+1}$. Hence we can
use the following "local" structure to detect highest weight vectors:

\begin{lemm}
Let $\Ui_{1,0}$ be the $\imath$quantum group of type $\mathrm{AIII}_{1,0}$ with the parameter $\xi$. Then $M_r^-$ has the structure of highest weight $\Ui_{1,0}$-module given by
\begin{align*}
  \Ei = \Ei_{r,r+1},\quad \Fi = B_r,\quad d_1 = d_r,\quad D_2 = D_{r+1}.
\end{align*}
\end{lemm}
\begin{proof}
Only the $q$-Serre relations are nontrivial. Lemma \ref{lemm:commutation relations between br and hr} implies
\begin{align*}
  S_2(B_r,\Ei_{r,r+1}) = -[2]_q(qd_rD_{r+1}^{-2} + q^{-3}\xi(d_rD_{r+1}^{-2})^{-1})B_r
\end{align*}
on $M_r^-$. For the other relation, we can use the transpose of the same lemma.
\end{proof}

Now Proposition \ref{prop:str of Verma} can be applied to $M_r^-$.

\begin{lemm} \label{lemm:hw vectors for r}
The following are equivalent:
\begin{enumerate}
  \item There exists a nonzero finite dimensional quotient of $M_r^-$ as a $\Ui_{1,0}$-module.
  \item We have $\mu_r = [\lbd(k_r\Kb^{-1});-2n]_{q,\xi}$ for some $n \ge 0$. 
\end{enumerate}
\end{lemm}

\subsubsection{The case of $i = l \in \Ict\setminus\{r\}$}

This is the most complicated case since $M_{\lbd - n\beta_i}$ is no longer $1$-dimensional.

\begin{lemm} \label{lemm:fundamental structure of Ml-}
On $M_l^-$, the following hold:
\begin{enumerate}
  \item The subspace $M_l^-$ is generated by $m_0$ under the action of $B_l,\,t_l$ and $t_{l+1}$.
  \item For every $k \in \Ict\setminus\{l,l+1\}$, $t_k$ acts on $M_l^-$ by a scalar.
\end{enumerate}
\end{lemm}
\begin{proof}
By Lemma \ref{lemm:commutation between h for non-negative s} and Lemma \ref{lemm:commuting relations of h for negative s}, we have $[t_k,t_{k'}] = 0$ on $M_l^-$ if $\{k,k'\}\neq \{l,l+1\}$. We also have
$[t_k,B_l] = 0$ for $k \neq l,l+1$ by the defining relations and (\ref{eq:expanding qSerre polynomial}). These facts show
the statements.
\end{proof}

\begin{lemm}
Let $\Ui_{2,-1}$ be the $\imath$quantum group of type $\mathrm{AIII}_{2,-1}$ with the parameter $\xi$.
For any $l \in \Ict\setminus\{r\}$, $M_l^-$ has a structure of a highest weight $\Ui_{2,-1}$-module with the following action:
\begin{gather*}
\Ei = \Ei_{l,l+1},\quad \Hi = t_{l+1},\quad \Fi = B_l,\\ d_1 = d_l,\quad d_2 = d_{l + 1}.
\end{gather*}
\end{lemm}
\begin{proof}
Only the $q$-Serre relations are nontrivial. The relation $S_2(t_{l+1}, \Ei_{l,l+1}) = \xi \Ei_{l,l+1}$ on $M_l^-$ follows from Lemma \ref{lemm:qSerre for t and ei}.
To obtain $S_2(t_{l+1},B_l) = \xi B_l$ on $M_l^-$, consider the
restricted dual and use the discussion above
combining with Lemma \ref{lemm:symmetricity on chain space}.

The other $q$-Serre relations can be seen by direct computation.
\end{proof}

Now we have a surjective $\Ui_{2,-1}$-homomorphism from a Verma module of $\Ui_{2,-1}$ to $M_l^-$.
The following lemma follows immediately from Proposition \ref{prop:fin dim quotient for 2-1}.

\begin{lemm} \label{lemm:hw vectors for 1 to r-1}
Assume $\mu_{l+1} = [\lbdi_{l+1};0]_{q,\xi}$ for some $\lbdi_{l+1} \in \bk^{\times}$.
If $M_l^-$ has a nonzero finite dimensional quotient, we have $\lbd(k_l) = \eps q^{n + m}$ and $\mu_l = \eps [\lbdi_{l+1};n-m]_{q,\xi}$ for some $n,m \ge 0$ and $\eps \in \{1,-1\}$.
\end{lemm}

\subsubsection{Necessary conditions for $\dim \Li(\lbd,\mu) < \infty$}

Now we give a necessary condition for a Verma module to have a nonzero finite dimensional quotient.

\begin{prop} \label{prop:necessary condition for general type}
Let $(\lbd,\mu)$ be a weight. Additionally we assume $\mu_r = [\lbdi_r;0]_{q,\xi}$ for some $\lbdi_r \in \bk^{\times}$ when $s = -1$.
If $\Mi(\lbd,\mu)$ has a nonzero finite dimensional quotient, there exist $m_i,n_i \in \Z_{\ge 0}$ and $\eps_i \in \{1,-1\}$
satisfying 
\begin{gather*}
  \lbd(k_i) = \eps_i q^{m_i + n_i}\quad (1 \le i \le r-1),\quad \lbd(K_i) = \eps_i q^{m_i}\quad (r+1 \le i \le r + s)
\end{gather*}
and $\mu_l = [\lbdi_l;0]_{q,\xi}$ for $l \in \Jcp$, where
\begin{gather*}
  \lbdi_l = \eps_l q^{n_l - m_l}\lbdi_{l+1}\quad (1 \le l \le r-1),\quad \lbdi_r = \lbd(k_r\Kb^{-1})q^{-2m_r} \quad (s \ge 0). 
\end{gather*} 
\end{prop}
\begin{proof}
Fix $i \in (\Ict\cup\Ib)\setminus\{\tau(r)\}$. Since $\Li(\lbd,\mu)$ is finite dimensional, there is $m_i \ge 0$
such that $\Li(\lbd,\mu)_{\lbd - m_i\beta_i} \neq 0$ and $\Li(\lbd,\mu)_{\lbd - (m_i + 1)\beta_i} = 0$.
If $i \in \Ib$,  we have $F_i^{m_i} m_0 \neq 0$ and $E_iF_i^{m_i + 1}m_0 = 0$ since $\Mi(\lbd,\mu)_{\lbd - n\beta_i} = \bk F_i^n m_0$.
Then Lemma \ref{lemm:hw vector for black nodes} implies $\lbd(K_i) = \eps_i q^{m_i}$.

Next consider the case $i = r$ when $s \ge 0$. The same argument applies with Lemma \ref{lemm:hw vectors for r}.

Next consider the case $i = l \in \Ict\setminus\{r\}$. If $i = r -1$, the discussion above allows us to use Lemma \ref{lemm:hw vectors for 1 to r-1}
to see that $\lbd(k_{r-1}) = \eps_{r-1}q^{n_{r-1} + m_{r-1}}$ and $\mu_{r-1} = \eps_{r-1}[\lbdi_r;n_{r-1} - m_{r-1}]_{q,\xi}$.
By iterating this argument, we see the statement.
\end{proof}

Now we have the following corollary.

\begin{coro} \label{coro:simple integrable is a quotient of dominant integral Verma}
Let $V$ be a simple object of $\rep_{q,\vsPair}^{\int}\Ui$. Then there exists a dominant integral weight $[\Lbd]_{\xi}$ such that $V \cong \Li[\Lbd]$.
\end{coro}
\begin{proof}
Since $V$ is finite dimensional and admits a $\htheta$-weight space decomposition,
we can find a $\htheta$-weight $\lbd$ such that $V_{\lbd} \neq 0$ and $V_{\lbd + \beta_i} = 0$ for all $i \in (\Ict\cup \Ib)\setminus\{\tau(r)\}$. Note that $\{t_k\}_{k \in \Jcp}$
is a commuting family on $V_{\lbd}$ by Lemma \ref{lemm:commutation between h for non-negative s} and Lemma \ref{lemm:commuting relations of h for negative s}.

At first we consider the case that $\bk$ is algebraically closed. Then we have
a weight $(\lbd,\mu)$ such that there exists a surjective homomorphism $M = \Mi(\lbd,\mu) \longrightarrow V$ by Corollary \ref{coro:fin simple must be quotient of Verma}.
Then integrability and Proposition \ref{prop:necessary condition for general type} imply that $(\lbd,\mu)$ is a dominant integral weight, i.e., there exists $\Lbd \in X_{r,s}^+$ such that $(\lbd,\mu) = [\Lbd]_{\xi}$. This shows the statement.

Now consider a general base field $\bk$. Let $\bar{\bk}$ be an algebraic closure of $\bk$.
Then $V\otimes_{\bk}\bar{\bk}$ is an integrable $\Ui$-module over $\bar{\bk}$.
Moreover, the argument above implies that we can find a highest weight vector $v \in (V\otimes_{\bk}\bar{\bk})_{\lbd}$ of dominant integral weight $[\Lbd]_{\xi}$. Since such a weight is $\bk$-valued, we also have a highest weight vector in $V_{\lbd}$
of weight $[\Lbd]_{\xi}$. Then we have a nonzero homomorphism $\Mi[\Lbd]\longrightarrow V$, which is surjective by simplicity of $V$.
\end{proof}

\subsection{Simple integrable modules over the function field}
\label{ssect:comparison at 0}

In this subsection, we replace the base field $\bk$ by $\tbk = \bk(x)$, the field of rational functions over $\bk$, while
$q,\vs_+,\vs_-$ are still elements of $\bk$. Then we can consider a coideal subalgebra $\Ui_x = \Ui_{\vsPair x} \subset \Uq(\gl_N)\otimes_{\bk} \tbk$
with the parameter $\vsPair x = (\vs_+ x,\vs_- x) \in \tbk^2$.
We call this a \emph{linear parameter} with coefficient $\vsPair$. Note that
$\xi x^2 = (\vs_+ x)(\vs_- x)$ is separating since $q \in \bk^{\times}$.

To emphasize that we consider the function field,
some important $\Ui_x$-modules are denoted by symbols with the subscript $x$.
For $\Lbd \in X^*$ we write
\begin{align*}
  \Mi_{x}[\Lbd] &= \text{the Verma module for $\Ui_{x}$ of highest weight $[\Lbd]_{\xi x^2}$},\\
  \Li_{x}[\Lbd] &= \text{the simple quotient of } \Mi_{x}[\Lbd].
\end{align*}
For $\Lbd\in X_{r,s}^+$, we consider the submodule $\Mi_x[\Lbd]^{(i)} \subset \Mi_x[\Lbd]$ generated by highest weight vectors in $\sum_{n > 0} \Mi_x[\Lbd]_{\lbd - n\beta_i}$
for $i \in (\Ict\cup \Ib)\setminus\{\tau(r)\}$.  Then we define the following quotient of $\Mi_x[\Lbd]$:
\begin{align*}
  \Vi_{x}(\Lbd) &= \Mi_{x}[\Lbd]/\left(\sum_{i \in (\Ict\cup\Ib)\setminus\{\tau(r)\}} \Mi_x[\Lbd]^{(i)}\right).
\end{align*}
By Lemma \ref{lemm:hw vector for black nodes}, Lemma \ref{lemm:hw vectors for r} and Lemma \ref{lemm:sufficient condition at separating 2-1},
we have $\Vi_{x}(\Lbd)_{\lbd - n\beta_i} = 0$ for $n \gg 0$ and $i \in (\Ict\cup \Ib)\setminus\{\tau(r)\}$,
where $\lbd$ is the $\htheta$-weight component of $[\Lbd]_{\xi}$. The first objective of this subsection
is the following:

\begin{prop} \label{prop:sufficient condition for genericized parameter}
For $\Lbd \in X_{r,s}^+$ such that $\Mi_x[\Lbd] \neq 0$. Then $\Vi_x(\Lbd)$
is the unique nonzero finite dimensional quotient. In particular,
we have $\Li_x[\Lbd] = \Vi_x(\Lbd)$.
\end{prop}

The basic strategy is to introduce the $\bk[x]$-form of $\Vi_x(\Lbd)$ and consider its specialization.

Consider the $\bk[x]$-subalgebra $\Ui_{\bk[x]}$ of $\Ui_x$ generated by the usual generators.
We call $\Ui_{\bk[x]}$ the \emph{$\bk[x]$-form} of $\Ui_x$. For a $\Ui_x$-module $V_x$,
we define a \emph{$\bk[x]$-form} as a $\bk[x]$-free $\Ui_{\bk[x]}$-module $V_{\bk[x]}$ equipped with an isomorphism $V_{\bk[x]}\tensor_{\bk[x]}\tbk \cong V_x$. In general, a $\bk[x]$-form need not exist, and when it does, it need not be unique.
Also note that, if $V_x$ is a $\htheta$-weight module, so is $V_{\bk[x]}$
in the sense that it admits a $\htheta$-weight space decomposition.

For a $\bk[x]$-module $M$ and $a \in \bk$, we define a $\bk$-vector space $M|_{x = a}$ as follows:
\begin{align*}
  M|_{x = a} := M \otimes_{\bk[x]} \bk,
\end{align*}
where $\bk$ is regarded as a $\bk[x]$-algebra via $x \longmapsto a$. Since $\Ui_{\vsPair a}$
has the presentation given in Section~\ref{sect:preliminaries}, the specialization of a $\bk[x]$-form of a $\Ui_x$-module
can be viewed as a $\Ui_{\vsPair a}$-module.

Now we turn to our setting. We have the following $\bk[x]$-forms of Verma modules and their quotients:
\begin{align*}
  \Mi_{\bk[x]}[\Lbd] &= \Ui_{\bk[x]} m_0 \subset \Mi_{x}[\Lbd],\\
  \Li_{\bk[x]}[\Lbd] &= \Ui_{\bk[x]} [m_0] \subset \Li_{x}[\Lbd],\\
  \Vi_{\bk[x]}(\Lbd) &= \Ui_{\bk[x]} [m_0] \subset \Vi_{x}(\Lbd).
\end{align*}
Only $\bk[x]$-freeness for these modules is nontrivial. To see this for $\Mi_{\bk[x]}[\Lbd]$,
we consider each $\htheta$-weight space $\Mi_{\bk[x]}[\Lbd]_{\rho}$. This is finitely generated by the transposed version of Theorem \ref{thrm:weak triangular decomposition}. Moreover it is torsion-free since it is contained in a $\tbk$-vector space.
Then we see that $\Mi_{\bk[x]}[\Lbd]_{\rho}$ is $\bk[x]$-free since a finitely generated torsion-free $\bk[x]$-module is free.
The same discussion can be applied to the other modules.

Since all of $\Mi_{\bk[x]}[\Lbd]$, $\Li_{\bk[x]}[\Lbd]$ and $\Vi_{\bk[x]}[\Lbd]$ are generated by the highest
weight vector, their specializations at $x = 0$ are quotients of $\Mi_0[\Lbd]$.
The following lemma implies that we can use the highest weight theory of $\Uq(\gl_{r + s + 1}\times \gl_r)$
to determine such quotients:

\begin{lemm} \label{lemm:extended action when vs is 0}
Let $[\Lbd]_0$ be an integral weight.
Then the action of $\Ui_0$ on $M = \Mi_0[\Lbd]$ extends to an action of $\Uq(\gl_{r+s+1}\times \gl_r)$ so that $D_jm_0 = q^{\Lbd_j}m_0$ for $j \in \J$. Moreover, a subspace $N \subset M$ is $\Ui_0$-stable if and only if it is $\Uq(\gl_{r + s + 1}\times \gl_r)$-stable.
\end{lemm}
\begin{proof}
First we show the following formula for $k \in \Jcp$,
where $c_k$ is the element defined in Lemma \ref{lemm:some simple elements at 0}:
\begin{align*}
 c_k m_0 =
q^{\Lbd_{\pi(k)} - \Lbd_k}\prod_{j = k + 1}^r q^{2^{j - k - 1}(\Lbd_{\pi(j)} - \Lbd_j)}m_0.
\end{align*}

To see this, it suffices to show
\begin{align*}
 c_k - (q - q^{-1})^{2^{r - k}}t_k\prod_{j = k + 1}^r t_j^{2^{j - k - 1}} \in \sum_{j \in [k,r]\setminus\{\tau(r)\}} \Ui(\Ui)_{\beta_j},
\end{align*}
where $(\Ui)_{\beta}$ is the $\htheta$-weight space of $\Ui$
of $\htheta$-weight $\beta$. Note that the order of the factors in the second monomial is immaterial by Lemma \ref{lemm:commutation between h for non-negative s}. For convenience, we write $c'_k$ for the second monomial.

This is immediate for $k = r$ since $c_r = (q - q^{-1})t_r$.
For other cases, we use the downward induction on $l$.
Note the following formula for $l \in \Jcp\setminus\{r\}$:
\begin{align*}
 t_l = [[B_{\tau(l)},t_{l + 1}]_{q^{-1}},B_l]_q + t_{l + 1}k_l^{-1}.
\end{align*}
Hence we have
\begin{align*}
 qt_{l + 1}t_l - q^{-1}t_lt_{l + 1}
= -[S_2(t_{l+1},B_{\tau(l)}),B_l] + [[B_{\tau(l)},t_{l+1}]_{q^{-1}},[t_{l+1},B_l]_{q^{-1}}]_{q^2} + (q - q^{-1})t_{l + 1}^2k_l^{-1}.
\end{align*}
By Lemma \ref{lemm:commutation between h for non-negative s} and Lemma \ref{lemm:qSerre for t and ei}, we have
\begin{align*}
c'_l
\equiv \frac{1}{q - q^{-1}}[[B_{\tau(l)},c'_{l+1}]_{q^{-1}}, [c'_{l+1},B_l]_{q^{-1}}]_{q^{2}} + {c'_{l+1}}^2k_l^{-1}
\mod \sum_{j \in [l,r]\setminus\{\tau(r)\}} \Ui(\Ui)_{\beta_j}.
\end{align*}
The desired congruence now follows by considering $\htheta$-weights
and applying Theorem \ref{thrm:weak triangular decomposition}.

Next we show that $c_k$ is invertible on $M$ for $k \in \Jcp$.
It suffices to show that $M$ is spanned by eigenvectors of $c_k$ with nonzero eigenvalues.

Take $m \in M$ such that $c_km = \gamma m$ with $\gamma \in \bk^{\times}$. Then $E_im,\, F_im,\, D_jm, d_lm$ lie in the eigenspace with eigenvalue $\gamma$ for $i \in \Ib,\,j \in \Jb, l \in \Jcp$. We also see that $B_lm$ with $l \in \Ic$ is a linear combination of eigenvectors of $c_k$ with eigenvalues in $q^{\Z}\gamma$ since
$c_k$ and $B_l$ satisfy either
$[c_k,B_l] = 0$ or $[c_k,[c_k,B_l]_{q^n}]_{q^{-n}} = 0$ for some $n > 0$.
Hence the sum of all eigenspaces of $c_k$ with nonzero eigenvalues
is a $\Ui$-submodule of $M$. Moreover it contains $m_0$ by the formula for $c_km_0$ above. Since $m_0$ generates $M$, we see that $c_k$
is invertible on $M$.

Now it follows from Lemma \ref{lemm:some simple elements at 0} that
the $\Ui_0$-action on $M$ extends to the subalgebra of $\Uq(\gl_N)$ generated by the following elements:
\begin{align*}
  K_i^{-1}E_i,\quad F_i,\quad D_j^{\pm 1},\quad (D_kD_{\pi(k)}^{\pm 1})^{\pm 1},
\end{align*}
where $i \in I\setminus\{\tau(r)\},\,j \in \Jb,\,k \in \Jcp$. Note that the actions of $D_j^{\pm 1}$ and $(D_kD_{\pi(k)}^{\pm 1})^{\pm 1}$
are simultaneously diagonalizable. Since the above elements are weight vectors with respect to the adjoint action of $\Uq(\gl_{r+s+1}\times \gl_r)$,
we can define the actions of $D_k^{\pm 1}$ and $D_{\pi(k)}^{\pm 1}$ for $k \in \Jcp$
which are uniquely determined by the eigenvalues of these elements on the highest weight vector $m_0$. Now we obtain the statement by setting $D_jm_0 = q^{\Lbd_j}m_0$ for $j \in \J$.

To see the latter half of the statement, note that we can reconstruct the $\mathfrak{h}$-weight space decomposition of $M$
by using the action of $d_k,\,c_k,\,D_j$ where $k \in \Jcp$ and $j \in \Jb$. This implies that a $\Ui_0$-stable
subspace $N \subset M$ is $\Uq(\mathfrak{h})$-stable. Then Lemma \ref{lemm:some simple elements at 0} implies that
$N$ is $\Uq(\gl_{r+s+1}\times \gl_r)$-stable.
\end{proof}

Now we prove Proposition \ref{prop:sufficient condition for genericized parameter}

\begin{proof}[Proof of Proposition \ref{prop:sufficient condition for genericized parameter}]
Consider the $\bk[x]$-form $\Vi_{\bk[x]}(\Lbd)$. Its specialization at $x=0$ is a highest weight module of dominant integral weight $[\Lbd]_0$,
for which the $\htheta$-weight space of $\htheta$-weight $\lbd - n\beta_i$ is $0$ for $n \gg 0$ and $i \in (\Ict\cup\Ib)\setminus\{\tau(r)\}$. Moreover, $\Ui_0$-action on $\Vi_{\bk[x]}[\Lbd]|_{x = 0}$ extends to an action of $\Uq(\gl_{r+s+1}\times\gl_r)$
by Lemma \ref{lemm:extended action when vs is 0}.
Hence $\Vi_{\bk[x]}(\Lbd)|_{x = 0}$ is finite dimensional and simple by the well-known fact on Verma modules of $\Uq(\gl_{r+s+1}\times\gl_r)$.
Then we see that the canonical quotient map $\Vi_{\bk[x]}(\Lbd)\longrightarrow \Li_{\bk[x]}[\Lbd]$ becomes an isomorphism after specialization at $x = 0$. Now the freeness of $\Li_{\bk[x]}[\Lbd]$ implies that the original quotient map is also injective and that they are of finite rank. This shows $\Vi_x(\Lbd)= \Li_x[\Lbd]$ and finite dimensionality of $\Vi_x(\Lbd)$.

The uniqueness part follows by the same discussion.
The assertion about specialization also follows from the proof.
\end{proof}

From this proof, we also see the following lemma:
\begin{lemm}
For $\Lbd \in X_{r,s}^+$ such that $\Mi_x[\Lbd] \neq 0$,
we have $\Vi_{\bk[x]}(\Lbd)|_{x = 0} \cong V_q^{r,s}(\Lbd)$
as $\Ui_0$-modules. 
\end{lemm}

The following is a consequence of the uniqueness of finite dimensional quotients of $\Mi_x[\Lbd]$ and Corollary \ref{coro:simple integrable is a quotient of dominant integral Verma}:
\begin{coro}
The category $\rep_{q,\vsPair x}^{\int}\Ui$ is semisimple.
\end{coro}
\begin{proof}
 It suffices to show that any extension of a simple object by
a simple object is trivial. For two distinct highest weights $[\Lbd]_{\xi x^2}$
and $[\Lbd']_{\xi x^2}$, the usual argument applies.

Next consider $V$ which is an extension of $\Li_x[\Lbd]$ by $\Li_x[\Lbd]$. Write $[\Lbd]_{\xi x^2}=(\lbd,\mu)$. If the action of $t_k$ for $k \in \Jcp$ is semisimple on the $\htheta$-weight space $V_{\lbd}$, we see
that $V$ is a split extension since any nonzero
element of $V_{\lbd}$ is a highest weight vector.

To see this, we consider the following subspace of $V$:
\begin{align*}
 V_l^- := \bigoplus_{n \ge 0}V_{\lbd - n \beta_l},\quad (l \in \Jcp\setminus\{\tau(r)\}).
\end{align*}
By the discussion in Subsection \ref{ssect:hw vectors in Verma modules}, each subspace
can be viewed as a $\Ui$-module of a suitable type.
We deduce the semisimplicity
of $t_k$, by downward induction on $l$, using Lemma \ref{lemm:semisimplicity of t (1,0)}
and Lemma \ref{lemm:semisimplicity of t (2,-1)}. Note that semisimplicity of $t_r$ in the case $s = -1$ follows from the definition of integrability.
\end{proof}

In particular, every integrable $\Uq$-module is semisimple as a $\Ui_x$-module.
To determine its irreducible decomposition, the following lemma is useful.
We provide it in the most convenient form for later use.
For convenience, we define $[V:0] = 0$ for any $V$. We write $\Vi_{\vsPair a}(\Lbd)$ for the specialization of $\Vi_{\bk[x]}(\Lbd)$ at $x = a$.

\begin{lemm} \label{lemm:comparison of multiplicity}
Let $V_x$ be a finite dimensional integrable $\Ui_x$-module and $V_{\bk[x]}$ be its $\bk[x]$-form.
\begin{enumerate}
 \item We have $[V_x: \Vi_x(\Lbd)] = [V_{\bk[x]}\mid_{x = 0}: V_q^{r,s}(\Lbd)]$ for all $\Lbd$.
 \item Take $a \in \bk$ and assume $\Vi_{\vsPair a}(\Lbd)$ is simple if $[V_x: \Vi_x(\Lbd)] \neq 0$. Also assume $[\Lbd]_{\xi a^2} \neq [\Lbd']_{\xi a^2}$ when $\Lbd \neq \Lbd',\,[V_x: \Vi_x(\Lbd)]\neq 0,\,[V_x: \Vi_x(\Lbd')]\neq 0$.
Then $V_{\bk[x]}|_{x = a}$ is a semisimple $\Ui_{\vsPair a}$-module with the following irreducible decomposition:
\begin{align*}
 V_{\bk[x]}|_{x = a} \cong \bigoplus_{\Lbd \in X_{r,s}^+} \Vi_{\vsPair a}(\Lbd)^{[V_{\bk[x]}|_{x = 0}:V_q^{r,s}(\Lbd)]}.
\end{align*}
\end{enumerate}
\end{lemm}
\begin{proof}
It suffices to show the following under the condition in the statement (2):
\begin{align*}
 V_{\bk[x]}|_{x = a} \cong \bigoplus_{\Lbd \in X_{r,s}^+} \Vi_{\vsPair a}(\Lbd)^{[V_x:\Vi_x(\Lbd)]}.
\end{align*}
Actually we see (1) by considering the case $a = 0$ and also see (2)
by (1) combining with the above equality.

Consider $A = \bk[x]_{(x-a)}$ and the $A$-form $V_A := V_{\bk[x]}\otimes_{\bk[x]} A$. Note that $V_A$ is a free $A$-module of finite rank
and generates $V_x$ as a $\tbk$-module.

Let $V_x^+ \subset V_x$ be the $\tbk$-subspace spanned by highest weight vectors. Then $V^+_A := V_x^+ \cap V_A$
satisfies $\tbk V^+_A = V_x^+$. Now consider the $\Ui_A$-submodule $V^{\circ}_A$ generated by $V^+_A$. This is also an $A$-form of $V_x$
and contained in $V_A$. Hence we have the following homomorphism of $\Ui_{\vsPair a}$-modules:
\begin{align} \label{eq:comparison of kx-form}
  V^{\circ}_A|_{x = a} \longrightarrow V_A|_{x = a}\cong V_{\bk[x]}|_{x = a}.
\end{align}

Now consider a simultaneous decomposition of $V_A^+$ with respect to $\Ui_A(\htheta)$ and $\{t_k\}_{k \in \Jcp}$, which is possible because the weights $[\Lbd]_{\xi a^2}$ corresponding to distinct labels occurring in $V_x$ are pairwise distinct.
In particular, we can take an $A$-basis $(v_k)_{k \in K}$ of $V^+_A$ consisting of
highest weight vectors. Then each $v_k$ generates a simple direct summand $V_{k,x}$ of $V_x$
and we have $V_x = \bigoplus_{k \in K} V_{k,x}$. Moreover $V_{k,A} := \Ui_Av_k \subset V^{\circ}_A$ is an $A$-form of $V_{k,x}$. By our assumption on $a$,
$V_{k,A}|_{x = a}$ is simple for every $k$. This implies that $V^{\circ}_A|_{x = a}$ has the following irreducible decomposition.
\begin{align*}
  V^{\circ}_A|_{x = a} = \bigoplus_k V_{k,A}|_{x = a}
\end{align*}
Hence it suffices to show that the homomorphism (\ref{eq:comparison of kx-form}) is an isomorphism. Since we have $\dim V^{\circ}_A|_{x = a} = \dim V_A|_{x = a} = \dim_{\tbk} V_x$,
we can reduce it to showing that the image $W$ of $V^{\circ}_A|_{x = a}$ also has the same dimension.

Note that there is a subset $L \subset K$ such that
\begin{align*}
  W \cong \bigoplus_{k \in L} V_{k,A}|_{x = a}
\end{align*}
since $V^{\circ}_A|_{x = a}$ is semisimple. To show $L = K$, it suffices to show that the subspace $W^+$ generated by highest weight vectors in $W$
is $\abs{K}$-dimensional. Consider the inclusion map $V^+_A \longrightarrow V_A$. Since $A$ is a PID, we have the following matrix
presentation of this map after choosing suitable bases $\{\phi_i\}_i$ and $\{\psi_j\}_j$ of $V^+_A$ and $V_A$:
\begin{align*}
  \begin{pmatrix}
    d_1 &   0 & \cdots &  0 \\
      0 & d_2 & \cdots &  0 \\
    \vdots & \vdots & \ddots & \vdots\\
      0 &   0 & \cdots &  d_{\abs{K}} \\
      0 & 0 & \cdots & 0 \\
      \vdots & \vdots &  & \vdots \\
      0 & 0 & \cdots & 0
  \end{pmatrix}.
\end{align*}
Then each $d_i$ is nonzero by the injectivity of the map. Moreover each $d_i$ is invertible in $A$ since, if not, we have $d_i^{-1}\phi_i = \psi_i \in V_x^+ \cap V_A = V^+_A$
which contradicts to the assumption that $\{\phi_i\}_i$ is basis of $V^+_A$.
This shows that $\dim W^+ \ge \abs{K}$ since the image of $V^+_A$ in $V_A|_{x = a}$ is contained in $W^+$.
\end{proof}

Now we have the following:

\begin{prop} \label{prop:non-vanishing of classical modules}
 The simple objects of $\rep_{q,\vsPair x}^{\int}\Ui$ are parametrized by $X_{r,s}^+$ via
$\Lbd \longmapsto \Vi_x(\Lbd)$.
\end{prop}
\begin{proof}
By Corollary \ref{coro:simple integrable is a quotient of dominant integral Verma} and the fact
that $[\Lbd]_{\xi x^2} \neq [\Lbd']_{\xi x^2}$ when $\Lbd \neq \Lbd'$, it suffices to show
$\Vi_x(\Lbd) \neq 0$ for all $\Lbd \in X_{r,s}^+$.

This follows by applying Lemma \ref{lemm:comparison of multiplicity} (1) to $V\otimes_{\bk}\tbk$ and its $\bk[x]$-form $V\otimes_{\bk}\bk[x]$, where $V$ is a finite dimensional integrable $\Uq(\gl_N)$-module. Note that every simple integrable $\Uq(\gl_{r+s+1}\times \gl_r)$-module appears as a direct summand
of an integrable $\Uq(\gl_N)$-module.
\end{proof}

\subsection{Classical modules}
\label{ssect:classical modules}

Since $\Vi_x(\Lbd)$ has a $\bk[x]$-form, we can use it to obtain a natural family of integrable $\Ui$-modules
which can be viewed as quantizations of simple integrable representations of $\gl_{r+s+1}\times\gl_r$.

\begin{defn} \label{defn:classical module}
For $\Lbd \in X_{r,s}^+$, we define the \emph{classical module} $\Vi(\Lbd)$ associated with $\Lbd$ as
\begin{align*}
 \Vi(\Lbd) := \Vi_{\bk[x]}(\Lbd)|_{x = 1}.
\end{align*}
\end{defn}
\begin{rema}
When $\xi$ is not separating, the classical module $\Vi(\Lbd)$ can depend on the choice of $\Lbd$ lifting its highest weight $[\Lbd]_\xi$ at $x=1$.
If $\xi$ is separating, we do not have this ambiguity.
\end{rema}

We collect some fundamental properties of classical modules in the following lemma.

\begin{lemm} \label{lemm:fundamental properties of classical modules}
For $\Lbd \in X_{r,s}^+$, the following statements hold:
\begin{enumerate}
  \item The classical module $\Vi(\Lbd)$ is a finite dimensional integrable highest weight $\Ui$-module with the following dimension:
  \begin{align*}
    \dim \Vi(\Lbd) = \prod_{1 \le i < j \le r + s + 1}\frac{\Lbd_i - \Lbd_j + j - i}{j - i}\times \prod_{1 \le i < j \le r}\frac{\Lbd_{\pi(i)} - \Lbd_{\pi(j)} + j - i}{j - i}.
  \end{align*}
   In particular, $\Vi(\Lbd)$ is nonzero.
  \item The classical module $\Vi_{\vsPair}(\Lbd)$ is simple if and only if $\Vi_{\vsPair}(\Lbd) \cong \Vi_{\vsPair'}(\Lbd)^{\vee}$.
\end{enumerate}
\end{lemm}
\begin{proof}
(1) The dimension formula follows from $\dim \Vi(\Lbd) = \mathrm{rank} \Vi_{\bk[x]}(\Lbd) = \dim \Vi_{\bk[x]}(\Lbd)|_{x = 0} = \dim V_q^{r,s}(\Lbd)$.
Since $\Vi_x(\Lbd)$ has a highest weight vector of weight $[\Lbd]_{\xi x^2}$,
$\Vi(\Lbd)$ is a finite dimensional quotient of $\Mi[\Lbd]$. Hence it is integrable highest weight module
by Lemma \ref{lemm:fin quotient is integrable}.

(2) If $\Vi_{\vsPair}(\Lbd)$ is simple,
we have $\dim \Vi_{\vsPair'}(\Lbd) = \dim \Vi_{\vsPair}(\Lbd) = \dim \Li_{\vsPair}[\Lbd] = \dim \Li_{\vsPair'}[\Lbd]$. On the other hand, we have a surjection $\Vi_{\vsPair'}(\Lbd)\longrightarrow \Li_{\vsPair'}[\Lbd]$. Hence
this map is an isomorphism, and the claim follows from $\Li_{\vsPair}[\Lbd]\cong \Li_{\vsPair'}[\Lbd]^{\vee}$.

Conversely, if $\Vi_{\vsPair}(\Lbd)\cong \Vi_{\vsPair'}(\Lbd)^{\vee}$ holds,
we have a nonzero homomorphism $\Li_{\vsPair}[\Lbd]\longrightarrow \Vi_{\vsPair}(\Lbd)$, which is injective by simplicity of $\Li_{\vsPair}[\Lbd]$.
Moreover, it is surjective since its image contains a highest weight vector in $\Vi_{\vsPair}(\Lbd)$ of weight $[\Lbd]$. This proves $\Vi_{\vsPair}(\Lbd)\cong \Li_{\vsPair}[\Lbd]$.
\end{proof}

As a consequence, we have the following converse of Proposition \ref{prop:necessary condition for general type} for integral weights.

\begin{coro} \label{coro:characterization of verma admitting fin dim quotients}
For an integral weight $[\Lbd]$, the following are equivalent.
\begin{enumerate}
  \item It is dominant.
  \item The associated Verma module $\Mi[\Lbd]$ has a nonzero finite dimensional quotient.
\end{enumerate}
\end{coro}
\begin{proof}
  It suffices to show (i) $\Longrightarrow$ (ii). Lemma \ref{lemm:fundamental properties of classical modules} (1) shows that
  the classical module $\Vi(\Lbd)$ gives a nonzero finite dimensional quotient of $\Mi[\Lbd]$.
\end{proof}

We see the following from Corollary \ref{coro:simple integrable is a quotient of dominant integral Verma}
and Corollary \ref{coro:characterization of verma admitting fin dim quotients}:

\begin{coro} \label{coro:classification of simple integrable modules}
The simple objects of $\rep_{q,\vsPair}^{\int}\Ui$ are parametrized by dominant integral weights via $[\Lbd]_{\xi}\longmapsto \Li_{\vsPair}[\Lbd]$.
\end{coro}
\begin{rema}
In the present paper, we do not determine which quotient of $\Mi[\Lbd]$ is simple in general. Actually $\Vi(\Lbd)$ is not necessarily simple.
We also do not know whether any simple object of $\rep_{q,\vsPair}^{\int}\Ui$ is of the form $\Vi(\Lbd)$ for some $\Lbd \in X_{r,s}^+$.

In the case $(r,s) = (2,-1)$ and $\xi = -1$, this is true. Take $\Lbd \in X_{2,-1}^+$ and set $\Lbd' = (\Lbd_1,\Lbd_3,\Lbd_2,\Lbd_4) \in X^*$.
By the discussion in Remark \ref{rema:characterization of simple quotient 2-1}, we see
\begin{align*}
\Li[\Lbd] \cong
\begin{cases}
  \Vi(\Lbd) & (\Lbd_1 < \Lbd_3 \text{ or }\Lbd_4 < \Lbd_2),\\
  \Vi(\Lbd) & (\Lbd_1 \ge \Lbd_4 \ge \Lbd_3 \ge \Lbd_2),\\
  \Vi(\Lbd) & (\Lbd_4 \ge \Lbd_1 \ge \Lbd_2 \ge \Lbd_3),\\
  \Vi(\Lbd') & (\text{otherwise}).
\end{cases}
\end{align*}
\end{rema}

For later use, we provide some multiplicity formulas under simplicity assumptions.

Before giving the statement, we introduce some notation. The algebra $\Uq(\gl_N)$ is regarded as a subalgebra of $\Uq(\gl_{N+2})$ via
\begin{align*}
D_j \longmapsto D_{j+1},\,E_i \longmapsto E_{i + 1},\,F_i \longmapsto F_{i+1}.
\end{align*}
If we fix a parameter $\vsPair$ and consider the subalgebras $\Ui_{r,s} \subset \Uq(\gl_N)$ and $\Ui_{r+1,s} \subset \Uq(\gl_{N+2})$, we see that the embedding induces an
embedding $\Ui_{r,s} \subset \Ui_{r+1,s}$. For this embedding, we define $\Lbd' \prec \Lbd$ for $\Lbd' \in X_{r,s}^+$ and $\Lbd \in X_{r+1,s}^+$
by
\begin{align*}
\Lbd' \prec \Lbd \stackrel{\mathrm{def}}{\Leftrightarrow}
\begin{cases}
\Lbd_{j} \ge \Lbd'_j \ge \Lbd_{j + 1} & (1 \le j \le r + s + 1),\\
\Lbd_{j + 1} \le \Lbd'_j \le \Lbd_{j + 2} & (r + s + 2 \le j \le N).  
\end{cases}
\end{align*}

Then Lemma \ref{lemm:comparison of multiplicity} shows the \emph{interlacing law} for the branching rule along the inclusion $\Ui_{r,s}\longrightarrow \Ui_{r+1,s}$:

\begin{prop} \label{prop:interlacing law}
For $\Lbd \in X_{r+1,s}^+$, assume that $\Vi(\Lbd')$ is simple for
all $\Lbd' \in X_{r,s}^+$ satisfying $\Lbd' \prec \Lbd$
and that $[\Lbd']_{\xi} \neq [\Lbd'']_{\xi}$ for such $\Lbd' \neq \Lbd''$.
Then $\Vi(\Lbd)|_{\Ui_{r,s}}$ is semisimple and
has the following irreducible decomposition:
\begin{align*}
 \Vi(\Lbd)|_{\Ui_{r,s}} \cong \bigoplus_{\Lbd' \prec \Lbd} \Vi(\Lbd').
\end{align*}
\end{prop}

We next compare tensor product multiplicities with their classical counterparts.
For the formula in terms of Littlewood--Richardson coefficients,
see \cite{fulton1991}*{Exercise~6.11(a), Eq.~(6.7)}.

\begin{prop} \label{prop:littlewood-richardson}
For $\Lbd,\Lbd' \in X_{r,s}^+$ and $\Gamma \in X^+$, assume that $\Vi(\Lbd')$ is simple when $V^{r,s}(\Lbd')$ appears as a direct summand of $V^{r,s}(\Lbd)\otimes V(\Gamma)$ and that $[\Lbd']_{\xi}\neq [\Lbd'']_{\xi}$
for such $\Lbd'\neq \Lbd''$. Then $\Vi(\Lbd)\otimes V_q(\Gamma)$
is semisimple and has the following decomposition:
 \begin{align*}
 \Vi(\Lbd)\otimes  V_q(\Gamma) = \bigoplus_{\Lbd' \in X_{r,s}^+}\Vi(\Lbd')^{\oplus [V^{r,s}(\Lbd)\tensor V(\Gamma):V^{r,s}(\Lbd')]}.
 \end{align*}
\end{prop}

\begin{rema}
(1) More generally, the multiplicity formulas above hold for the specialization at $x = 1$ of any $\bk[x]$-form of $\Vi_x(\Lbd)$.
(2) If we define $\Ui_{0,s}$ as $\Uq(\gl_{s+1})$, the above formulas still hold for $\Ui_{0,s} \subset \Ui_{1,s}$ by the same argument. We omit the details.
\end{rema}

Finally we prove Proposition \ref{prop:non-vanishing of Verma modules}.
\begin{proof}[Proof of Proposition \ref{prop:non-vanishing of Verma modules}]
Consider the left ideal $N$ generated by $(E_i)_{i \in \Ib} \cup (\Ei_{l,l+1})_{l \in \Ict\setminus\{r\}}\cup (\tEi_{l,l+1})_{l \in \Ict\setminus\{r\}}$ and $\Ei_{r,r+1}$ if $s \ge 0$. This is proper since it is contained in the kernel of the counit $\eps|_{\Ui}$. Moreover, since each element of this generating set
is a $\htheta$-weight vector with respect to the adjoint action, the quotient $\Ui/N$ admits a $\htheta$-weight space decomposition.

Now fix a weight $(\lbd,\mu)$ and consider the $\Ui$-submodule of $\Ui/N$ generated by $(D_j - \lbd_j)_{j \in \Jb}\cup (d_k - \lbd_k)_{k \in \Jcp} \cup (t_k - \mu_k)_{k \in \Jcp}$. What we need to show is that $[1] \in \Ui/N$ is not contained in this submodule. By the commutation relation shown in
Section \ref{sect:commutation relations} and Theorem \ref{thrm:weak triangular decomposition}, $\Ui/N = \Ui(\frb^-)[1]$. Hence its $\htheta$-weight space of $\htheta$-weight $0$ is generated by $[1]$ under the action of
$\Ui(\htheta)$ and $\{t_k\}_{k \in \Jcp}$. Moreover, the commutation relation in Section \ref{sect:commutation relations} implies that
it is spanned by the following set as a $\bk$-vector space:
\begin{align*}
 \{t_1^{m_1}t_2^{m_2}\cdots t_r^{m_r}d_1^{n_1}d_2^{n_2}\cdots d_r^{n_r}D_{r + 1}^{l_{r + 1}}D_{r + 2}^{l_{r + 2}}\cdots D_{r + s + 1}^{l_{r + s + 1}}[1]\mid m_k \in \Z_{\ge 0},\,n_k \in \Z,\,l_j \in \Z\}.
\end{align*}
Hence it suffices to show that this family is $\bk$-linearly independent in $\Ui/N$.

If there is a nontrivial linear combination which vanishes in $\Ui/N$, it gives a necessary condition on $(\lbd,\mu)$ for having a nonzero Verma module.
Since such a condition is described by an algebraic function, we obtain a contradiction if the set of $(\lbd,\mu)$ with $\Mi(\lbd,\mu) \neq 0$ is Zariski dense.
Indeed, it is Zariski dense since it contains $\{[\Lbd]_{\xi}\}_{\Lbd \in X_{r,s}^+}$.
\end{proof}

\section{Quantum Schur duality of type B}

In this section, we establish quantum Schur duality of type~$B$ on the tensor
power $V^{\otimes n}$ of the vector representation. When $\xi$ is
$n$-separating, which is equivalent to semisimplicity of the Hecke algebra, we identify the multiplicity spaces of the Specht
modules in $V^{\otimes n}$ with the corresponding classical
$\Ui$-modules and prove that these modules are simple.

For the proof, we use induction on the rank $r$.
The induction step for $r \ge 2$ uses the interlacing law.
For the case $r = 1$, we compute central characters using the $K$-matrix.
\subsection{Hecke algebras and quantum Schur duality in type $B$}

Let us recall the Hecke algebras of type $B$. In the present paper,
we use the realization as the Ariki--Koike algebra with two parameters; see \cites{ariki1994,dipper1992}.

\begin{defn}
Let $A$ be a unital commutative $\bk$-algebra. For $\xi \in A$, we define $\cl{H}^B_{n,A}(\xi)$
as a unital $A$-algebra generated by $(T_i)_{i = 0}^{n-1}$ with the following relations:
\begin{align*}
  (T_0 - \xi)(T_0 + 1) &= 0, & T_0T_1T_0T_1 &= T_1T_0T_1T_0,\\
  (T_i - q^2)(T_i + 1) &= 0\quad (1 \le i \le n - 1), & T_iT_{i - 1}T_i &= T_{i - 1}T_iT_{i - 1} \quad (2 \le i \le n-1),\\
  & &  T_iT_j &= T_jT_i \quad (0 \le i < j-1).
\end{align*}
\end{defn}

Let $\mathrm{Bip}(n)$ be the set of bipartitions of $n$ and
$\bip{r+s+1,r}{n}$ denote the set of elements of $\mathrm{Bip}(n)$ whose first and second components have at most $r + s + 1$ and $r$ parts respectively. Note that we have a canonical identification:
\begin{align*}
 \bip{r+s+1,r}{n} \cong \{\Lbd \in X_{r,s}^+\mid \Lbd_j \ge 0 \text{ for }j \in J,\,\sum_j \Lbd_j = n\}.
\end{align*}
For each $\Lbd \in \bip{}{n}$, let $S_A^{\Lbd}$ be the corresponding Specht module of $\cl{H}_{n,A}^B(\xi)$; see \cite{dipper1998} for details.
It is free over $A$, and for any $\bk$-algebra homomorphism $A \longrightarrow A'$ there is a canonical isomorphism $S_A^{\Lbd}\otimes_A A' \cong S_{A'}^{\Lbd}$.

The following criterion for semisimplicity is a special case of Ariki's result \cite{ariki1994a}*{Main Theorem}.
We say that $\xi$ is \emph{$n$-separating} when $[k]_{q,-\xi} \in A^{\times}$ for $-n < k < n$.
\begin{prop} \label{prop:semisimplicity of the type B Hecke algebra}
Assume $A$ is a field. Then $\cl{H}^B_{n,A}(\xi)$ is semisimple if and only if $\xi$ is $n$-separating. In this case, its simple modules
are classified by bipartitions of $n$ via
\begin{align*}
\Lbd \longleftrightarrow S_{A}^{\Lbd}.
\end{align*}
\end{prop}

Note that we have an anti-multiplicative involution $x \longmapsto x^*$ on $\cl{H}_{n,A}^B(\xi)$ characterized by $T_i^* = T_i$ for $0 \le i \le n-1$.
Then we can take the dual $M^{\vee}$ of a $\cl{H}_{n,A}^B(\xi)$-module $M$ by considering the action $(xf)(m) = f(x^*m)$ for $f \in M^{\vee}$.
Since the algebra $\cl{H}_{n,A}^B(\xi)$ has a cellular structure (\cite{dipper1998}*{Theorem 3.26}), every simple module is self-dual by \cite{graham1996}*{Theorem 3.4}.
Hence we have $(S^{\Lbd}_A)^{\vee} \cong S^{\Lbd}_A$ for any bipartition $\Lbd$ of $n$ when $A$ is a field and $\xi$ is $n$-separating.

Now we provide the setup for Schur duality of type $B$.
Let $V$ be the vector representation of $\Uq$ and fix a parameter $\vsPair$ of $\Ui$. Then we have $\mathrm{End}_{\Ui}(V) = \bk\id_V \oplus \bk K$, where
\begin{align} \label{eq:K-matrix}
 K = \sum_{j \in \Jb}\xi E_{jj} + \sum_{k \in \Jcp} \left((\xi - 1)E_{\pi(k)\pi(k)} + \vs_+ E_{k\pi(k)} + \vs_- E_{\pi(k)k}\right).
\end{align}
Let $\hat{R}$ be the braiding on $V\otimes V$ associated with $\Uq$:
\begin{align} \label{eq:braiding}
 \hat{R} = \sum_{i,j} q^{\delta_{ij}}E_{ji}\otimes E_{ij} + (q - q^{-1})\sum_{i < j} E_{ii}\otimes E_{jj}.
\end{align}
Then these matrices induce an action of $\cl{H}_{n,\bk}^B(\xi)$ on $V^{\otimes n}$:
\begin{align*}
T_0 = K\otimes (\id_V)^{\otimes (n - 1)},\quad T_i = (\id_V)^{\otimes (i - 1)}\otimes q\hat{R}\otimes (\id_V)^{\otimes (n - i -1)}.
\end{align*}
This action commutes with that of $\Ui$, making $V^{\otimes n}$ a
$(\Ui_{\vsPair},\cl{H}_{n,\bk}^B(\xi))$-bimodule.
The $\Uq$-module isomorphism $V^{\vee} \cong V$ induces an isomorphism
of $(\Ui_{\vsPair'},\cl{H}_{n,\bk}^B(\xi))$-bimodules
$(V^{\otimes n})^{\vee} \cong V^{\otimes n}$.

\begin{thrm}[cf.~{\cite{BWW18}*{Theorems~2.6 and~4.4}} and {\cite{ShWa23}*{Theorem~4.6}}] \label{thrm:schur duality of type B}
If $\xi$ is $n$-separating, the following statements hold:
\begin{enumerate}
  \item For every $\Lbd \in \bip{r+s+1,r}{n}$, the associated classical module $\Vi(\Lbd)$ is simple.
  \item As a $(\Ui_{\vsPair},\cl{H}_{n,\bk}^B(\xi))$-bimodule, $V^{\otimes n}$ has the following irreducible decomposition:
  \begin{align*}
    V^{\otimes n} \cong \bigoplus_{\Lbd \in \bip{r+s+1,r}{n}} \Vi(\Lbd)\tensor S_{\bk}^{\Lbd}.
  \end{align*}
\end{enumerate}
\end{thrm}

The key step is to analyze $\Ui$-modules arising from Hom spaces of type $B$ Hecke modules.
In each of the following Hom spaces, the left $\UiA$-action on the tensor power commutes with the action of the Hecke algebras, and hence induces an action on the Hom space.

\begin{align*}
 \Hi[\Lbd] &= \Hom_{\cl{H}_{n,\bk}^B(\xi)}(S^{\Lbd}_{\bk},V^{\otimes n}),\\
 \Hi_x[\Lbd] &= \Hom_{\cl{H}_{n,\tbk}^B(\xi x^2)}(S^{\Lbd}_{\tbk},V^{\otimes n}\otimes_{\bk}\tbk),\\
 \Hi_{\bk[x]}[\Lbd] &= \Hom_{\cl{H}_{n,\bk[x]}^B(\xi x^2)}(S^{\Lbd}_{\bk[x]},V^{\otimes n}\otimes_{\bk} \bk[x]).
\end{align*}

\begin{lemm} \label{lemm:A form as hom module}
Take $a \in \bk$ such that $\xi a^2 \in \bk$ is $n$-separating. The following statements hold:
\begin{enumerate}
  \item The $\Ui_{\bk[x]}$-module $\Hi_{\bk[x]}[\Lbd]$ is a $\bk[x]$-form of $\Hi_x[\Lbd]$ via the canonical map.
  \item The canonical map gives the following isomorphism of $\Ui$-modules.
  \begin{align*}
   \Hi_{\bk[x]}[\Lbd]|_{x = a} \cong \Hom_{\cl{H}_{n,\bk}^B(\xi a^2)}(S^{\Lbd}_{\bk},V^{\otimes n}).
  \end{align*}
\end{enumerate}
\end{lemm}
\begin{proof}
The statement (1) follows from $\mathrm{rank}_{\bk[x]} S^{\Lbd}_{\bk[x]} < \infty$.

We next prove (2). Note that $\Hi_{\bk[x]}[\Lbd]$ is a finitely generated free ${\bk[x]}$-module
since it is a ${\bk[x]}$-submodule of a finitely generated free ${\bk[x]}$-module $\Hom_{\bk[x]}(S^{\Lbd}_{\bk[x]},V_{\bk[x]}^{\otimes n})$.
Hence we can take a basis $(\phi_k)_{k = 1}^m$.

Let $\bar{\phi}_k$ be the induced homomorphism from $S^{\Lbd}_{\bk}$ to $V^{\otimes n}$ and assume $\sum_{k = 1}^m c_k \bar{\phi}_k = 0$
for some $c \in \bk^m$. This implies that the image of $\sum_{k = 1}^m c_k\phi_k$ is contained in $(x - a)V_{\bk[x]}^{\otimes n}$.
Hence we have $\psi \in \Hom_{\cl{H}_{n,{\bk[x]}}^B}(S_{\bk[x]}^{\Lbd},V_{\bk[x]}^{\otimes n})$ such that $(x - a)\psi = \sum_{k = 1}^m c_k\phi_k$.
On the other hand, since $(\phi_k)_{k = 1}^m$ is a basis, we have $c'_k \in {\bk[x]}$ such that $\psi = \sum_{k = 1}^m c'_k\phi_k$.
Hence we have $c_k = (x - a)c'_k$, which implies $c_k = 0$ for all $k$ since $c_k$ is constant.

This discussion implies that $(\bar{\phi}_k)_{k = 1}^m$ is linearly independent. To see that this family generates $\Hom_{\cl{H}_{n,\bk}^B(\xi a^2)}(S_{\bk}^{\Lbd},V^{\otimes n})$,
it suffices to check
\begin{align*}
  \dim \Hom_{\cl{H}_{n,\bk}^B(\xi a^2)}(S^{\Lbd}_{\bk},V^{\otimes n})
  = \mathrm{rank}_{\bk[x]} \Hi_{\bk[x]}[\Lbd].
\end{align*}
The discussion above implies that the left-hand side is greater than or equal to the right-hand side for every $\Lbd$.
On the other hand, since $\xi x^2$
and $\xi a^2$ are $n$-separating, we have
\begin{align*}
 \sum_{\Lbd} \dim S^{\Lbd}_{\bk} \dim \Hom_{\cl{H}_{n,\bk}^B(\xi a^2)}(S^{\Lbd}_{\bk},V^{\otimes n})
= (\dim V)^n
  = \sum_{\Lbd} \mathrm{rank} S^{\Lbd}_{\bk[x]} \mathrm{rank}_{\bk[x]} \Hi_{\bk[x]}[\Lbd].
\end{align*}
Hence we have the equality.
\end{proof}

To prove Theorem \ref{thrm:schur duality of type B}, we use induction on $n$ and $r$.
Since we need further preparation for the case $r = 1$, we only present the induction step on $r$ here.

\begin{proof}[Proof of Theorem \ref{thrm:schur duality of type B}, except the case $r = 1$ and $\xi \neq 0$]
In the case $\vsPair = (0,0)$, the statement follows from quantum Schur duality for the quantum Levi subalgebra $\Uq(\gl_{r+s+1}\times \gl_{r})$.
See \cite{sakamoto1999} for details. Then Lemma \ref{lemm:A form as hom module} and Lemma \ref{lemm:comparison of multiplicity} imply
$\Hi_{\bk[x]}[\Lbd]$ is a $\bk[x]$-form of $\Vi_x(\Lbd)$.

Next we assume $\xi = 0$ but $\vsPair \neq (0,0)$. In this case, Proposition \ref{lemm:stability of isomorphism class at 0} implies that $V^{\otimes n}$ has the same irreducible decomposition as in the case $\vsPair = (0,0)$. The claim follows since
$\mathrm{Hom}_{\cl{H}_{n,\bk}^B(0)}(S^{\Lbd}_{\bk},V^{\otimes n})$ has a highest weight vector of weight $[\Lbd]_0$.

Next we consider the case $\xi \neq 0$. By the discussion in \cite{letzter2000}*{Theorem 4.3}, we see

\begin{align*}
  \dim \Hom_{\Ui}(\Vi(0),V_q(\Lbd)) =
  \begin{cases}
    1 & (\Lbd_k = -\Lbd_{\pi(k)} \text{ for }k \in \Jcp,\,\Lbd_j = 0\text{ for }j \in \Jb), \\
    0 & (\text{otherwise}).
  \end{cases}
\end{align*}

In particular, it does not depend on the base field $\bk$ and the parameters $q$ and $\xi$. By Frobenius reciprocity, we also see that
the dimension of $\Hom_{\Ui}(V_q(\Lbd),V_q(\Gamma))$ also does not depend on them. Hence we can calculate the dimension of $\End_{\Ui}(V^{\otimes n})$ by using
quantum Schur duality in the case $\vsPair = (0,0)$:

\begin{align*}
  \dim \End_{\Ui}(V^{\otimes n}) = \sum_{\Lbd} \dim \End_{\bk}(S_{\bk}^{\Lbd}).
\end{align*}

On the other hand, by the semisimplicity of $\cl{H}_{n,\bk}^B$, we have the following decomposition of $V^{\otimes n}$ as $(\Ui,\cl{H}_{n,\bk}^B)$-bimodule:
\begin{align} \label{eq:decomposition as H tensor S}
  V^{\otimes n} = \bigoplus_{\Lbd} \Hi[\Lbd]\otimes S_{\bk}^{\Lbd}.
\end{align}
Therefore, by looking at the dimension, we see that any $\phi \in \End_{\Ui}(V^{\otimes n})$ has the following form:
\begin{align} \label{eq:decomposition of morphism}
  \phi = \sum_{\Lbd} \id\otimes \phi_{\Lbd},
\end{align}
where $\phi_{\Lbd}$ is a linear map on $S_{\bk}^{\Lbd}$.

Now we proceed to the induction on $\Lbd$ to prove $\Li[\Lbd] = \Vi(\Lbd) = \Hi[\Lbd]$ for all $\Lbd$,
which concludes the theorem immediately. We use the partial order with respect to the associated $\htheta$-weight. We also consider
an equivalence relation $\sim$ on $X^*$ defined by
$\Lbd \sim \Lbd' \iff [\Lbd]_\xi = [\Lbd']_\xi$.

By Lemma \ref{lemm:A form as hom module} (2), we have a nonzero $\Ui$-homomorphism $\Vi(\Lbd) \longrightarrow \Hi[\Lbd]$.
If this is not surjective, we have a nonzero $\Ui$-homomorphism $\Hi[\Lbd] \longrightarrow \Li[\Lbd']$ with
$\Lbd' < \Lbd$ as $\htheta$-weights since $\Hi[\Lbd]$ has the same $\htheta$-weight multiplicities as $\Vi(\Lbd)$.
If $\Lbd$ is minimal with respect to the associated $\htheta$-weight, $\Lbd'$ is not equivalent to a bipartition, i.e., it contains a negative component.
Even in the case that $\Lbd$ is not minimal, (\ref{eq:decomposition of morphism}) implies that $\Lbd'$ is not equivalent to a bipartition since $\Hi[\Lbd'] \cong \Li[\Lbd']$
by the induction hypothesis.

Here we need the induction on $n$ and on $r$. If $n = 1$, the statement is trivial since $K$ is diagonalizable when $\xi \neq -1$. For the induction step on $n$,
we consider the induction on $r$. As noted above, the case $r = 1$ needs further preparation. Hence we only discuss on the induction step on $r \ge 2$ here.

Let $\Ui_r$ be the algebra of type $\mathrm{AIII}_{r,s}$ and consider the inclusion $\Ui_{r - 1} \subset \Ui_r$ introduced in Subsection \ref{ssect:classical modules}. Then, by the induction hypothesis on $(n,r)$, we can apply Proposition \ref{prop:interlacing law} (and the remark after it) to the $\bk[x]$-form
$\Hi_{\bk[x]}[\Lbd]$ of $\Hi_x[\Lbd] \cong \Vi_x(\Lbd)$. We have to check the condition $[\Gamma]_{\xi}\neq [\Gamma']_{\xi}$ when $\Gamma, \Gamma' \prec \Lbd$, which follows the assumption that $\xi$ is $n$-separating.
This implies that $\Hi[\Lbd]$ is $\Ui_{r-1}$-semisimple.
Hence $\Li[\Lbd']$ is isomorphic to a $\Ui_{r-1}$-direct summand of $\Hi[\Lbd]$.
Moreover, since every $\Ui_{r-1}$-highest weight occurring in $\Hi[\Lbd]$ has the form $[\Gamma]_\xi$ for some $\Gamma \prec \Lbd$,
$(\Lbd'_{j + 1})_{j = 1}^{2r + s - 1} \in X_{r-1,s}$ is equivalent to
an element of $X_{r-1,s}^+$ which satisfies the interlacing law.
By $r - 1 \ge 1$, such an element does not have a negative component.
This implies that $\Lbd'$ is equivalent to a bipartition, which is
a contradiction.

Therefore we have a surjective homomorphism $\Vi(\Lbd) \longrightarrow \Hi[\Lbd]$, which should be an isomorphism since $\dim \Vi(\Lbd) = \dim \Hi[\Lbd]$.

Consider the dual of the decomposition (\ref{eq:decomposition as H tensor S}). Since $(V^{\otimes n})^{\vee}$ is isomorphic to $V^{\otimes n}$,
we also have $\Hi_{\vsPair}[\Lbd]\cong \Hi_{\vsPair'}[\Lbd]^{\vee}$ by $(S^{\Lbd}_{\bk})^{\vee} \cong S^{\Lbd}_{\bk}$. Applying the preceding argument to both $\vsPair$ and $\vsPair'$, we obtain $\Vi_{\vsPair}(\Lbd)^{\vee}\cong \Vi_{\vsPair'}(\Lbd)$. 
By Lemma \ref{lemm:fundamental properties of classical modules} (2), this implies $\Vi(\Lbd) = \Li[\Lbd]$.
\end{proof}

\subsection{\texorpdfstring{The case $r = 1$ and $\xi \neq 0$}{The case r = 1 with nonzero xi}}

Now we consider the remaining case: $r = 1$ and $\xi \neq 0$.
By the discussion above, it is sufficient to prove $\Hi[\Lbd]$ does not admit a nonzero homomorphism
to $\Li[\Lbd']$ with $\Lbd' < \Lbd$ and $\Lbd'_i < 0$ for some $i$.

Our approach to this problem is quite standard. We compute the central character on Verma modules. At first we construct some central elements from
the $K$-matrix. Let us recall the universal $R$-matrix:

\begin{align} \label{eq:universal-R}
  R = q^{\sum_{j = 1}^N E_{jj}\otimes E_{jj}}\prod_{i < j} \sum_{n = 0}^{\infty} \frac{q^{n(n - 1)/2}}{[n]_q!}(q - q^{-1})^n(E^q_{ji}\otimes E^q_{ij})^n,
\end{align}
where the product is taken in the lexicographic order for $(i,j)$ and $E_{ij}^q$ and $E_{ji}^q$ are quantum root vectors given by
the following recursive formulas:
\begin{align*}
&E^q_{i,i+1} = E_i,\quad E_{ij}^q = E^q_{ik}E^q_{kj} - q^{-1}E^q_{kj}E^q_{ik}\,(i < k < j),\\
&E^q_{i+1,i} = F_i,\quad E_{ji}^q = E^q_{jk}E^q_{ki} - qE^q_{ki}E^q_{jk}\quad (i < k < j).
\end{align*}
Note that this is consistent with the braiding $\hat{R}$ in (\ref{eq:braiding}). We also have another presentation:
\begin{align} \label{eq:braiding in another presentation}
  R = q^{\sum_{j = 1}^NE_{jj}\otimes E_{jj}}\prod_{i < j} \sum_{n = 0}^{\infty} \frac{q^{n(n - 1)/2}}{[n]_q!}(q - q^{-1})^n(E^{q^{-1}}_{ji}\otimes E^{q^{-1}}_{ij})^n,
\end{align}
where the product is taken in the inverse lexicographic order and $E_{ij}^{q^{-1}}$ and $E_{ji}^{q^{-1}}$ are quantum root vectors given by
the following recursive formulas:
\begin{align*}
&E^{q^{-1}}_{i,i+1} = E_i,\quad E_{ij}^{q^{-1}} = E^{q^{-1}}_{ik}E^{q^{-1}}_{kj} - qE^{q^{-1}}_{kj}E^{q^{-1}}_{ik}\,(i < k < j),\\
&E^{q^{-1}}_{i+1,i} = F_i,\quad E_{ji}^{q^{-1}} = E^{q^{-1}}_{jk}E^{q^{-1}}_{ki} - q^{-1}E^{q^{-1}}_{ki}E^{q^{-1}}_{jk}\quad (i < k < j).
\end{align*}
Using these presentations, we see
\begin{align*}
 R_{\text{--},V} &= \sum_{j = 1}^N D_j\otimes E_{jj} + (q - q^{-1})\sum_{i < j}D_iE_{ji}^{q^{-1}}\otimes E_{ij},\\
 (R_{21})_{\text{--},V} &= \sum_{j = 1}^N D_j\otimes E_{jj} + (q - q^{-1})\sum_{i < j}D_jE_{ij}^q\otimes E_{ji}.
\end{align*}
Recall the $K$-matrix in (\ref{eq:K-matrix}). Define $K_V \in \Uq\otimes \mathrm{End}_{\bk}(V)$ as follows:
\begin{align*}
 K_V = (R_{21})_{\text{--},V}(1\otimes K)R_{\text{--},V}.
\end{align*}
Then it is contained in $\Ui\otimes \mathrm{End}_{\bk}(V)$ since it is a scalar multiple of
the evaluation at $V$ of the universal $K$-matrix of $\Ui$.

The following lemma can be checked directly:
\begin{lemm} \label{lemm:K matrix generates Ui}
The algebra $\Ui_{\vsPair}$ is generated by the entries of $K_V$ and $\Ui(\htheta)$.
\end{lemm}
\begin{proof}
Use the following formulas:
\begin{align*}
 (K_V)_{\pi(k),k+1} &= \vs_-(q - q^{-1})d_kB_k \quad (k \in \Ict\setminus\{r\}),\\
 (K_V)_{k+1, \pi(k)} &= \vs_+(q - q^{-1})d_{k + 1}B_{\tau(k)} \quad (k \in \Ict\setminus\{r\}),\\
 (K_V)_{\pi(r),r+1} &= \vs_-(q - q^{-1})d_rB_r\quad (s \ge 0),\\
 (K_V)_{r+1,\pi(r)} &= -(-q)^{s + 1}\vs_+(q - q^{-1})D_{r + 1}^2[B_{\tau(r)},[\Fb]_{q^{-1}}^>]_{q^{-1}}\quad (s \ge 0),\\
 (K_V)_{r+1,r+1} &= - (q - q^{-1})d_rB_r\quad (s = -1),\\
 (K_V)_{ij}&=
\begin{cases}
 (q - q^{-1})\xi D_i^2E^{q^{-1}}_{ji} + (q - q^{-1})^2\xi\sum_{k = r + 1}^{i - 1}D_iE^q_{ki}D_kE^{q^{-1}}_{jk} & (i < j),\\
 \xi D_i^2 + (q - q^{-1})^2\xi\sum_{k = r + 1}^{i - 1} D_iE^{q}_{ki}D_kE^{q^{-1}}_{ik} & (i = j),\\
 (q - q^{-1})\xi D_iE^{q}_{ji}D_j + (q - q^{-1})^2\xi\sum_{k = r + 1}^{j - 1} D_iE^q_{ki}D_kE^{q^{-1}}_{jk} & (i > j),
\end{cases}
\end{align*}
where $i,j \in \Jb$.
\end{proof}

Now we give central elements explicitly. Note that $K_V$ satisfies the following reflection equation:
\begin{align*}
 (1\otimes \hat{R})(K_V\otimes \id_V)(1\otimes \hat{R})(K_V\otimes \id_V)
= (K_V\otimes \id_V)(1\otimes \hat{R})(K_V\otimes \id_V)(1\otimes \hat{R})
\end{align*}

\begin{prop} \label{prop:explicit central elements}
For $0 \le k \le N$, we define a noncommutative polynomial $\sigma_k^N(Z)$ as follows:
\begin{align*}
 \sigma_k^N(Z) = q^{-2Nk}\sum_{\substack{I\subset [1,N] \\ \abs{I} = k}}\sum_{p \in \mathfrak{S}_I} q^{2\mathrm{wt} I}(-q)^{\ell(\tilde{p})}q^{a(p)}Z_{i_k p(i_k)}Z_{i_{k - 1} p(i_{k - 1})}\cdots Z_{i_1 p(i_1)},
\end{align*}
where
\begin{itemize}
 \item $I = \{i_1 < i_2 < \cdots < i_k\}$,
 \item $\mathrm{wt} I = i_1 +  i_2 + \cdots + i_k$,
 \item $a(p) = \abs{\{i \in I \mid p(i) < i\}}$,
 \item $\tilde{p}$ is the identical extension of $p$ to an element of $\mathfrak{S}_N$.
\end{itemize}

Then $\sigma_k^N(K_V) \in \Ui$ is central.
\end{prop}
\begin{proof}
By \cite{jordan2020}*{Corollary 6.4}, $\sigma_k^N(K_V)$ is central in the subalgebra generated by the entries of $K_V$. Moreover its $\htheta$-weight is $0$
since $(K_V)_{ij}$ is of $\htheta$-weight $\bar{\eps_j - \eps_i}$. Then Lemma \ref{lemm:K matrix generates Ui} implies that $\sigma_k^N(K_V)$ is central.
\end{proof}

Hence $\sigma_k^N(K_V)$ acts on each Verma module by a scalar.

In the rest of this subsection, we consider $\Ui$ of type $\mathrm{AIII}_{1,s}$.
In this case we can determine the action of $\sigma_k^N(K_V)$ concretely though it is not easy in general.
We need the following lemma, which may be viewed as the case $r = 0$.
Set $\hat{R}_V^2 = (R_{21})_{\text{--},V}R_{\text{--},V}$.

\begin{lemm} \label{lemm:central character arising from R2}
For $0 \le k \le N$, $\sigma_k^N(\hat{R}^2_{V})$ is central in $\Uq$. Moreover its action on the simple module $V_q(\Lbd)$ with $\Lbd \in X^+$
is given by
\begin{align*}
 \sigma_k^N(\hat{R}_V^2) = e_k(q^{2\Lbd_1},q^{2\Lbd_2 - 2},\dots,q^{2\Lbd_N - 2(N - 1)}),
\end{align*}
where $e_k$ is the elementary symmetric polynomial of degree $k$.
\end{lemm}
\begin{proof}
We see $\sigma_k^N(\hat{R}_V^2) \in Z(\Uq)$ by an argument similar to the proof of Proposition \ref{prop:explicit central elements}. For its action,
we look at the lowest weight vector $w_{\Lbd}$. Since the weight of $(\hat{R}_V^2)_{ij}$ is $\eps_j - \eps_i$, we see
\begin{align*}
 \sigma_k^N(\hat{R}_V^2)w_{\Lbd}
&= q^{-2Nk}\sum_{\abs{I} = k} q^{2\mathrm{wt} I} (\hat{R}_V^2)_{i_1i_1}(\hat{R}_V^2)_{i_2i_2}\cdots(\hat{R}_V^2)_{i_ki_k}w_{\Lbd}\\
&= q^{-2Nk}\sum_{\abs{I} = k} q^{2\mathrm{wt} I} D_{i_1}^2D_{i_2}^2\cdots D_{i_k}^2w_{\Lbd}\\
&= \sum_{\abs{I} = k} q^{2(\Lbd_{N + 1 - i_1} + i_1 - N)}q^{2(\Lbd_{N + 1 - i_2} + i_2 - N)}\cdots q^{2(\Lbd_{N + 1 - i_k} + i_k - N)}w_{\Lbd}\\
&= \sum_{\abs{I} = k} q^{2(\Lbd_{i_1} - i_1 + 1)}q^{2(\Lbd_{i_2} - i_2 + 1)}\cdots q^{2(\Lbd_{i_k} - i_k + 1)}w_{\Lbd}.
\end{align*}
This proves the statement.
\end{proof}

\begin{lemm}
 $(K_V)_{NN} = -(q - q^{-1})d_1t_1 \mod \sum_{i \in \Ib}\Ui E_i$.
\end{lemm}
\begin{proof}
If $s = -1$, we see the statement by direct computation.

Assume $s \ge 0$. By definition, we have
\begin{align*}
 (K_V)_{NN} = (\xi - 1)D_N^2 &+ (q - q^{-1})(q\vs_+ D_N^2 E^q_{1N} + \vs_- D_1D_NE^{q^{-1}}_{N1}) \\
&+ (q - q^{-1})^2\xi\sum_{i = 2}^{N - 1}D_NE^q_{iN}D_iE^{q^{-1}}_{Ni}.
\end{align*}
On the other hand, we have
\begin{align*}
 \tp{B'_1} = qK_1^{-1}E_1 + q^{-2}\vs_- E^{q^{-1}}_{N2}D_2^2d_1^{-1}.
\end{align*}
Hence
\begin{align*}
 H_1
= &q[B_1,\tp{B'_1}]_{q^{-2}}d_1D_2^{-2} \\
= &-\vs_- E^{q^{-1}}_{N1} - q\vs_+ D_1^{-1}D_NE^q_{1N} \\
& - \frac{d_1D_2^{-2} - D_1^{-1}D_N}{q - q^{-1}} + q^{-1}\xi[E^q_{2N}K_1^{-1},E^{q^{-1}}_{N2}K_1^{-1}]K_1.
\end{align*}
Combining these with $t_1 = H_1 + (d_1D_2^{-2} - \xi d_1^{-1}D_2^2)/(q - q^{-1})$, we see
\begin{align*}
(K_V)_{NN} &= -(q - q^{-1})d_1t_1 \\
&+ \xi\left(D_N^2 - D_2^2 + (q - q^{-1})[E^q_{2N},E^{q^{-1}}_{N2}]D_2D_N + q^{-1}(q - q^{-1})^2\sum_{i = 3}^{N - 1}D_iD_N E^q_{iN}E^{q^{-1}}_{Ni}\right).
\end{align*}
Hence it suffices to show
\begin{align*}
 D_2D_N[E^q_{2N},E^{q^{-1}}_{N2}] + (1 - q^{-2})\sum_{i = 3}^{N - 1}D_iD_N E^q_{iN}E^{q^{-1}}_{Ni} = \frac{D_2^2 - D_N^2}{q - q^{-1}} \mod \sum_{i \in \Ib} \Ui E_i.
\end{align*}
Actually we see the following by downward induction on $j$:
\begin{align*}
 [E^q_{jN},E^{q^{-1}}_{Nj}] &+ (1 - q^{-2})\sum_{i = j+1}^{N - 1}D_j^{-1}D_i E^q_{iN}E^{q^{-1}}_{Ni} \\
&= \frac{D_jD_N^{-1} - D_ND_j^{-1}}{q - q^{-1}} + (1 - q^{-2})\sum_{i = j + 1}^{N-1} D_iD_N^{-1}E^{q^{-1}}_{ij}E^q_{ji}.
\end{align*}
\end{proof}

\begin{prop} \label{prop:computation of central character}
For $\Lbd \in X_{1,s}^+$, we have the following formula on $\Vi(\Lbd)$:
\begin{align*}
 \sigma_k^N(K_V) = (-1)^k e_k(-\xi q^{2\Lbd_1},-\xi q^{2\Lbd_2 - 2},\dots, -\xi q^{2\Lbd_{N - 1} - 2(N - 2)}, q^{2\Lbd_N}).
\end{align*}
\end{prop}
\begin{proof}
Note that $\Ui$ contains $\Uq(\gl_{N - 2})$ as a subalgebra via $E_i \longmapsto E_{i + 1}$ etc. Let $\hat{R}^2_{N - 2} \in \Ui\otimes \mathrm{End}_{\bk}(V)$
be the image of $\hat{R}_{V_{N - 2}}^2 \in \Uq(\gl_{N - 2})\otimes \mathrm{End} (V_{N - 2})$, where $V_{N -2}$ is the vector representation of $\Uq(\gl_{N - 2})$. Then the explicit presentations (\ref{eq:universal-R}) and (\ref{eq:braiding in another presentation}) of $R$ show
\begin{align*}
 (K_V)_{i+1,j+1} = \xi (\hat{R}_{N-2}^2)_{ij}
\end{align*}
for $i,j \in [1,N-2]$. In the following, we write $c_k$
for $\sigma_k^{N-2}(\xi\hat{R}_{N-2}^2)$ when $k \in [0,N-2]$.
If $k$ is not in $[0,N-2]$, we set $c_k = 0$.

Now look at the definition of $\sigma_k^N$. By considering the $\htheta$-weight of each entry of $K_V$, we see
\begin{align*}
 &\sigma_k^N(K_V)v_{\Lbd} \\
&= q^{-2k}\left(c_k + q^2(K_V)_{NN}c_{k - 1} - q^4(K_V)_{N1}c_{k - 2}(K_V)_{1N}\right)v_{\Lbd},
\end{align*}
where $v_{\Lbd}$ is the highest weight vector of $\Vi(\Lbd)$. It is straightforward to see
$(K_V)_{1N} = \vs_+ d_1$ and $(K_V)_{N1} = \vs_- d_1$. By the lemma above, we see
\begin{align*}
 &\sigma_k^N(K_V)v_{\Lbd}\\
&= \left(q^{-2k}c_k + (\xi q^{2\Lbd_1} - q^{2\Lbd_N})q^{-2(k - 1)}c_{k - 1} - \xi q^{2\Lbd_1 + 2\Lbd_N}q^{-2(k - 2)}c_{k - 2}\right)v_{\Lbd}.
\end{align*}
Then the statement follows from Lemma \ref{lemm:central character arising from R2}.
\end{proof}

Now we complete the proof of Theorem \ref{thrm:schur duality of type B}.
\begin{proof}[Proof of Theorem \ref{thrm:schur duality of type B} (the case of $r = 1$ and $\xi \neq 0$)]
As we have seen before, it suffices to show $\Hi[\Lbd]$ has no surjection to $\Li[\Lbd']$ such that $\Lbd' < \Lbd$ with respect to the associated $\htheta$-weights
and $\Lbd'_j < 0$ for some $1 \le j \le N$.

Assume such $\Lbd'$ exists. Then $\sigma_k^N(K_V)$ acts on both $\Hi[\Lbd]$ and $\Li[\Lbd']$ by the same scalar. Since $\Hi_{\bk[x]}[\Lbd]$ is a $\bk[x]$-form of $\Vi_x(\Lbd)$, Proposition \ref{prop:computation of central character} implies
\begin{align*}
 e_k(-\xi q^{2\Lbd_1},-\xi q^{2\Lbd_2 - 2},&\dots, -\xi q^{2\Lbd_{N - 1} - 2(N - 2)}, q^{2\Lbd_N})\\
&=
e_k(-\xi q^{2\Lbd'_1},-\xi q^{2\Lbd'_2 - 2},\dots, -\xi q^{2\Lbd'_{N - 1} - 2(N - 2)}, q^{2\Lbd'_N})
\end{align*}
for all $1 \le k \le N$. Hence there exists a permutation $\sigma \in \mathfrak{S}_N$
such that
\begin{align*}
 (-\xi q^{2\Lbd'_1},-\xi q^{2\Lbd'_2 - 2},&\dots, -\xi q^{2\Lbd'_{N - 1} - 2(N - 2)}, q^{2\Lbd'_N})\\
&= \sigma (-\xi q^{2\Lbd_1},-\xi q^{2\Lbd_2 - 2},\dots, -\xi q^{2\Lbd_{N - 1} - 2(N - 2)}, q^{2\Lbd_N}).
\end{align*}
On the other hand, the irreducible decomposition of $\Hi[\Lbd]$ as a $\Ui_{0,s}$-module is described by the interlacing law. Hence we have
\begin{align*}
 q^{2\Lbd'_j - 2(j - 1)} \neq q^{2\Lbd_i - 2(i - 1)}
\end{align*}
for $i \neq j$ in $[1,N-1]$. Since $\Lbd' < \Lbd$ with respect to the associated $\htheta$-weight,
this implies that there exists a unique $i \in [2,N-1]$
satisfying $-\xi q^{2\Lbd_i - 2(i - 1)} = q^{2\Lbd'_N}$ and $q^{2\Lbd_N} = -\xi q^{2\Lbd'_i - 2(i - 1)}$. If $s = -1$, this is already a contradiction.

In the following we assume $s \ge 0$. Then $-\xi = q^{2m}$
for some $m \in \Z$. By our assumption, $m$ satisfies either $m \ge n$ or $m \le -n$.

Note $\Lbd'_N < 0$ since $\Lbd'_{N - 1} \ge \Lbd_{N - 1} \ge 0$. Hence we have $m + \Lbd_i < i - 1$. Then we have
\begin{align*}
 \Lbd_{i - 1} \ge \Lbd'_i = \Lbd_N + (i - 1) - m > \Lbd_i \ge 0.
\end{align*}
If $m \ge n$, this implies
\begin{align*}
 n \ge \Lbd_1 + \Lbd_2 + \cdots + \Lbd_{i - 1} \ge (i-1)\Lbd_{i - 1} \ge i - 1 > m \ge n.
\end{align*}
If $m \le -n$, we have
\begin{align*}
 n \ge \Lbd_{i - 1} \ge (i - 1) + n > n.
\end{align*}
In either cases, we have contradiction.
\end{proof}

\section{Further results on finite dimensional modules}

We first use quantum Schur duality of type $B$ to show that the category of
finite dimensional integrable $\Ui$-modules is semisimple if and only
if $\vsPair$ is separating. We then assume that $\bk$ is algebraically
closed and $\xi \neq 0$, and classify all finite dimensional simple
$\Ui$-modules by their highest weights. Finally, for separating
parameters, we compare the category of finite dimensional integrable
modules with a quantum parabolic category~$\cl{O}$ as module categories
over $\rep_q^{\int}(\gl_N)$.

\subsection{A criterion for semisimplicity}
\label{ssect:rep theory at separating parameter}

\begin{thrm} \label{characterization of semisimplicity}
The category $\rep_{q,\vsPair}^{\int}\Ui$ is semisimple if and only if $\vsPair$ is separating. In this case, $\{\Vi(\Lbd)\}_{\Lbd \in X_{r,s}^+}$
gives a complete set of pairwise non-isomorphic simple objects.
\end{thrm}
\begin{proof}
First we assume that $\xi$ is separating. Then Theorem \ref{thrm:schur duality of type B} implies that
$V^{\otimes n}$ is semisimple as an integrable $\Ui$-module for all $n \ge 0$ and that $\Vi(\Lbd)$ is simple when $\Lbd_j \ge 0$ for all $1 \le j \le N$.
By considering the tensor product with $(\mathrm{det}_{q})^{\otimes k}$ for some $k \in \Z$, we also conclude that any integrable $\Uq$-module is
semisimple as an integrable $\Ui$-module and that $\Vi(\Lbd)$ is simple for any $\Lbd \in X_{r,s}^+$. By the characterization of integrability (Proposition \ref{prop:characterization of integrability}), we see the statement.

Next we assume that $\xi = -q^{2l}$ for some $l \in \Z$. If $(r,s) = (1,-1)$, we easily see that the representation category is not semisimple by definition of integrability.

Assume $(r,s) \neq (1,-1)$ and take $\Lbd \in X_{r,s}^+$ so that $\Lbd_1 = 1$ and $\Lbd_N = l$. If $\Lbd_j \ll 0$ for all $2 \le j \le N - 1$, the following $\Lbd'$
also belongs to $X_{r,s}^+$:
\begin{align*}
  \Lbd'_1 = 0,\quad \Lbd'_N = 1 + l,\quad \Lbd'_j = \Lbd_j\quad (2 \le j \le N-1).
\end{align*}
Then $[\Lbd]_{-q^{2l}} = [\Lbd']_{-q^{2l}}$. Thus the classical modules $\Vi(\Lbd)$ and $\Vi(\Lbd')$ are nonzero finite dimensional quotients of $\Mi[\Lbd] = \Mi[\Lbd']$.
Comparing their dimensions using Lemma \ref{lemm:fundamental properties of classical modules} (1), we find that $\Vi(\Lbd) \not\cong \Vi(\Lbd')$ for some such $\Lbd$.
Hence at least one of $\Vi(\Lbd)$ and $\Vi(\Lbd')$ is not simple. Suppose that $\Vi(\Lbd)$ is not simple. Since this module is indecomposable, the canonical surjection $\Vi(\Lbd) \longrightarrow \Li[\Lbd]$
has no section. This implies that $\rep_{q,\vsPair}^{\int}\Ui$ contains a nonsplit extension and hence is not semisimple.
\end{proof}
\begin{rema}
By Proposition \ref{prop:interlacing law} and Proposition \ref{prop:littlewood-richardson},
the interlacing law and the classical decomposition rule for tensor products automatically hold when $\vsPair$ is separating.
\end{rema}

\subsection{Classification of finite dimensional simple modules} \label{sssect:non-integrable theory}
For the remainder of this section, we assume that the base field $\bk$ is algebraically closed and $\xi \neq 0$.

So far, we have considered only integrable $\Ui$-modules.
On the other hand, $\imath$quantum groups of type $\mathrm{AI}$ admit non-integrable simple modules, which do not have classical limits.
Hence it also seems important to develop the finite dimensional representation theory including non-integrable simple $\Ui$-modules.

Corollary \ref{coro:fin simple must be quotient of Verma} implies that every finite dimensional simple $\Ui$-module $M$ has a highest weight vector. Write
$(\lbd,\mu)$ for its highest weight. Proposition \ref{prop:necessary condition for general type} implies
that there exists $\zeta \in (\bk^{\times})^{2r + s + 1}$ satisfying the following conditions:
\begin{enumerate}
  \item $\zeta_i/\zeta_{i + 1} \in \pm q^{\Z_{\ge 0}}$ for
$1 \le i \le r + s$,
  \item $\zeta_{\pi(l)}/\zeta_{\pi(l + 1)} \in \pm q^{\Z_{\ge 0}}$ for $l \in \Ict\setminus\{r\}$,
  \item $\lbd(d_k) = \zeta_k\zeta_{\pi(k)}$ for $k \in \Jcp$,
  \item $\lbd(D_j) = \zeta_j$ for $j \in \Jb$,
  \item $\mu_k = [\zeta_{\pi(k)}/\zeta_k;0]_{q,\xi}$ for $k \in \Jcp$.
\end{enumerate}
We say that $(\lbd,\mu)$ is \emph{dominant almost integral} if there exists $\zeta$ satisfying the above conditions.

Now we have the following converse:

\begin{prop} \label{prop:classification of finite dimensional simple modules}
Finite dimensional simple $\Ui$-modules are classified by
dominant almost integral weights via $(\lbd,\mu) \longmapsto \Li(\lbd,\mu)$.
\end{prop}
\begin{proof}
It suffices to show that $\Mi(\lbd,\mu)$ has a nonzero finite dimensional quotient when $(\lbd,\mu)$ is dominant almost integral.

Take $\zeta$ as above. By taking a tensor product with a certain character $\chi$ on $\Uq$, we may assume $\zeta_i/\zeta_{i + 1} \in q^{\Z_{\ge 0}}$ for $1 \le i \le r + s$ and
$\zeta_{\pi(l)}/\zeta_{\pi(l + 1)} \in q^{\Z_{\ge 0}}$ for $l \in \Ict\setminus\{r\}$.

Now take $c = \zeta_r/\zeta_{\pi(r)}$. The defining relations give
an algebra isomorphism $\Phi\colon \Ui_{c^2\xi}\longrightarrow\Ui_{\xi}$ satisfying
\begin{align*}
  B_r \longmapsto cB_r,\quad
  d_k \longmapsto \zeta_r^{-2}cd_k,\quad
  D_j \longmapsto \zeta_r^{-1}D_j
\end{align*}
and $\Phi(x) = x$ for all other generators.
Then consider the pullback $\Phi^*\Mi(\lbd,\mu)$. This is
isomorphic to $\Mi(\lbd',\mu')$ with
\begin{align*}
 \lbd'(d_k) = \zeta_k\zeta_{\pi(k)}/\zeta_r\zeta_{\pi(r)},\quad
 \lbd'(D_j) = \zeta_j/\zeta_r,\quad
 \mu'_k = [\zeta_{\pi(k)}\zeta_r/\zeta_{k}\zeta_{\pi(r)};0]_{q,c^2\xi}.
\end{align*}
Since $(\lbd,\mu)$ is dominant almost integral, $(\lbd',\mu')$
is dominant integral in the sense of Definition \ref{defn:integral weight}. Hence $\Mi(\lbd',\mu')$ has a nonzero finite dimensional quotient. Now we see the statement since $\Mi(\lbd,\mu)\cong (\Phi^{-1})^*\Mi(\lbd',\mu')$.
\end{proof}
\begin{rema}
The proof shows how to obtain every finite dimensional simple $\Ui_{\xi}$-module
for fixed $\xi \neq 0$ from a simple integrable module at a possibly different
nonzero parameter, by changing the generators and twisting by a character.
In this sense, finite dimensional representations are almost integrable. On the other hand, some representations, namely integrable modules at nonseparating parameters, can admit quotients which do not have classical limits.
\end{rema}

\subsection{\texorpdfstring{Comparison with the quantum parabolic category $\cl{O}$}{Comparison with the quantum parabolic category O}}

In \cite{hoshino2026}, the first author classifies semisimple $\bk$-linear categories with actions of $\rep_q^{\mathrm{int}}(\mathfrak{sl}_N)$ of specific type, namely semisimple actions of $\mathrm{SL}_I\backslash \mathrm{SL}_n$-type. We briefly recall its definition for $\gl_N$ and $C_{r,s} = (\GL_{r+s+1}\times \GL_r)\backslash \GL_N$.
See \cite{MR3242743}*{Definition 7.1.1} for the definition of module categories over tensor categories.

\begin{defn}[{\cite{hoshino2026}*{Definition 5.1}}]
A \emph{semisimple (right) action of $C_{r,s}$-type} is a semisimple right $\rep_q^{\mathrm{int}}(\gl_N)$-module category $\cl{M}$
equipped with an identification $\mathrm{Irr}\,\cl{M} \cong X^+_{r,s}$
satisfying
\begin{align*}
  [X(\Gamma)\otimes V_q(\Lbd): X(\Gamma')] = [V^{r,s}(\Gamma)\otimes V(\Lbd): V^{r,s}(\Gamma')],
\end{align*}
where $X(\Gamma)$ is a simple object of $\cl{M}$ corresponding to
$\Gamma \in X^+_{r,s}$.
\end{defn}

The most fundamental examples are $\rep_q^{\int} (\gl_{r + s + 1}\times \gl_{r})$ and $\rep_q^{\int}(\gl_r\times \gl_{r + s + 1})$. 
Note that we distinguish these actions even in the case $s = -1$ since the identifications $\mathrm{Irr}\,\rep_q^{\int}(\gl_r\times \gl_r) \cong X_{r,-1}^+$
are different from each other.

To obtain other examples, we consider the \emph{quantum parabolic category} $\cl{O}_q^{r,s}$. This is a full subcategory of $\Uq\text{-Mod}$ consisting of all objects $M$ satisfying the following condition:
\begin{enumerate}
  \item $M$ is finitely generated,
  \item $M$ is $\Uq(\frh)$-semisimple,
  \item $M$ is locally $\Uq(\frp_{r,s})$-finite, where $\frp_{r,s} = \frn^+ + \gl_{r+s+1}\times \gl_r$.
\end{enumerate}
Here we do not assume that weights of $M \in \cl{O}_{q}^{r,s}$
are integral. Let $\chi$ be a character on $\Uq(\gl_{r+s+1}\times\gl_r)$. We assume that $\chi(D_j)$ is constant for $1 \le j \le r + s + 1$ and also for $r + s + 2 \le j \le N$. Set $\chi_+ = \chi(D_1)$, $\chi_- = \chi(D_{r + s + 2})$ and $\chi_{+/-} = \chi_{+}/\chi_{-}$. Consider the full subcategory $\cl{O}_q^{r,s}(\chi)$ consisting of objects whose weights are of the form $\chi(\text{--})q^{(\lbd,\text{--})}$ with $\lbd \in X^*$. This is a right $\rep_q^{\int}(\gl_N)$-module category.
It is known that this is semisimple if and only if $\chi_{+/-}^2 \not\in q^{2\Z}$. Moreover, in this case, the simple objects
are given by $M_q^{r,s}(\Gamma;\chi) = \Uq(\gl_N)\otimes_{\Uq(\frp_{r,s})} (\bk_{\chi}\otimes V_q^{r,s}(\Gamma))$ for $\Gamma \in X_{r,s}^+$ and satisfy
\begin{align*}
  [M_q^{r,s}(\Gamma;\chi)\otimes V_q(\Lambda): M_q^{r,s}(\Gamma';\chi)] = [V^{r,s}(\Gamma)\otimes V(\Lambda): V^{r,s}(\Gamma')].
\end{align*}
See \cite{hoshino2026}*{Theorem 4.35 and Proposition 5.5} for example.
Hence $\cl{O}_q^{r,s}(\chi)$ is a semisimple action of $C_{r,s}$-type.
The following proposition is proven in \cite{hoshino2026} in the $\mathrm{SL}_N$ case.
The argument extends to the $\mathrm{GL}_N$ case.

\begin{prop} \label{prop:classification of semisimple actions}
The following statements hold:
\begin{enumerate}
  \item Assume $\chi_{+/-}^2,\,{\chi'_{+/-}}^2 \not\in q^{2\Z}$. Then
  $\cl{O}_q^{r,s}(\chi) \cong \cl{O}_q^{r,s}(\chi')$ as semisimple actions of $C_{r,s}$-type if and only if
  $\chi_{+/-}^2 = {\chi'_{+/-}}^2$.
  \item Every semisimple action of $C_{r,s}$-type is equivalent to one of the following:
  \begin{align*}
    \cl{O}_q^{r,s}(\chi),\quad \rep_q^{\int}(\gl_{r+s+1}\times \gl_r),\quad \rep_q^{\int}(\gl_r\times \gl_{r+s+1}).
  \end{align*}
\end{enumerate}
\end{prop}

Now we go back to the representation category of $\imath$quantum groups of type $\mathrm{AIII}_{r,s}$ at a separating parameter $\vsPair$. By Proposition \ref{prop:littlewood-richardson}, $\rep_{q,\vsPair}^{\int} \Ui$ is a semisimple action of $C_{r,s}$-type. Hence
we can apply the proposition above. To identify the corresponding module category, we focus on the reflection equation. This idea is inspired by the discussion in \cite{MR4585468}.

Let $\cl{M}$ be a semisimple action of $C_{r,s}$-type.
We say that $K \in \mathrm{End}_{\cl{M}}(X(0)\otimes V)$
is a \emph{solution of the reflection equation} if it satisfies
\begin{align*}
  (K\otimes \id_V)(\id_{X(0)}\otimes \hat{R}_{V,V})&(K\otimes \id_V)(\id_{X(0)}\otimes \hat{R}_{V,V})\\
  &=(\id_{X(0)}\otimes \hat{R}_{V,V})(K\otimes \id_V)(\id_{X(0)}\otimes \hat{R}_{V,V})(K\otimes \id_V).
\end{align*}
We call $K$ a \emph{nontrivial solution} if it is not a scalar multiple of the identity.

By definition of semisimple actions of $C_{r,s}$-type, $X(0)\otimes V$ is isomorphic to $X(\eps_1)\oplus X(\eps_N)$. Let $P_+$ and $P_-$ be the projections to $X(\eps_1)$ and $X(\eps_N)$ respectively. Then any endomorphism
$T$ on $X(0)\otimes V$ can be uniquely presented as a linear combination $T = c_+P_+ + c_-P_-$. Now we define $r(T)= [c_+ : c_-] \in \mathbb{P}^1(\bk)$ for nonzero $T$ and consider
\begin{align*}
  S_{\cl{M}} := \{r(T) \mid T \text{ is a nontrivial solution of the reflection equation.}\}.
\end{align*}
Then this gives an invariant of semisimple actions of $C_{r,s}$-type, i.e., $S_{\cl{M}} = S_{\cl{M}'}$ when $\cl{M}\cong \cl{M}'$.
We first compute this invariant for some cases.

\begin{lemm} \label{lemm:computation of invariants}
The following hold:
\begin{enumerate}
  \item $S_{\rep_{q,\vsPair}^{\int}\Ui} = \{[-\xi : 1]\}$.
  \item $S_{\rep_q^{\int}(\gl_{r + s + 1}\times \gl_r)} = \{[0 : 1]\}$.
  \item $S_{\rep_q^{\int}(\gl_r\times \gl_{r + s + 1})} = \{[1 : 0]\}$.
\end{enumerate}
\end{lemm}
\begin{proof}
Since $\mathrm{End}_{\Ui}(V) = \bk \id_V \oplus \bk K$, the set of nontrivial solutions of the reflection equation is $\bk^{\times}K$ by
\cite{mudrov2002}*{Theorem 2.2}. This proves (1). The other cases are proved by the same argument.
\end{proof}

For the category $\cl{O}_q^{r,s}(\chi)$, we have
a canonical solution $\hat{R}^2$ on $M_q^{r,s}(0;\chi)\otimes V$.

\begin{lemm}
 $r(\hat{R}^2) = [q^{2(r + s + 1)}\chi_{+/-}^2:1]$.
\end{lemm}
\begin{proof}
By our assumption on $\chi$, we have
\begin{align*}
  M_q^{r,s}(0;\chi)\otimes V \cong M_q^{r,s}(\eps_1;\chi)\oplus M_q^{r,s}(\eps_N;\chi)\cong V\otimes M_q^{r,s}(0;\chi).
\end{align*}
Since $\hat{R}$ preserves the highest weight vectors, it is sufficient to compute the action of $\hat{R}$ on such vectors.

Let $v_{\chi} \in M_q^{r,s}(0;\chi)$ be
a highest weight vector. Then $v_{\chi}\otimes e_1$ is also
a highest weight vector generating $M_q^{r,s}(\eps_1;\chi)$. By the presentation (\ref{eq:universal-R}), we have
\begin{align*}
  \hat{R}^2(v_{\chi}\otimes e_1) = \chi_+^2v_{\chi}\otimes e_1.
\end{align*}
Next we consider a highest weight vector generating $M_q^{r,s}(\eps_N;\chi)$. Let $\varphi$ and $\psi$ be such vectors in $M_q^{r,s}(0;\chi)\otimes V$ and $V\otimes M_q^{r,s}(0;\chi)$ respectively. By direct computation, these are given as follows after a suitable normalization:
\begin{align*}
  \varphi &= v_{\chi}\otimes e_{r + s + 2} - \frac{q - q^{-1}}{1 - \chi_{+/-}^{-2}}\sum_{i = 1}^{r + s + 1}E_{r + s + 2, i}^qv_{\chi}\otimes e_i,\\
  \psi &= e_{r + s + 2}\otimes v_{\chi} - \frac{1 - q^{-2}}{\chi_{+/-} - \chi_{+/-}^{-1}}\sum_{i = 1}^{r + s + 1} q^{-2(r + s + 1 - i)}e_i\otimes E_{r + s + 2,i}^qv_{\chi}.
\end{align*}
Then, by comparing the coefficients of $e_{r + s + 2}\otimes v_{\chi}$, we see $\hat{R}(\varphi) = \chi_-\psi$.
Similarly, by looking at the coefficients of $E_{r + s + 2,1}^qv_{\chi}\otimes e_1$, we see $\hat{R}(\psi) = q^{-2(r + s + 1)}\chi_-\varphi$. Hence we see
\begin{align*}
  \hat{R}^2 = \chi_+^2P_+ + q^{-2(r + s + 1)}\chi_-^2P_-.
\end{align*}
Now the asserted formula follows.
\end{proof}

Finally we prove the main result of this section.

\begin{thrm} \label{thrm:comparison with parabolic category O}
Assume that $\vsPair$ is separating.
Then $\rep_{q,\vsPair}^{\int}\Ui$ is equivalent to $\cl{O}_q^{r,s}(\chi)$
as a semisimple action of $C_{r,s}$-type if and only if $\xi = -q^{2(r + s + 1)}\chi_{+/-}^2$.
\end{thrm}
\begin{proof}
Assume $\rep_{q,\vsPair}^{\int}\Ui$ is equivalent to $\cl{O}_q^{r,s}(\chi)$. Then we have
\begin{align*}
  [q^{2(r + s + 1)}\chi_{+/-}^2 : 1] \in S_{\cl{O}_q^{r,s}(\chi)} = S_{\rep_{q,\vsPair}^{\int}\Ui} = \{[-\xi : 1]\}.
\end{align*}
Hence we have $\xi = -q^{2(r + s + 1)}\chi_{+/-}^2$. This proves $(\Longrightarrow)$.

Next assume $\xi = -q^{2(r + s + 1)}\chi_{+/-}^2$. In particular $\xi \neq 0$. By Lemma \ref{lemm:computation of invariants},
$\rep_{q,\vsPair}^{\int}\Ui$ is equivalent to neither $\rep_q^{\int}(\gl_{r + s + 1}\times \gl_r)$ nor $\rep_q^{\int}(\gl_r \times \gl_{r + s + 1})$.
Hence $\rep_{q,\vsPair}^{\int} \Ui \cong \cl{O}_q^{r,s}(\chi')$ for some $\chi'$ by Proposition \ref{prop:classification of semisimple actions} (2). Then we have
$-q^{2(r + s + 1)}\chi_{+/-}^2 = \xi = -q^{2(r + s + 1)}(\chi_{+/-}')^2$, hence $\chi_{+/-}^2 = (\chi_{+/-}')^2$.
By Proposition \ref{prop:classification of semisimple actions} (1)
and $\rep_{q,\vsPair}^{\int}\Ui \cong \cl{O}_q^{r,s}(\chi')$,
$\rep_{q,\vsPair}^{\int}\Ui$ is equivalent to $\cl{O}_q^{r,s}(\chi)$
\end{proof}

\begin{rema}
(1) Since $\rep_{q,0}^{\int}\Ui$ is equivalent to $\rep_q^{\int}(\gl_{r + s + 1}\times \gl_r)$ by Proposition \ref{prop:fund for xi = 0} (3),
only $\rep_q^{\int} (\gl_r\times \gl_{r + s + 1})$
is not realized by the family $\Ui_{\vsPair}$ with the labeling fixed above. The other action is obtained by considering the case of
$B_r = \cl{T}_{\wb}(E_{\tau(r)})K_r^{-1}$ and $B_{\tau(r)} = F_{\tau(r)}$ when $s \ge 0$.
When $s=-1$, the other action is obtained by relabeling the simple objects via $(\Lambda_1,\ldots,\Lambda_{2r})\mapsto(\Lambda_{2r},\ldots,\Lambda_1)$.

(2) This theorem implies that the equivalence class of
$\rep_{q,\vsPair}^{\int}\Ui$ as a semisimple action of $C_{r,s}$-type only
depends on $\xi$, though the right coaction of $\Uq(\gl_N)$ on $\Ui_{\vsPair}$
depends on $\vsPair$.

(3) The proof above does not give any explicit equivalence between $\rep_{q,\vsPair}^{\int}\Ui$ and $\cl{O}_q^{r,s}(\chi)$ since
it depends on the classification in \cite{hoshino2026}.
\end{rema}

%% file: main-bbl.tex
% The bibliography is typeset by amsrefs.